\documentclass[11pt,a4paper]{article}
\usepackage[T1]{fontenc}
\usepackage{lmodern}
\usepackage[margin=28mm]{geometry}
\usepackage{amsmath,amssymb,amsthm,mathtools}
\usepackage{enumitem,microtype,needspace,etoolbox}
\usepackage{array,booktabs,float}
\usepackage{pdflscape}
\usepackage{caption}
\usepackage{thmtools}
\usepackage{tikz}
\usetikzlibrary{arrows.meta,calc,cd}
\usepackage[hidelinks,hypertexnames=false]{hyperref}
\usepackage[capitalise,nameinlink,noabbrev]{cleveref}

\declaretheorem[name=Theorem,numberwithin=subsection]{theorem}
\renewcommand{\thetheorem}{\ifnum\value{subsection}=0 \thesection\else\thesubsection\fi.\arabic{theorem}}
\declaretheorem[name=Proposition,sibling=theorem]{proposition}

\declaretheorem[name=Lemma,sibling=theorem]{lemma}

\declaretheorem[name=Fact,sibling=theorem]{fact}
\crefname{fact}{Fact}{Facts}
\Crefname{fact}{Fact}{Facts}
\declaretheorem[name=Corollary,sibling=theorem]{corollary}
\declaretheorem[name=Corollary,numbered=no]{introcorollary}
\declaretheorem[name=Definition,sibling=theorem,style=definition]{definition}
\declaretheorem[name=Remark,sibling=theorem,style=remark]{remark}
\declaretheorem[name=Example,sibling=theorem,style=definition]{example}

\declaretheorem[name=Theorem]{introtheorem}

\crefname{introtheorem}{Theorem}{Theorems}
\Crefname{introtheorem}{Theorem}{Theorems}
\newcommand{\keepTheoremHeading}[1]{\BeforeBeginEnvironment{#1}{\Needspace{2\baselineskip}}}
\forcsvlist{\keepTheoremHeading}{theorem,proposition,lemma,fact,corollary,definition,remark,example,question,introtheorem,introcorollary}
\numberwithin{equation}{section}
\setlist[enumerate]{label=\textup{(\roman*)},ref=\textup{(\roman*)},leftmargin=*,itemsep=3pt}
\makeatletter
\patchcmd{\l@section}{1.0em \@plus\p@}{0.4em \@plus\p@}{}{\PackageError{manuscript}{Could not adjust section spacing in the contents}{}}
\makeatother
\AddToHook{cmd/thebibliography/after}{\addcontentsline{toc}{section}{\refname}\setlength{\itemsep}{0pt}\setlength{\parskip}{1.25pt plus 1pt minus .5pt}}

\newcommand{\longtwoheadrightarrow}{\relbar\joinrel\twoheadrightarrow}
\newcommand{\longhookrightarrow}{\lhook\joinrel\longrightarrow}

\newcommand{\LL}{\mathcal L}
\newcommand{\QQ}{\mathbb Q}
\newcommand{\FF}{\mathbb F}
\newcommand{\ZZ}{\mathbb Z}
\newcommand{\G}{\mathcal G}
\newcommand{\TF}{\text{-}\mathrm{TF}}
\newcommand{\TCF}{\text{-}\mathrm{TCF}}

\newcommand{\alg}{\mathrm{alg}}
\newcommand{\sep}{\mathrm{sep}}
\newcommand{\fin}{\mathrm{fin}}

\newcommand{\qf}{\mathrm{qf}}

\DeclareMathOperator{\Aut}{Aut}
\DeclareMathOperator{\Frac}{Frac}
\DeclareMathOperator{\Hom}{Hom}

\DeclareMathOperator{\Diag}{Diag}
\DeclareMathOperator{\id}{id}
\DeclareMathOperator{\GL}{GL}
\DeclareMathOperator{\Gal}{Gal}
\DeclareMathOperator{\Sub}{Sub}
\DeclareMathOperator{\Disc}{Disc}

\DeclareMathOperator{\Ext}{Ext}

\hypersetup{
  pdftitle={A Dichotomy for ∗-Saturated Pseudo-Existentially Closed G-Fields},
  pdfauthor={Makoto Yanagawa},
  pdfsubject={Group actions on fields, pseudo-existential closedness, and model companions}
}

\title{A Dichotomy for \(\ast\)-Saturated Pseudo-Existentially Closed \(G\)-Fields}
\author{Makoto Yanagawa}
\date{}
\begin{document}
\maketitle
\vspace{-1.25em}
\begin{abstract}
  For a group \(G\), we prove the following dichotomy.
  There exists a \(\ast\)-saturated pseudo-existentially closed (p.e.c.) \(G\)-field if and only if \(G\) is locally free or locally finite.
  Here \(\ast\)-saturation means realizing every parameter-free universal type in finitely many variables.
  Using this dichotomy, we show that the theory of \(G\)-fields has a model companion if and only if there is a \(\ast\)-saturated bounded p.e.c.~\(G\)-field.
  Equivalently, either \(G\) is locally free or \(G\) is locally finite and satisfies \(\mathsf B(G)\).
  The condition \(\mathsf B(G)\) means that, for each prime \(p\), the number of continuous homomorphisms from the kernel of the universal Frattini cover of \(H\) to \(\FF_p\) is bounded as \(H\) ranges over the finite subgroups of \(G\).
  All these results also hold in every fixed characteristic.
\end{abstract}

{\footnotesize\centering
  \par}

\setcounter{tocdepth}{2}
\begingroup\small\tableofcontents\endgroup

\section{Introduction}\label{sec:introduction}
Let \(G\) be a group.
A \(G\)-field is a field endowed with an action of \(G\) by automorphisms.
Pseudo-existentially closed (p.e.c.) \(G\)-fields exist in every characteristic (\cref{prop:regular-pec-extension}).
In general, however, one cannot also require \(\aleph_0\)-saturation.
For instance, under suitable cyclotomic assumptions, there is no \(\aleph_0\)-saturated p.e.c.~\(G\)-field for \(G=\ZZ^2\) \cite[Theorem~6.7]{BeyarslanKowalski2023} or for \(G=\mathrm{BS}(m,n)\) with \(m,n\in\ZZ\setminus\{0\}\) \cite[Corollary~6.3]{YanagawaBS2026}.

The difficulty with the usual construction of a saturated model by an elementary chain is that pseudo-existential closedness need not pass to elementary extensions.
Even for \(G=\ZZ\), some p.e.c.~\(G\)-fields have no p.e.c.~elementary extension satisfying the weaker condition of \(\ast\)-saturation (see the proof of \cref{thm:pec-elementarity}).
Yet \(\aleph_0\)-saturated p.e.c.~\(\ZZ\)-fields do exist.
Indeed, the theory of \(\ZZ\)-fields has a model companion, \(\mathrm{ACFA}\)~\cite{Macintyre1997}, and every \(\aleph_0\)-saturated model of \(\mathrm{ACFA}\) is existentially closed and hence p.e.c.

We therefore ask for which groups \(G\) there exists a \(\ast\)-saturated p.e.c.~\(G\)-field.
In answer to this question, we prove that there exists a \(\ast\)-saturated p.e.c.~\(G\)-field if and only if \(G\) is locally free or locally finite.
Using this dichotomy, we characterize the groups \(G\) for which the theory of \(G\)-fields has a model companion \(G\TCF\).

\subsection{Main theorems}\label{subsec:main-results}
The language \(\LL_G\) of \(G\)-fields is the language of rings with a unary function symbol \(\sigma_g\) for each \(g\in G\), interpreted as \(x\mapsto g\cdot x\).
A \(G\)-field \(K\) is \emph{existentially closed} (e.c.) if every existential \(\LL_G\)-sentence over \(K\) true in a \(G\)-field extension of \(K\) holds in \(K\).
For \emph{pseudo-existential closedness} we require this only for regular \(G\)-field extensions \(L/K\), i.e., separable extensions with \(K\) relatively algebraically closed in \(L\).

We use the following weak form of saturation due to Simmons \cite{Simmons1972}.
Let \(M\) be an \(\LL\)-structure and \(\bar x\) a finite tuple of variables.
We call a set \(\Sigma(\bar x)\) of parameter-free universal \(\LL\)-formulas a \emph{universal type in \(M\)} if \(\Sigma(\bar x)\) is finitely satisfiable in \(M\).
We say that \(M\) is \emph{\(\ast\)-saturated} if \(M\) realizes every universal type in \(M\).

\begin{introtheorem}[{\cref{thm:star-pec-classification}}]\label{thm:intro-star-pec}
  Let \(G\) be a group and let \(\chi\) be zero or a prime.
  There is a \(\ast\)-saturated p.e.c.~\(G\)-field of characteristic \(\chi\) if and only if \(G\) is locally free or locally finite.
\end{introtheorem}

What properties of the underlying field does \(\ast\)-saturation force?
A field is \emph{bounded} if it has only finitely many extensions of each finite degree in a fixed separable closure.
Adapting an argument of Beyarslan and Kowalski, we show that every \(\ast\)-saturated e.c.~\(G\)-field is bounded (\cref{cor:star-ec-boundedness}).

For p.e.c.~\(G\)-fields, the answer depends on \(G\).
If \(G\) is not locally finite, every \(\ast\)-saturated p.e.c.~\(G\)-field is even separably closed (\cref{thm:torsion-dichotomy,thm:separable-closure}).
For locally finite \(G\), however, there need not exist a bounded p.e.c.~\(G\)-field at all.

We therefore ask which locally finite groups \(G\) admit a bounded p.e.c.~\(G\)-field.
We write \(H\leq_{\fin}G\) if \(H\) is a finite subgroup of \(G\).
For each \(H\leq_{\fin}G\), let \(\mathcal K_H\) be the kernel of the universal Frattini cover of \(H\).
For any p.e.c.~\(G\)-field \(K\), the absolute Galois group \(\Gal(K)\) admits a continuous surjection onto \(\mathcal K_H\) (\cref{lem:finite-action-cover}).
If \(K\) is bounded, then for each prime \(p\) there are only finitely many continuous characters \(\Gal(K)\to\FF_p\).
Pullback along the surjection gives a uniform bound on the number of continuous characters \(\mathcal K_H\to\FF_p\) as \(H\) varies.

For any group \(G\) and any prime \(p\), put
\[
  r_p(G):=\sup_{H\leq_{\fin}G}\dim_{\FF_p}\Hom_{\mathrm{cts}}(\mathcal K_H,\FF_p).
\]
We say that \(G\) satisfies \(\mathsf B(G)\) if \(r_p(G)<\aleph_0\) for every prime \(p\).
Let \(\widehat F_n(p)\) denote the free pro-\(p\) group of rank \(n\), with \(\widehat F_0(p)=1\).
If \(G\) is torsion-free, then \(r_p(G)=0\) for every prime \(p\), so \(\mathsf B(G)\) holds.
For an arbitrary group \(G\), the existence of a bounded p.e.c.~\(G\)-field implies \(\mathsf B(G)\) (\cref{prop:bounded-pec-frattini-bound}).

\begin{introtheorem}[{\cref{cor:local-galois-boundedness}}]
  \label{thm:intro-bounded-pec}
  Suppose that \(G\) is locally finite.
  If \(\mathsf B(G)\) holds, then every e.c.~\(G\)-field \(K\) is bounded and
  \[
    \Gal(K)\cong\prod_p\widehat F_{r_p(G)}(p).
  \]
\end{introtheorem}

Since every group \(G\) admits an e.c.~\(G\)-field (\cref{fact:ec-extension}), a locally finite group \(G\) admits a bounded p.e.c.~\(G\)-field if and only if \(\mathsf B(G)\) holds.

Write \(G\TF\) for the theory of \(G\)-fields and \(G\TCF\) for its model companion, when it exists.
In characteristic \(\chi\) we write \(G\TF_\chi\) and \(G\TCF_\chi\), respectively.
If \(G\TCF\) exists, it has a \(\ast\)-saturated model.
Every \(\ast\)-saturated model of \(G\TCF\) is e.c., hence bounded by \cref{cor:star-ec-boundedness}.
We will show that a \(\ast\)-saturated bounded p.e.c.~\(G\)-field already suffices for \(G\TCF\) to exist.

\begin{introtheorem}[{\cref{thm:model-companion-classification,cor:unrestricted-companion}}]\label{thm:intro-companion}
  For any \(G\), the following are equivalent.
  \begin{enumerate}
    \item \(G\TCF\) exists.
    \item There is a \(\ast\)-saturated bounded p.e.c.~\(G\)-field.
    \item\label{it:intro-companion-group-condition} Either \(G\) is locally free, or \(G\) is locally finite and satisfies \(\mathsf B(G)\).
  \end{enumerate}
  The equivalence holds in every fixed characteristic \(\chi\), including zero, with \(G\TCF_\chi\) in (i) and a field of characteristic \(\chi\) in (ii).
\end{introtheorem}

\begin{introcorollary}[{\cref{cor:unrestricted-companion,cor:finitely-generated-classification}}]
  Let \(G\) be finitely generated.
  Then \(G\TCF\) exists if and only if \(G\) is finite or free.
  The same holds in every fixed characteristic.
\end{introcorollary}

The group-theoretic condition in \cref{thm:intro-companion}~\ref{it:intro-companion-group-condition} passes to subgroups, since \(r_p(H)\leq r_p(G)\) for \(H\leq G\).
Thus if \(G\TCF\) exists, then \(H\TCF\) exists for every subgroup \(H\leq G\).

Condition~(ii) of \cref{thm:intro-companion} is equivalent to the existence of a \(\ast\)-saturated e.c.~\(G\)-field (\cref{thm:model-companion-classification}), although the field in~(ii) need not itself be e.c.\ (\cref{rem:star-bounded-pec-not-ec}).

To see why boundedness matters, consider the group \(G=\bigoplus_{n<\omega}C_p\), where \(C_p\) is cyclic of prime order \(p\).
Beyarslan and Kowalski \cite[Theorem~6.5]{BeyarslanKowalski2023} proved that \(G\TCF\) does not exist.
Since \(G\) is locally finite, \cref{thm:intro-star-pec} gives a \(\ast\)-saturated p.e.c.~\(G\)-field in every characteristic.
On the other hand, \(G\) contains \(C_p^m\) for every \(m\geq1\), so \(r_p(G)=\aleph_0\) by \cref{fact:finite-p-rank-formula}.
Thus no bounded p.e.c.~\(G\)-field exists (\cref{prop:bounded-pec-frattini-bound}).

Let \(k_\chi\) be the prime field of characteristic \(\chi\).
If \(G\TCF_\chi\) exists, the theory of left \(k_\chi[G]\)-modules also has a model companion (\cref{cor:field-companion-module-companion}).
The converse fails for \(G=\bigoplus_{n<\omega}C_p\).
For the module theory it suffices that there be a \(\ast\)-saturated p.e.c.~\(G\)-field of characteristic \(\chi\) (\cref{prop:star-pec-coherence,fact:module-companion-coherence}).

In \(\mathsf B(G)\) the bound may depend on \(p\).
For \(G=\bigoplus_p\mathrm{UT}_3(\FF_p)\), where \(\mathrm{UT}_3(\FF_p)\) is the group of upper unitriangular \(3\times3\) matrices over \(\FF_p\), we have \(r_p(G)=p^3+1\) for every prime \(p\) (\cref{ex:primewise-unbounded-ranks}).
Thus \(G\TCF_\chi\) exists and every model \(K\) has \(\Gal(K)\cong\prod_p\widehat F_{p^3+1}(p)\).

\subsection{Relation to earlier work}\label{subsec:earlier-work}
Hoffmann \cite[Question~2.9]{Hoffmann2019} asked for which theories \(T\) and groups \(G\) the theory of \(G\)-actions on models of \(T\) has a model companion.
\Cref{thm:intro-companion} answers the question for fields.

For fields with one automorphism, Macintyre \cite[Theorem~2]{Macintyre1997} proved the existence of the model companion \(\mathrm{ACFA}\), and Chatzidakis and Hrushovski \cite{ChatzidakisHrushovski1999} developed its model theory.
For two commuting automorphisms, Hrushovski proved that no model companion exists (see \cite[Theorem~3.2]{Kikyo2004} for a published proof).

\(G\TCF\) exists for finite groups \cite[Theorem~2.10]{HoffmannKowalski2018} and for free groups of finite rank \cite[Theorem~16]{Sjogren2005}.
Beyarslan and Kowalski \cite[Corollary~3.8 and Question~4.6]{BeyarslanKowalski2024} proved the finite-or-free criterion for finitely generated virtually free groups and asked whether it holds for all finitely generated groups.
We prove that it does, with or without a fixed characteristic (\cref{cor:unrestricted-companion,cor:finitely-generated-classification}).

The finite-or-free criterion for finitely generated groups is also stated in Peng's preprint, both without fixing the characteristic and in each fixed positive characteristic.
For arbitrary \(G\), Peng states that in both cases the existence of a model companion implies that \(G\) is locally free or locally finite and that a model companion exists for every finitely generated subgroup of \(G\) \cite[Theorem~1.1 and Corollary~1.3]{Peng2026}.
We prove that existence passes to all subgroups (\cref{subsec:answers}).

For finitely generated \(G\), Beyarslan and Kowalski \cite[Theorem~3.7 and Remark~4.7]{BeyarslanKowalski2024} ruled out \(G\TCF\) when the kernel of the universal Frattini cover of the profinite completion \(\widehat G\) has infinitely many open subgroups of some fixed index.
For Higman's group the criterion is inconclusive, since \(\widehat G\) is trivial.

The author proved in \cite[Theorem~7.2]{YanagawaBS2026} that \(G\TCF\) does not exist if \(G\) contains a Baumslag--Solitar group \(\mathrm{BS}(m,n)\) with \(mn\ne0\).
Examples include Higman's group and all groups containing \(\ZZ^2=\mathrm{BS}(1,1)\).
We extend the p.e.c.~argument for Baumslag--Solitar groups to subgroups \(H_i\) containing \(H\) and converging to \(H\), using nonzero classes in \(H^2(H_i,\FF_p)\) that restrict to zero on \(H\) (\cref{thm:cohomological-obstruction}).

Medvedev's proof that \(\QQ\TCF\) exists \cite[Theorem~1]{Medvedev2015} extends to all subgroups of \((\QQ,+)\).
For torsion abelian \(G\), Beyarslan and Kowalski \cite[Theorem~1.1]{BeyarslanKowalski2023} proved that \(G\TCF\) exists exactly when each primary component is finite or a Pr\"ufer group.
\Cref{cor:abelian-classification} completes the abelian case.
In \cref{subsec:answers} we verify the list of forbidden subgroups proposed by Beyarslan and Kowalski.

Beyarslan and Kowalski also computed \(\Gal(K)\) for \(K\models G\TCF\) when \(G\) is torsion abelian \cite[Theorems~3.2 and~5.3(3), Remark~5.5(1)]{BeyarslanKowalski2023}.
\Cref{thm:intro-bounded-pec} extends their formula to all locally finite groups satisfying \(\mathsf B(G)\).
For arbitrary \(G\) and every e.c.~\(G\)-field \(K\), we show that \(\Gal(K)\) is a direct product of free pro-\(p\) groups and hence pronilpotent (\cref{prop:ec-galois-free-decomposition}).

\Needspace{7\baselineskip}
Let \(K\) be a \(\ast\)-saturated e.c.~\(G\)-field.
By Simmons's argument, every model of \(\operatorname{Th}_{\LL_G}(K)\) is e.c.\ (\cref{lem:ec-elementary-component}).
We extend a compactness argument of Beyarslan and Kowalski \cite[Lemma~3.5 and the proof of Theorem~3.7]{BeyarslanKowalski2024} to groups of arbitrary cardinality.
For each \(n\geq1\), the number of separable extensions of \(L\) of degree \(n\) in \(L^\sep\) is uniformly bounded as \(L\) ranges over the models of \(\operatorname{Th}_{\LL_G}(K)\) (\cref{lem:elementary-closed-boundedness,cor:star-ec-boundedness}).

The e.c.~\(G\)-fields form an elementary class if and only if \(G\TCF\) exists (\cref{fact:model-companion-criterion}).
For finitely generated virtually free \(G\), Beyarslan and Kowalski asked whether the p.e.c.~\(G\)-fields form an elementary class.
We prove that for arbitrary \(G\) the class of p.e.c.~\(G\)-fields is elementary if and only if \(G\) is locally finite (\cref{thm:pec-elementarity}).

\subsection{Proof strategy and organization}\label{subsec:organization}
\begin{figure}[t]
  \centering
  \begin{tikzpicture}[
      x=1mm,y=1mm,font=\normalsize,
      box/.style={draw,align=center,line width=.45pt,inner sep=1pt,outer sep=0pt,
        minimum width=73mm,minimum height=8mm},
      full/.style={box,minimum width=152mm},
      option/.style={box,minimum width=31mm},
      pathline/.style={line width=.45pt,line join=miter,line cap=butt},
      arrow/.style={pathline,-{Latex[length=1.85mm,width=1.25mm]},shorten >=.7pt},
      tag/.style={font=\small,inner sep=3pt}
    ]
    \node[full] (start) at (0,0) {\(G\TCF\) exists};
    \node[full] (ec) at (0,-16) {There is a \(\ast\)-saturated e.c.~\(G\)-field};
    \node[box] (sat) at (-39.5,-35) {There is a \(\ast\)-saturated p.e.c.~\(G\)-field};
    \node[box] (bd) at (39.5,-35) {There is a bounded p.e.c.~\(G\)-field};

    \node[box,dash pattern=on 3pt off 2.5pt,minimum height=12.5mm] (local) at (-39.5,-52.5) {};
    \node[option] (free) at (-58.5,-52.5) {\(G\) is locally free};
    \node[font=\itshape] at (-39.5,-52.5) {or};
    \node[option] (finite) at (-20.5,-52.5) {\(G\) is locally finite};
    \node[box] (bound) at (39.5,-52.5) {\(\mathsf B(G)\) holds};

    \node[box] (af) at (-39.5,-73) {\(\mathsf{AF}_G\)};
    \node[box] (ag) at (39.5,-73) {\(\mathsf{AG}_G\)};
    \node[font=\small,anchor=east,inner xsep=3mm] at (af.east) {Def.~\ref{def:locally-free-axioms}};
    \node[font=\small,anchor=east,inner xsep=3mm] at (ag.east) {Def.~\ref{def:local-galois-axioms}};
    \node[full] (end) at (0,-89) {\(G\TCF\) exists};

    \draw[arrow] (start.south) -- node[tag,right] {\ref{fact:model-companion-criterion}} (ec.north);
    \coordinate (fork) at (0,-25);
    \draw[pathline] (ec.south) -- (fork);
    \draw[arrow] (fork) -| (sat.north);
    \draw[arrow] (fork) -| (bd.north) node[tag,pos=.75,right] {\ref{cor:star-ec-boundedness}};
    \draw[arrow] (sat.south) -- node[tag,right] {\ref{thm:local-dichotomy}} (local.north);
    \draw[arrow] (bd.south) -- (bd.south |- local.north)
      node[tag,midway,right] {\ref{prop:bounded-pec-frattini-bound}} -- (bound.north);

    \coordinate (join) at (39.5,-63);
    \foreach \branch in {free,finite}{
      \draw[white,line width=2.5mm] ([yshift=-1.6mm]\branch.south) -- (\branch.south |- join);
    }
    \draw[arrow] (free.south) |- (af.north |- join) -- (af.north);
    \draw[pathline] (finite.south) |- (join) -| ([xshift=19mm]bound.south);
    \draw[arrow] (join) -- (ag.north);
    \draw[arrow] (af.south) -- node[tag,right] {\ref{thm:locally-free-companion}} (af.south |- end.north);
    \draw[arrow] (ag.south) -- node[tag,right] {\ref{thm:local-galois-companion}} (ag.south |- end.north);
  \end{tikzpicture}
  \captionsetup{skip=14pt}
  \caption{Outline of the proof of \cref{thm:intro-companion}.}
  \label{fig:proof-overview}
\end{figure}
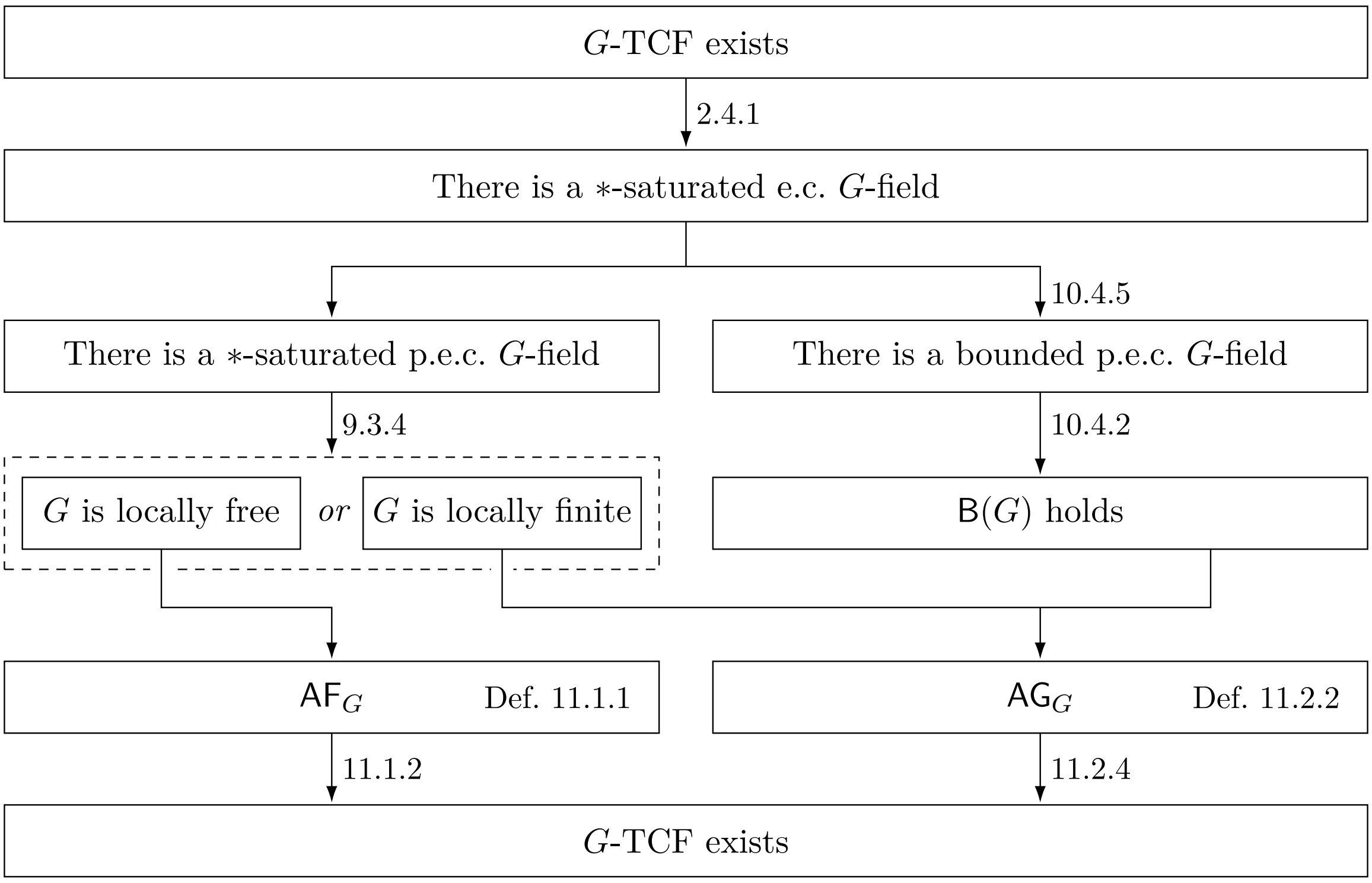

Figure~\ref{fig:proof-overview} outlines the proof of \cref{thm:intro-companion}.
For (i)\(\Rightarrow\)(ii) we take a \(\ast\)-saturated model of \(G\TCF\).
For (ii)\(\Rightarrow\)(iii), it suffices to have a \(\ast\)-saturated p.e.c.~\(G\)-field \(K\) and a bounded p.e.c.~\(G\)-field \(L\), possibly of different characteristics (\cref{thm:model-companion-classification}).

On the left, suppose \(G\) is not locally finite.
We use the cohomological obstruction of \cref{sec:cohomological-obstructions} and descent to fixed fields to prove that \(G\) is torsion-free (\cref{sec:torsion-dichotomy}).
Restriction to subgroups preserves \(\ast\)-saturation and pseudo-existential closedness (\cref{cor:subgroup-descent}), though it need not preserve existential closedness.
We restrict the action on \(K\) to an infinite cyclic subgroup.
The obstruction rules out proper finite separable extensions of \(K\) to which the cyclic action extends.
In \cref{sec:separable-closedness} we use characteristic polynomials to show that any proper finite separable extension would yield a set of parameter-free universal formulas that is finitely satisfiable in \(K\) but has no realization in \(K\).

Thus \(K\) is separably closed and has no cyclic extensions of prime degree.
For each finitely generated \(H\leq G\), the augmentation ideal of \(\FF_p[H]\) is therefore flat for every prime \(p\) (\cref{sec:cyclic-closedness-flatness}).
The additive reduct of \(K\) gives coherence of \(k_\chi[H]\), where \(\chi=\operatorname{char} K\) (\cref{sec:additive-reducts-coherence}).
In positive characteristic we take \(p=\chi\) to deduce that \(H\) is free.
In characteristic zero we first prove local freeness for the kernel of the action of \(H\) on the \(2\)-power roots of unity and then deduce freeness of \(H\) using coefficients in \(\FF_3\) (\cref{sec:local-dichotomy}).

Conversely, if \(G\) is locally free or locally finite, every elementary extension of an e.c.~\(G\)-field is p.e.c.\ (\cref{subsec:star-pec-existence}).
Taking a \(\ast\)-saturated elementary extension proves \cref{thm:intro-star-pec}.

On the right, the surjections \(\Gal(L)\twoheadrightarrow\mathcal K_H\) for finite \(H\leq G\) give \(\mathsf B(G)\) by boundedness of \(L\) (\cref{prop:bounded-pec-frattini-bound}).

To prove \cref{thm:intro-bounded-pec}, suppose that \(G\) is locally finite and let \(M\) be any e.c.~\(G\)-field.
By \cref{prop:finite-galois-quotients}, a finite group \(Q\) is a continuous quotient of \(\Gal(M)\) if and only if it is a continuous quotient of \(\mathcal K_H\) for some finite subgroup \(H\leq G\).
Under \(\mathsf B(G)\), taking \(Q=(C_p)^m\) for \(m\geq1\) shows that the free pro-\(p\) factor of \(\Gal(M)\) has rank \(r_p(G)\) for every prime \(p\).

For (iii)\(\Rightarrow\)(i) we axiomatize the e.c.~\(G\)-fields (\cref{sec:main-classification}).
For locally free \(G\), \(\mathsf{AF}_G\) requires existential closedness for every finitely generated subgroup (\cref{def:locally-free-axioms}).
For locally finite \(G\) satisfying \(\mathsf B(G)\), \(\mathsf{AG}_G\) excludes nonnilpotent finite groups and the groups \((C_p)^{r_p(G)+1}\) as Galois groups over perfect p.e.c.~\(G\)-fields (\cref{def:local-galois-axioms}).
Adding the axioms for characteristic \(\chi\) gives \(G\TCF_\chi\) (\cref{lem:companion-characteristic}).

\Needspace{10\baselineskip}
\section{Preliminaries}\label{sec:preliminaries}
We recall basic results on \(G\)-fields and some consequences of standard constructions. For existentially closed models, model completeness, and model companions, we follow \cite[Chapter~8]{Hodges1993}.

\subsection{Notation and basic definitions}\label{subsec:notation}
Let \(G\) be a group.
A \emph{\(G\)-field} is a field \(K\) with a homomorphism \(G\to\Aut(K)\).
We do not assume that the action is faithful.

We work in the language
\[
  \LL_G=\{0,1,+,-,\cdot\}\cup\{\sigma_g:g\in G\}.
\]
We take \(G\TF\) to consist of the field axioms, the axioms saying that each \(\sigma_g\) is an automorphism, and the identities \(\sigma_{1_G}=\id\) and \(\sigma_g\sigma_h=\sigma_{gh}\) for \(g,h\in G\).
We denote the model companion of \(G\TF\), when it exists, by \(G\TCF\).
By definition, \((G\TCF)_\forall=(G\TF)_\forall\) and \(G\TCF\) is model complete.

In a \(G\)-field \(K\), each unary function symbol \(\sigma _{g}\) is interpreted as the image \(\sigma _{g}^{K}\) of \(g\) in \(\operatorname{Aut}(K)\), which we simply denote by \(\sigma _{g}\) when the context is clear.

Restricting the action of \(G\) to a subgroup \(H \leq G\) makes \(K\) into an \(H\)-field viewed as an \(\LL_H\)-structure, called the \emph{\(H\)-reduct} of \(K\).
For a \(G\)-field \(K\) and a surjective homomorphism \(\pi\colon G'\twoheadrightarrow G\), let \(K_\pi\) denote the field \(K\) with the \(G'\)-action
\[
  \sigma_{g'}^{K_\pi}:=\sigma_{\pi(g')}^K\quad(g'\in G').
\]

For any \(G\)-field \(K\), we define its \emph{fixed field} by
\[
  K^{G}=\{a\in K:\sigma _{g}(a)=a\text{\ for\ every\ }g\in G\},
\]
and similarly write \(K^{H}\) for the fixed field of a subgroup \(H \leq G\).

A \emph{\(G\)-field embedding} is a field embedding that commutes with the action of \(G\).
An embedding \emph{over \(K\)} fixes \(K\) pointwise.
We write \(K\subseteq_G L\) if the inclusion is a \(G\)-field embedding and \(K\preceq_G L\) if it is elementary in \(\LL_G\).

When forming a compositum, we take the fields in a common overfield \(\Omega\).
For subfields \(K,L_1,\ldots,L_n\) of \(\Omega\), put
\[
  \Aut(L_1,\ldots,L_n/K)
  :=\{\tau\in\Aut(KL_1\cdots L_n/K):\tau(L_i)=L_i\text{ for all }i\}.
\]
We call an element \(\tau\) of \(\Aut(L_1,\ldots,L_n/K)\) a \emph{simultaneous automorphism} of \(L_1,\ldots,L_n\) over \(K\).
Thus \(\tau\) fixes \(K\) pointwise and each \(L_i\) setwise.
We omit the base field when it is the prime field.
For \(K\subseteq L\), we have \(\Aut(L,K)=\Aut(K,L)=\{\tau\in\Aut(L):\tau(K)=K\}\), whereas \(\Aut(L/K)\) fixes \(K\) pointwise.
Thus restriction to \(K\) gives the exact sequence
\[
  1 \longrightarrow
  \Aut(L/K) \longrightarrow
  \Aut(L,K) \xlongrightarrow{\operatorname{res}_K}
  \Aut(K).
\]

For a separable closure \(K^\sep\) of \(K\), write \(\Gal(K)=\Gal(K^\sep/K)\).
For \(K\subseteq L\), we choose compatible separable closures \(K^\sep\subseteq L^\sep\) when taking restrictions.

\begin{definition}\label{def:regular}
  A field extension \(L/K\) is \emph{regular} if \(L\otimes_K K^\alg\) is an integral domain, where \(K^\alg\) is an algebraic closure of \(K\).
\end{definition}

Equivalently, \(L/K\) is separable and \(K\) is relatively algebraically closed in \(L\) \cite[Lemma~2.6.4]{FriedJarden2008}.

\Needspace{11\baselineskip}
\begin{definition}\label{def:ec-pec-closed}
  Let \(L/K\) be a \(G\)-field extension.
  We say that \(K\) is \emph{existentially closed in~\(L\)} if every existential \(\LL_G\)-sentence with parameters from \(K\) that holds in \(L\) also holds in \(K\).

  A \(G\)-field \(K\) is
  \begin{enumerate}
    \item \emph{existentially closed} (e.c.) if it is existentially closed in every \(G\)-field extension;
    \item \emph{pseudo-existentially closed} (p.e.c.) if it is e.c.~in every regular \(G\)-field extension;
    \item \emph{\(G\)-closed} if it has no proper algebraic \(G\)-field extension;
    \item \emph{separably \(G\)-closed} if it has no proper separable algebraic \(G\)-field extension.
  \end{enumerate}
\end{definition}

The notion of a p.e.c.~\(G\)-field is due to Hrushovski \cite[Definition~2.1]{BeyarslanKowalski2023}.

\begin{definition}[{\cite[p.~295]{Simmons1972}}]\label{def:star-saturation}
  Let \(\LL\) be a first-order language. An \(\LL\)-structure \(M\) is \emph{\(\ast \)-saturated} if every set \(\Sigma(\bar x)\) of parameter-free universal \(\LL\)-formulas (in a finite tuple of variables \(\bar x\)) that is finitely satisfiable in \(M\) is realized in \(M\).
\end{definition}

By compactness, every structure has a \(\ast\)-saturated elementary extension.

\subsection{Regular extensions and p.e.c.~constructions}\label{subsec:regular-extensions}

Let \(F\) be a subfield of \(K\cap L\).
We say that \(K\) and \(L\) are \emph{linearly disjoint} over \(F\) if the multiplication map
\[
  K\otimes_F L\longrightarrow KL,\quad x\otimes y\longmapsto xy
\]
is injective.
If \(K\) and \(L\) are linearly disjoint over \(F\), then \(K\cap L=F\) and \(KL\cong\Frac(K\otimes_F L)\).
Moreover, the following diagram is a pullback of groups.
\[
  \begin{tikzcd}[column sep=4em]
    \Aut(K,L) \arrow[r,"\operatorname{res}_K"] \arrow[d,"\operatorname{res}_L"']
    & \Aut(K,F) \arrow[d,"\operatorname{res}_F"] \\
    \Aut(L,F) \arrow[r,"\operatorname{res}_F"'] & \Aut(F)
  \end{tikzcd}
\]
Indeed, for \(\sigma\in \Aut(K,F)\) and \(\tau\in \Aut(L,F)\), if \(\sigma|_F=\tau|_F\), then the map
\[
  x\otimes y\longmapsto\sigma(x)\otimes\tau(y)
\]
is a well-defined ring automorphism of \(K\otimes_F L\)
and extends uniquely to a simultaneous automorphism of \(K\) and \(L\) inducing \(\sigma\) on \(K\) and \(\tau\) on \(L\).

\Needspace{9\baselineskip}
\begin{fact}\label{fact:galois-disjointness}
  Let \(L/K\) be a Galois extension and let \(E/K\) be a field extension.
  The following are equivalent.
  \begin{enumerate}
    \item \(L\) and \(E\) are linearly disjoint over \(K\).
    \item \(L\cap E=K\).
    \item Restriction to \(L\) induces an isomorphism
          \(\Aut(L,E/E)\xrightarrow{\sim}\Gal(L/K)\).
  \end{enumerate}
\end{fact}

\begin{proof}
  Since \(L/K\) is Galois, \(LE/E\) is Galois and \(\Aut(L,E/E)=\Gal(LE/E)\).
  The restriction map \(\Gal(LE/E)\to\Gal(L/K)\) is continuous and injective,
  and its image is closed by compactness and has fixed field \(L\cap E\).
  Thus (ii) and (iii) are equivalent.

  If (ii) holds, then \(L_0\cap E=K\) for every finite Galois subextension \(L_0/K\) of \(L/K\).
  As above, restriction gives \(\Gal(L_0E/E)\cong\Gal(L_0/K)\).
  Thus \([L_0E:E]=[L_0:K]\), so multiplication induces an isomorphism \(L_0\otimes_K E\xrightarrow{\sim}L_0E\).
  Every finite subset of \(L\) lies in a finite Galois subextension \(L_0/K\) of \(L/K\), so multiplication is injective on \(L\otimes_K E\) as well.
  Conversely, (i) implies \(L\cap E=K\).
\end{proof}

\Needspace{9\baselineskip}
\begin{fact}\label{fact:regular-restriction}
  Let \(L/K\) be a separable field extension.
  The following are equivalent.
  \begin{enumerate}
    \item \(L/K\) is regular.
    \item The restriction map \(\Gal(L)\to\Gal(K)\) is surjective.
    \item \(L\) and \(E\) are linearly disjoint over \(K\) for every Galois extension \(E/K\).
  \end{enumerate}
\end{fact}

\begin{proof}
  Choose \(K^\sep\subseteq L^\sep\). Restriction to \(K^\sep\) factors as
  \[
    \Gal(L)\longtwoheadrightarrow\Gal(LK^\sep/L)\longhookrightarrow\Gal(K).
  \]
  The first map is surjective since every \(L\)-automorphism of \(LK^\sep\) extends to \(L^\sep\).
  By \cref{fact:galois-disjointness} applied to \(K^\sep/K\) and \(L/K\), the second map is surjective if and only if \(L\cap K^\sep=K\).
  Since \(L/K\) is separable, every element of \(L\) algebraic over \(K\) lies in \(K^\sep\).
  Thus \(L\cap K^\sep=K\) is equivalent to (i).
  By \cref{fact:galois-disjointness}, it is also equivalent to (iii), since every Galois extension of \(K\) embeds over \(K\) in \(K^\sep\).
\end{proof}

\begin{fact}[{cf.\ \cite[Corollary~2.6.5, Lemma~2.6.7 and Corollary~2.6.8]{FriedJarden2008}}]\label{fact:regular-operations}
  Let \(F\) be a field.
  \begin{enumerate}
    \item\label{it:regular-base-change} If \(K/F\) is regular and \(L/F\) is a field extension, then \(K\otimes_F L\) is an integral domain and \(\Frac(K\otimes_F L)/L\) is regular.
    \item\label{it:regular-intermediate} Every intermediate field of a regular extension of \(F\) is regular over \(F\).
    \item\label{it:regular-composition} Towers of regular extensions are regular, and so are directed unions of regular extensions of \(F\).
    \item\label{it:regular-family} If \(K_i/F\) is regular for every \(i\), then the tensor product \(\bigotimes_i K_i\) over \(F\) is an integral domain and its fraction field is regular over \(F\).
  \end{enumerate}
\end{fact}

For \ref{it:regular-composition} and \ref{it:regular-family}, we use the fact that tensoring with \(F^\alg\) commutes with directed colimits.

In the setting of \cref{fact:regular-operations}~\ref{it:regular-base-change}, suppose further that \(K/F\) and \(L/F\) are \(G\)-field extensions.
Then the diagonal action \(\sigma_g(a\otimes b)=\sigma_g(a)\otimes\sigma_g(b)\) on \(K\otimes_F L\) extends uniquely to its fraction field \(\Frac(K\otimes_F L)\), and the canonical embeddings of \(K\) and \(L\) into \(\Frac(K\otimes_F L)\) are \(G\)-field embeddings over \(F\).
In \ref{it:regular-family} we also allow \(G\) to permute the factors.

Let \(K\) be a \(G\)-field and \(\Lambda\) a \(G\)-set.
A \emph{\(G\)-equivariant family of \(K\)-algebras over \(\Lambda\)} consists of commutative unital \(K\)-algebras \(\mathcal F(\lambda)\) for \(\lambda\in\Lambda\) and an action of \(G\) on \(\bigsqcup_\lambda\mathcal F(\lambda)\).
We require each \(g\in G\) to restrict to a ring isomorphism \(\mathcal F(\lambda)\to\mathcal F(g\lambda)\) satisfying
\[
  g(ab)=\sigma_g(a)g(b)\quad(a\in K,\ b\in\mathcal F(\lambda)).
\]
For finite \(U\subseteq\Lambda\), let \(\mathcal F_U=\bigotimes_{\lambda\in U}\mathcal F(\lambda)\), where the tensor product is over \(K\) and \(\mathcal F_\varnothing=K\).
Set \(\mathcal F_\Lambda=\varinjlim_U\mathcal F_U\), with transition maps that insert \(1\) in the new factors.
Then \(G\) acts on \(\mathcal F_\Lambda\) by \(\sigma_g\)-semilinear ring automorphisms, via
\[
  g\Bigl(\bigotimes_{\lambda\in U}b_\lambda\Bigr)=\bigotimes_{\lambda\in U}g(b_\lambda)\in\mathcal F_{gU}.
\]

\begin{lemma}\label{lem:equivariant-tensor-fields}
  Let \(K/F\) be a \(G\)-field extension and \(\mathcal F\) a \(G\)-equivariant family of \(K\)-algebras over \(\Lambda\).
  If \(\mathcal F_U\otimes_F F^\alg\) is an integral domain for every finite \(U\subseteq\Lambda\), then \(\mathcal F_\Lambda\) is an integral domain and \(\Frac(\mathcal F_\Lambda)\) is a regular \(G\)-field extension of \(F\).
\end{lemma}

\begin{proof}
  For \(U\subseteq V\) finite, \(\mathcal F_{V\setminus U}\ne0\) by hypothesis.
  Thus \(x\mapsto x\otimes1\) embeds \(\mathcal F_U\) into \(\mathcal F_U\otimes_K\mathcal F_{V\setminus U}\cong\mathcal F_V\), even after base change to \(F^\alg\).
  Hence \(\mathcal F_\Lambda\otimes_F F^\alg=\varinjlim_U(\mathcal F_U\otimes_F F^\alg)\) is an integral domain, and so are its subring \(\mathcal F_\Lambda\) and its localization \(\Frac(\mathcal F_\Lambda)\otimes_F F^\alg\).
\end{proof}

\begin{proposition}\label{prop:pec-diagram}
  A \(G\)-field \(K\) is p.e.c.~if and only if every regular \(G\)-field extension \(L/K\) has a \(G\)-field embedding over \(K\) into some \(K_1\succeq_GK\).
\end{proposition}

\begin{proof}
  The `if' direction is clear.
  The converse follows from \cite[Theorem~6.5.1]{Hodges1993} applied to each regular \(G\)-field extension \(L/K\).
\end{proof}

In the proof of \cref{thm:intro-star-pec}, we often restrict the action to a finitely generated subgroup of \(G\).
A group \(G\) is \emph{locally free} if every finitely generated subgroup of \(G\) is free, and \emph{locally finite} if every finitely generated subgroup of \(G\) is finite.

Beyarslan and Kowalski \cite[Proposition~2.2]{BeyarslanKowalski2023} proved that pseudo-existential closedness passes to subgroups.
They attribute both the result and its proof to Hrushovski.
For a more detailed proof, see \cite[Lemma~2.2 and Corollary~2.3]{YanagawaBS2026}.

\begin{lemma}\label{lem:regular-induction}
  Let \(H\leq G\), let \(K\) be a \(G\)-field, and let \(L/K\) be a regular \(H\)-field extension.
  Then there are a regular \(G\)-field extension \(E/K\) and an \(H\)-field embedding \(L\hookrightarrow E\) over \(K\).
\end{lemma}

\begin{proof}
  Choose representatives \(s_\lambda\in\lambda\) of the cosets \(\lambda\in G/H\), with \(s_H=1\), and put \(a(g,\lambda)=s_{g\lambda}^{-1}gs_\lambda\in H\).
  Then
  \begin{equation}\label{eq:induction-cocycle}
    a(g_1g_2,\lambda)=a(g_1,g_2\lambda)a(g_2,\lambda).
  \end{equation}
  Let \(\mathcal F(\lambda)=\{[z]_\lambda:z\in L\}\) be a copy of \(L\), made into a regular extension of \(K\) via \(x\mapsto[\sigma_{s_\lambda^{-1}}(x)]_\lambda\), and let
  \begin{equation}\label{eq:induced-action}
    g([z]_\lambda)=[\sigma_{a(g,\lambda)}(z)]_{g\lambda}.
  \end{equation}
  By \eqref{eq:induction-cocycle}, the rule in \eqref{eq:induced-action} defines an action of \(G\).
  Since \(g([\sigma_{s_\lambda^{-1}}(x)]_\lambda)=[\sigma_{s_{g\lambda}^{-1}}(\sigma_g(x))]_{g\lambda}\) for \(x\in K\), \(\mathcal F\) is a \(G\)-equivariant family of \(K\)-algebras over \(G/H\).
  By \cref{fact:regular-operations,lem:equivariant-tensor-fields}, \(E=\Frac(\mathcal F_{G/H})\) is a regular \(G\)-field extension of \(K\).
  As \(s_H=1\) and \(a(h,H)=h\) for \(h\in H\), the map \(z\mapsto[z]_H\) is the required embedding.
\end{proof}

\Needspace{6\baselineskip}
\begin{corollary}[Subgroup descent]\label{cor:subgroup-descent}
  Let \(H\leq G\) and let \(K\) be a \(G\)-field.
  If \(K\) is p.e.c., then so is its \(H\)-reduct.
  Moreover, if \(K\) is \(\ast\)-saturated, then so is its \(H\)-reduct.
\end{corollary}

\begin{proof}
  Suppose that \(K\) is p.e.c. Let \(L/K\) be a regular \(H\)-field extension, and let \(E\) be as in \cref{lem:regular-induction}.
  By \cref{prop:pec-diagram}, \(E\) embeds over \(K\) into some \(K_1\succeq_GK\), so \(L\) embeds over \(K\) into the \(H\)-reduct of \(K_1\), an elementary extension of the \(H\)-reduct of \(K\).
  Now apply \cref{prop:pec-diagram} to \(H\).

  The assertion about \(\ast\)-saturation follows directly from \cref{def:star-saturation}, since every parameter-free universal \(\LL_H\)-formula is also a parameter-free universal \(\LL_G\)-formula.
\end{proof}

\Needspace{5\baselineskip}
\begin{fact}[{\cite[Theorem~8.2.1]{Hodges1993}}]\label{fact:ec-extension}
  Every \(G\)-field embeds into an e.c.~\(G\)-field.
\end{fact}

We adapt the chain construction in the proof of \cref{fact:ec-extension} to obtain a p.e.c.~extension that is regular over the given field.
Beyarslan and Kowalski proved the case \(G=\ZZ\) in characteristic zero \cite[Fact~8.8]{BeyarslanKowalski2026Melnikov}.

\begin{proposition}\label{prop:regular-pec-extension}
  Every \(G\)-field has a regular \(G\)-field extension which is p.e.c.
\end{proposition}

\begin{proof}
  Start with a \(G\)-field \(F_0\).
  Given \(F_n\), let \(\Sigma_n\) be the set of existential \(\LL_G\)-sentences over \(F_n\) that hold in some regular \(G\)-field extension of \(F_n\).
  For each \(\varphi\in\Sigma_n\), choose witnesses for \(\varphi\) in a regular \(G\)-field extension of \(F_n\) and let \(E_\varphi\) be the \(G\)-subfield they generate over \(F_n\).
  Each \(E_\varphi/F_n\) is regular.
  By \cref{fact:regular-operations,lem:equivariant-tensor-fields}, the fraction field \(F_{n+1}\) of the tensor product of the \(E_\varphi\) over \(F_n\), with the diagonal action, is regular over \(F_n\).
  The field \(F_{n+1}\) contains a copy of each \(E_\varphi\) over \(F_n\), so \(F_{n+1}\models\Sigma_n\).

  Then \(K=\bigcup_{n<\omega}F_n\) is regular over \(F_0\).
  If an existential sentence over \(K\) holds in a regular \(G\)-field extension \(L/K\), its parameters lie in some \(F_n\).
  Since \(L/F_n\) is regular, the sentence belongs to \(\Sigma_n\) and holds in \(F_{n+1}\), hence in \(K\).
\end{proof}

\subsection{Fixed fields and pseudo-existential closedness}\label{subsec:fixed-fields}
\begin{fact}[Artin's fixed field theorem {\cite[Lemma~1.3.2]{FriedJarden2008}}]\label{fact:artin-fixed-field}
  Let \(G\) act faithfully on a field \(K\).
  \begin{enumerate}
    \item\label{it:artin-finite} If \(G\) is finite, then \(K/K^G\) is a finite Galois extension with \(\Gal(K/K^G) \cong G\).
          In particular, \([K:K^G]=|G|\).
    \item\label{it:artin-profinite} Suppose that \(G\) is profinite and that \(\operatorname{Stab}_G(x)\) is open in \(G\) for every \(x\in K\).
          Then \(K/K^G\) is Galois and the action induces an isomorphism of topological groups
          \({G\xrightarrow{\sim}\Gal(K/K^G)}\), where \(\Gal(K/K^G)\) has the Krull topology.
  \end{enumerate}
\end{fact}

In \cref{subsec:finite-separable-ascent} we will pass to fixed fields and then recover the original extension by scalar extension.

\begin{lemma}\label{lem:regular-fixed-fields}
  Let \(G\) be a finite group and \(L/K\) a regular \(G\)-field extension.
  Suppose that \(G\) acts faithfully on \(K\).
  Then \(L^G/K^G\) is regular and, for every subgroup \(B\leq G\), multiplication induces an isomorphism
  \[
    K^B\otimes_{K^G}L^G\xlongrightarrow{\sim}L^B,\quad x\otimes y\longmapsto xy.
  \]
\end{lemma}

\begin{proof}
  Since \(G\) acts faithfully on \(K\), it also acts faithfully on \(L\).
  By \cref{fact:artin-fixed-field}~\ref{it:artin-finite}, \(L/L^G\) and \(K/K^G\) are Galois with group \(G\).
  Since \(L/K\) and \(K/K^G\) are separable, so is \(L^G/K^G\).
  If \(x\in L^G\) is algebraic over \(K^G\), then it is algebraic over \(K\) and hence lies in \(K\) by regularity of \(L/K\).
  Thus \(x\in K\cap L^G=K^G\), proving that \(L^G/K^G\) is regular.

  Hence \(L^G\) and \(K\) are linearly disjoint over \(K^G\), so multiplication embeds \(K^B\otimes_{K^G}L^G\) into \(L^B\).
  By Galois theory, \(K^B\otimes_{K^G}L^G\) and \(L^B\) both have dimension \([G:B]\) over \(L^G\).
\end{proof}

\Needspace{11\baselineskip}
Now let \(K\) be a \(G\)-field, \(N\trianglelefteq G\) any normal subgroup and \(\pi\colon G\twoheadrightarrow G/N\) the quotient map.
We have \(\sigma_g(K^N)=K^{gNg^{-1}}=K^N\), and \(N\) fixes \(K^N\) pointwise.
Thus we regard \(K^N\) as a \((G/N)\)-field via the bottom map, given by \(\sigma_{gN}^{K^N}(a)=\sigma_g^K(a)\).
\[
  \begin{tikzcd}[column sep=4em]
    G \arrow[r,"\sigma^K"] \arrow[d,two heads,"\pi"']
    & \Aut(K,K^N) \arrow[d,"\operatorname{res}_{K^N}"] \\
    G/N \arrow[r,"\sigma^{K^N}"'] & \Aut(K^N).
  \end{tikzcd}
\]

\begin{remark}\label{rem:fixed-field-adjunction}
  Let \(N\trianglelefteq G\) and let \(\pi\colon G\twoheadrightarrow G/N\) be the quotient map.
  With equivariant field embeddings as morphisms, \(K\mapsto K_\pi\) is left adjoint to \(L\mapsto L^N\).
  For a \((G/N)\)-field \(K\) and a \(G\)-field \(L\), we have a bijection
  \[
    \Hom_G(K_\pi,L)\xlongrightarrow{\sim}\Hom_{\pi(G)}(K,L^N)
  \]
  natural in \(K\) and \(L\).
  Since \(N\) fixes \(K_\pi\) pointwise, each \(G\)-field embedding \(f\colon K_\pi\hookrightarrow L\) has image in \(L^N\).
  We send \(f\) to the same map with codomain \(L^N\).
  The inverse is composition with the inclusion \(L^N\hookrightarrow L\).
\end{remark}

\Needspace{6\baselineskip}
\begin{proposition}\label{prop:normal-fixed-descent}
  Let \(K\) be a \(G\)-field and let \(N\trianglelefteq G\) be finitely generated as a group.
  \begin{enumerate}
    \item\label{it:normal-fixed-pec} If \(K\) is p.e.c., then \(K^N\) is a p.e.c.~\((G/N)\)-field.
    \item If \(K\) is \(\ast\)-saturated, then \(K^N\) is a \(\ast\)-saturated \((G/N)\)-field.
  \end{enumerate}
\end{proposition}

\begin{proof}
  Choose a finite set \(S\subseteq N\) with \(N=\langle S\rangle\).
  In any \(G\)-field \(F\), the formula
  \[
    D_N(x):=\bigwedge_{n\in S}(\sigma_n(x)=x)
  \]
  defines \(F^N\), since every element fixed by the generators is fixed by \(N\).

  We interpret \(F^N\) in \(F\) as follows.
  Choose a set-theoretic section \(s:G/N\to G\) of the quotient map \(\pi\colon G\twoheadrightarrow G/N\).
  For an \(\LL_{G/N}\)-formula \(\varphi(\bar x)\), let \(\varphi^G\) be obtained by replacing each \(\sigma_\gamma\) by \(\sigma_{s(\gamma)}\) and relativizing all quantifiers to \(D_N\).
  Since \(\sigma_{s(\gamma)}^F|_{F^N}=\sigma_\gamma^{F^N}\) for every \(\gamma\in G/N\), induction on \(\varphi\) gives
  \begin{equation}\label{eq:fixed-field-translation}
    F^N\models\varphi(\bar a)\quad\Longleftrightarrow\quad
    F\models\varphi^G(\bar a)\quad(\bar a\in(F^N)^{|\bar x|}).
  \end{equation}
  In particular, \(K\preceq_G K_1\) implies \(K^N\preceq_{G/N}K_1^N\).

  (i) Let \(L/K^N\) be a regular \((G/N)\)-field extension.
  Both \(K\) and \(L_\pi\) are \(G\)-field extensions of \((K^N)_\pi\).
  By \cref{fact:regular-operations}~\ref{it:regular-base-change}, \(K\otimes_{K^N}L\) is an integral domain and
  \[
    E:=\Frac(K\otimes_{K^N}L)
  \]
  with the diagonal action is a regular \(G\)-field extension of \(K\).
  Since \(K\) is p.e.c., \cref{prop:pec-diagram} gives an elementary extension \(K\preceq_G K_1\) and a \(G\)-field embedding \(\iota\colon E\hookrightarrow K_1\) over \(K\).
  Under the bijection of \cref{rem:fixed-field-adjunction}, the composite
  \[
    L_\pi\longhookrightarrow E\xlongrightarrow{\iota}K_1,\quad y\longmapsto\iota(1\otimes y),
  \]
  corresponds to a \((G/N)\)-field embedding \(L\hookrightarrow K_1^N\) over \(K^N\).
  Since \(K^N\preceq_{G/N}K_1^N\), \cref{prop:pec-diagram} gives (i).

  (ii) Let \(\Sigma(\bar x)\) be a set of parameter-free universal \(\LL_{G/N}\)-formulas in finitely many variables, finitely satisfiable in \(K^N\).
  Since \(D_N\) is quantifier-free, each \(\varphi^G\) with \(\varphi\in\Sigma\) is equivalent to a parameter-free universal formula.
  By \eqref{eq:fixed-field-translation}, the set
  \[
    \Sigma_N^G:=\{\varphi^G:\varphi\in\Sigma\}\cup\{D_N(x_j):j<|\bar x|\}
  \]
  is finitely satisfiable in \(K\).
  By \(\ast\)-saturation, some \(\bar a\in K^{|\bar x|}\) realizes \(\Sigma_N^G\).
  Each \(a_j\) lies in \(K^N\), so \eqref{eq:fixed-field-translation} gives \(K^N\models\Sigma(\bar a)\).
\end{proof}

A field is \emph{pseudo-algebraically closed} (PAC) if every nonempty geometrically integral affine variety over it has a rational point; equivalently, it is e.c.~in every regular field extension in the language of rings \cite[Proposition~11.3.5]{FriedJarden2008}.

\Needspace{8\baselineskip}
\begin{corollary}[{For PACness, see \cite[Corollary~2.5]{BeyarslanKowalski2023}}]\label{cor:pac-fixed-fields}
  Let \(K\) be a p.e.c.~\(G\)-field and let \(H\leq G\) be finitely generated.
  For every finite \(S\subseteq G\setminus H\), there is \(z\in K^H\) such that \(\sigma_s(z)\ne z\) for all \(s\in S\).
  Moreover, \(K^H\) is PAC.
  In particular, \(G\) acts faithfully on \(K\) and \(K\) is PAC.
\end{corollary}

\begin{proof}
  Extend the action to the rational function field \(L=K(Z_{aH}:aH\in G/H)\) by \(\sigma_g(Z_{aH})=Z_{gaH}\).
  For a finite generating set \(T\) of \(H\), the element \(Z_H\) satisfies the formula
  \[
    \bigwedge_{t\in T}(\sigma_t(z)=z)
    \quad\land\quad
    \bigwedge_{s\in S}(\sigma_s(z)\ne z).
  \]
  Since \(L/K\) is regular, pseudo-existential closedness gives \(z\in K\) with \(\sigma_t(z)=z\) for all \(t\in T\) and \(\sigma_s(z)\ne z\) for all \(s\in S\).
  Since \(T\) generates \(H\), we have \(z\in K^H\).

  By \cref{cor:subgroup-descent}, \(K\) is p.e.c.~as an \(H\)-field.
  Applying \cref{prop:normal-fixed-descent}~\ref{it:normal-fixed-pec} to \(H\) with \(N=H\), we see that \(K^H\) is p.e.c.~for the trivial group, hence PAC.
  In particular, \(K=K^{\{1\}}\) is PAC.
  For each \(g\ne1\), take \(H=\{1\}\) and \(S=\{g\}\) to obtain \(z\in K\) with \(\sigma_g(z)\ne z\).
  Thus \(G\) acts faithfully on \(K\).
\end{proof}

\begin{fact}[{\cite[Remark~2.3(0), (1)]{BeyarslanKowalski2023}}]\label{fact:g-closed-characterization}
  A \(G\)-field is e.c.~if and only if it is p.e.c.~and \(G\)-closed.
  A \(G\)-field is \(G\)-closed if and only if it is perfect and separably \(G\)-closed.
\end{fact}

The second equivalence follows since the \(G\)-action extends to the perfect closure and every algebraic extension of a perfect field is separable.

\subsection{Existential closedness and model completeness}\label{subsec:model-completeness}
A theory is \emph{inductive} if its class of models is closed under unions of chains.
Both \(G\TF\) and \(G\TF_\chi\) are inductive, where \(\chi\) is zero or a prime.

\begin{fact}[{\cite[Theorem~8.3.6]{Hodges1993}}]\label{fact:model-companion-criterion}
  Let \(T\) be a consistent inductive theory in a language \(\LL\).
  Then \(T\) has a model companion if and only if the class of e.c.~models of \(T\) is elementary in \(\LL\).
  If \(T\) has a model companion \(T^*\), then the models of \(T^*\) are precisely the e.c.~models of \(T\).
\end{fact}

Thus \(G\TCF\) exists if and only if the class of e.c.~\(G\)-fields is elementary in \(\LL_G\).
Since field extensions preserve the characteristic, \(G\TCF_\chi\) exists if and only if the class of e.c.~\(G\)-fields of characteristic \(\chi\) is elementary in \(\LL_G\).

\begin{lemma}\label{lem:companion-characteristic}
  If \(G\TCF\) exists, then \(G\TCF_\chi\) exists for every \(\chi\), and its models are precisely the models of \(G\TCF\) of characteristic \(\chi\).
\end{lemma}

\begin{proof}
  Since field extensions preserve characteristic, the e.c.~models of \(G\TF_\chi\) are exactly the e.c.~\(G\)-fields of characteristic \(\chi\).
  By \cref{fact:model-companion-criterion}, adjoining the axioms for characteristic \(\chi\) to \(G\TCF\) therefore yields \(G\TCF_\chi\).
\end{proof}

\begin{remark}\label{rem:companion-characteristic-converse}
  We prove the converse of \cref{lem:companion-characteristic} for \(G\TF\) in \cref{cor:unrestricted-companion}.
  The converse fails in general for inductive theories of fields with additional structure.

  Let \(T\) be the theory of fields with a unary predicate \(P\) interpreted as a set of at most one element.
  For each prime \(p\), include the axiom \(p\cdot1=0\longrightarrow\neg\exists x\,P(x)\).
  In characteristic zero, \((K,\varnothing)\) is never e.c., since it embeds into \((K(t),\{t\})\) for \(t\) transcendental over \(K\).
  Once \(P=\{a\}\), it remains so in every extension, and \(P(x)\) is equivalent to \(x=a\).
  Thus in each fixed characteristic the e.c.~models are precisely the algebraically closed fields with \(P\) empty in positive characteristic and a singleton in characteristic zero.
  Yet a nonprincipal ultraproduct of \((\FF_p^\alg,\varnothing)\) over the primes has characteristic zero and \(P\) empty.
  By \cref{fact:model-companion-criterion}, \(T\) has a model companion in each fixed characteristic but none without fixing the characteristic.
\end{remark}

A theory has the \emph{joint embedding property} (JEP) if any two of its models embed into a common model.

We prove the following lemma for arbitrary languages so that we can apply it even when \(G\) is uncountable.
For countable languages, see Simmons \cite[Theorems~3.6, 3.7, 3.10 and~5.3]{Simmons1972}.

\begin{lemma}\label{lem:ec-elementary-component}
  Let \(T\) be a theory and let \(M\) be a \(\ast\)-saturated e.c.~model of \(T\).
  Then every \(N\equiv M\) is an e.c.~model of \(T\), and \(\operatorname{Th}(M)\) is model complete.
  If \(T\) has JEP, then \(\operatorname{Th}(M)\) is a model companion of \(T\).
\end{lemma}

\begin{proof}
  Suppose that \(N\equiv M\) is not e.c.
  Then there are a model \(N'\supseteq N\) of \(T\), a tuple \(\bar a\) from \(N\), and a parameter-free existential formula \(\varphi(\bar y)\) with \(N'\models\varphi(\bar a)\) and \(N\models\neg\varphi(\bar a)\).
  Let \(\Sigma(\bar y)\) be the set of parameter-free universal formulas true of \(\bar a\) in \(N\).
  Since \(N\equiv M\), every finite subset of \(\Sigma\) is realized in \(M\).
  By \(\ast\)-saturation, choose \(\bar b\) in \(M\) realizing \(\Sigma\).
  In particular, \(M\models\neg\varphi(\bar b)\).
  Since \(M\) is e.c., no extension of \(M\) that models \(T\) can satisfy \(\varphi(\bar b)\).
  Thus \(T\cup\Diag_{\qf}(M)\cup\{\varphi(\bar b)\}\) is inconsistent, where \(\Diag_{\qf}(M)\) denotes the quantifier-free diagram of \(M\).

  By compactness, there are a quantifier-free formula \(\delta(\bar y,\bar z)\) and a tuple \(\bar c\) from \(M\) such that
  \[
    M\models\delta(\bar b,\bar c),\quad
    T\models\forall\bar y\,\forall\bar z\,(\delta(\bar y,\bar z)\to\neg\varphi(\bar y)).
  \]
  Here we include in \(\delta\) the equalities among the entries of \(\bar b\).
  Since \(\bar b\) realizes \(\Sigma\), the universal formula \(\neg\exists\bar z\,\delta(\bar y,\bar z)\) cannot belong to \(\Sigma\).
  Hence \(N\models\delta(\bar a,\bar d)\) for some tuple \(\bar d\) from \(N\).
  Then \(N'\models\delta(\bar a,\bar d)\land\varphi(\bar a)\), a contradiction.
  Hence every model of \(\operatorname{Th}(M)\) is an e.c.~model of \(T\), and \(\operatorname{Th}(M)\) is model complete by Robinson's test \cite[Theorem~8.3.1]{Hodges1993}.

  If \(T\) has JEP and \(A\models T\), then \(A\) and \(M\) embed into a common model of \(T\), so every finite part of \(\Diag_{\qf}(A)\) is satisfiable in \(M\), as \(M\) is e.c.
  By compactness, \(\operatorname{Th}(M)\cup\Diag_{\qf}(A)\) has a model, so \(A\) embeds into a model of \(\operatorname{Th}(M)\).
  Thus \(\operatorname{Th}(M)\) is a model companion of~\(T\).
\end{proof}

\section{Cyclic extensions of degree \texorpdfstring{\(p\)}{p} and flatness}\label{sec:cyclic-closedness-flatness}
For each prime \(p\), we prove that the augmentation ideal \(I_{G,p}\) is flat if and only if some p.e.c.~\(G\)-field has no cyclic Galois extension of degree \(p\) (\cref{cor:field-tests-flatness}).
In \cref{sec:local-dichotomy} we deduce flatness of \(I_{G,p}\) from the absence of cyclic Galois extensions of degree \(p\) over a p.e.c.~\(G\)-field.

\subsection{Flatness and cohomology}\label{subsec:flatness-cohomology}
Let \(k\) be a field.
The augmentation ideal \(I_{G,k}\) is the kernel of the augmentation map
\[
  \varepsilon:k[G]\longrightarrow k,\quad
  \sum_g a_g g\longmapsto\sum_g a_g.
\]
Put \(I_{G,0}:=I_{G,\QQ}\) and, for each prime \(p\), \(I_{G,p}:=I_{G,\FF_p}\).

Unless otherwise stated, we regard \(I_{G,k}\) as a left \(k[G]\)-module.
Since the anti-involution of \(k[G]\) induced by \(g\mapsto g^{-1}\) preserves \(I_{G,k}\), the ideal is flat as a left module if and only if it is flat as a right module.

A compact \(\FF_p[G]\)-module is a compact Hausdorff topological \(\FF_p\)-vector space on which each \(g\in G\) acts by a continuous linear automorphism.
For a compact \(\FF_p[G]\)-module \(A\), we use ordinary group cohomology, so that
\[
  H^2(G,A)=\Ext_{\FF_p[G]}^2(\FF_p,A),
\]
where \(\Ext\) is computed in the category of abstract \(\FF_p[G]\)-modules and \(\FF_p\) has the trivial \(G\)-action.

\begin{fact}\label{fact:compact-flatness}
  For a prime \(p\), the following conditions are equivalent:
  \begin{enumerate}
    \item \(I_{G,p}\) is flat;
    \item \(H^2(G,A)=0\) for every compact \(\FF_p[G]\)-module \(A\).
  \end{enumerate}
\end{fact}

\begin{proof}
  Put \(R=\FF_p[G]\) and \(I=I_{G,p}\).
  Dimension shifting along the augmentation sequence \(0\to I\to R\to\FF_p\to0\) gives
  \[
    H^2(G,A)=\Ext_R^2(\FF_p,A)\cong\Ext_R^1(I,A).
  \]
  By \cite[Theorem~4.1]{Prest2008}, every compact \(R\)-module is pure-injective, and every pure-injective \(R\)-module is an algebraic direct summand of a compact \(R\)-module.
  If \(I\) is flat and \(A\) is compact, every exact sequence \(0\to A\to E\to I\to0\) is pure-exact by \cite[Proposition~2.4]{Prest2008}, and hence splits because \(A\) is pure-injective.
  Thus \(\Ext_R^1(I,A)=0\).

  Conversely, if \(\Ext_R^1(I,A)=0\) for every compact \(A\), the direct-summand assertion gives \(\Ext_R^1(I,N)=0\) for every pure-injective \(N\).
  By \cite[Proposition~3.7]{Prest2008}, \(I\) is flat.
\end{proof}

\subsection{Regular realizations of group extensions}\label{subsec:group-extensions}
If \(I_{G,p}\) is not flat, then \(H^2(G,A)\ne0\) for some compact \(\FF_p[G]\)-module \(A\) by \cref{fact:compact-flatness}.
A nonzero class in \(H^2(G,A)\) gives a nonsplit extension \(\mathcal E\) of \(G\) by \(A\).
We will realize \(\mathcal E\) as the group of all lifts of a field action.

Let \(K\) be a \(G\)-field and let \(L/K\) be a Galois extension.
We define the \emph{action-lift group} \(\G_G(L/K)\) by the pullback
\[
  \begin{tikzcd}[column sep=4em]
    \G_G(L/K) \arrow[r] \arrow[d,"\pi_{L/K}"']
    & \Aut(L,K) \arrow[d,"\operatorname{res}_K"] \\
    G \arrow[r,"\sigma^K"'] & \Aut(K).
  \end{tikzcd}
\]
Explicitly,
\[
  \G_G(L/K)=\{(g,\tau)\in G\times\Aut(L,K):\tau|_K=\sigma_g^K\},
  \quad (g,\tau)(h,\upsilon)=(gh,\tau\upsilon).
\]
When the action is clear, we write \(\G(L/K)\) for \(\G_G(L/K)\).
The projection \(\pi_{L/K}(g,\tau)=g\) has kernel \(\Gal(L/K)\), identified with the pairs \((1,\tau)\).
Give \(\Gal(L/K)\) its Krull topology as an open subgroup of \(\G(L/K)\), and each coset the translated topology.
Conjugation is continuous for the Krull topology, since for every intermediate field \(L_0\) of \(L/K\) with \([L_0:K]<\infty\) and every \((g,\tau)\in\G(L/K)\),
\[
  \tau\Gal(L/L_0)\tau^{-1}=\Gal(L/\tau(L_0)).
\]
Thus \(\G(L/K)\) is a Hausdorff topological group when each coset of \(\Gal(L/K)\) carries the translated Krull topology.

Suppose that \(\pi_{L/K}\) is surjective, that is, each \(\sigma_g^K\) extends to an automorphism of \(L\).
We then have an exact sequence of topological groups
\begin{equation}
  \label{eq:action-lift-extension}
  1\longrightarrow\Gal(L/K)\longrightarrow\G(L/K)
  \xlongrightarrow{\pi_{L/K}}G\longrightarrow1,
\end{equation}
where \(G\) has the discrete topology.
The exact sequence~\eqref{eq:action-lift-extension} splits if and only if the given action on \(K\) extends to a \(G\)-action on \(L\).
If \(\Gal(L/K)\) is abelian, it is a \(G\)-module under
\[
  g\cdot a=\tau a\tau^{-1}
  \quad\bigl(a\in\Gal(L/K),\ (g,\tau)\in\G(L/K)\bigr).
\]
Any two lifts of \(g\) differ by an element of the abelian group \(\Gal(L/K)\)
and hence induce the same conjugation action on \(\Gal(L/K)\).
Each \(g\) acts continuously.

For \(L=K^\sep\), we write \(\G_G(K):=\G_G(K^\sep/K)\), or simply \(\G(K)\), and \(\pi_K:=\pi_{K^\sep/K}\).
Then \(\pi_K\) is always surjective, since every automorphism of \(K\) extends to \(K^\sep\).

\Needspace{12\baselineskip}
\begin{proposition}\label{prop:regular-extension-realization}
  Let \(1\to A\to\mathcal E\xrightarrow{\pi}G\to1\) be an exact sequence of groups, where \(\mathcal E\) is a Hausdorff topological group and \(A\) is a profinite open subgroup.
  For every \(G\)-field \(K\), there are a regular \(G\)-field extension \(L/K\), a Galois extension \(E/L\) and an isomorphism of topological groups \(\theta\colon\mathcal E\to\G(E/L)\) such that the following diagram commutes and has exact rows.
  \[
    \begin{tikzcd}
      1 \arrow[r] & A \arrow[r] \arrow[d, "\theta|_A"', "\sim"]
      & \mathcal E \arrow[r, "\pi"] \arrow[d, "\theta"', "\sim"]
      & G \arrow[r] \arrow[d, equal] & 1 \\
      1 \arrow[r] & \Gal(E/L) \arrow[r]
      & \G(E/L) \arrow[r, "\pi_{E/L}"']
      & G \arrow[r] & 1
    \end{tikzcd}
  \]
  We may take \(E/K\) to be purely transcendental.
\end{proposition}

\begin{proof}
  We adapt the construction in \cite[Proposition~1.3.3]{FriedJarden2008}.
  Let \(N\) range over the open normal subgroups of \(A\), and put
  \[
    \Lambda=\coprod_N\mathcal E/N,\quad E=K(t_\lambda:\lambda\in\Lambda),
  \]
  where the \(t_\lambda\) are algebraically independent over \(K\).
  Extend the action of \(\mathcal E\) on \(K_\pi\) to \(E\) by \(\rho(x)(t_\lambda)=t_{x\lambda}\).
  Since
  \[
    \operatorname{Stab}_A(t_{xN})=xNx^{-1},\quad \bigcap_N N=\{1\},
  \]
  \(A\) acts faithfully on \(E\).
  Each \(xNx^{-1}\) is open in \(A\), since conjugation by \(x\) is a homeomorphism of \(A\).
  For each \(z\in E\), choose a finite set \(U\subseteq\Lambda\) with \(z\in K(t_\lambda:\lambda\in U)\).
  Since \(A\) fixes \(K\) pointwise, \(\operatorname{Stab}_A(z)\) contains the open subgroup \(\bigcap_{\lambda\in U}\operatorname{Stab}_A(t_\lambda)\) and is therefore open.

  Put \(L=E^A\).
  By \cref{fact:artin-fixed-field}~\ref{it:artin-profinite}, \(E/L\) is Galois and \(\rho|_A\colon A\xrightarrow{\sim}\Gal(E/L)\) is a topological isomorphism.
  Since \(A\trianglelefteq\mathcal E\), the quotient \(\mathcal E/A\cong G\) acts on \(L\) by \(\sigma_{\pi(x)}^L=\rho(x)|_L\), extending the action on \(K\).
  As \(E/K\) is purely transcendental, \(L/K\) is regular by \cref{fact:regular-operations}~\ref{it:regular-intermediate}.

  The map \(\theta(x)=(\pi(x),\rho(x))\) makes the diagram commute.
  Since \(\pi_{E/L}\circ\theta=\pi\), the map \(\pi_{E/L}\) is surjective.
  On \(A\), the map \(\theta\) agrees with the topological isomorphism \mbox{\(\rho|_A\colon A\xrightarrow{\sim}\Gal(E/L)\)}.
  The short five lemma now shows that \(\theta\) is a group isomorphism.
  By translation, \(\theta\) is a homeomorphism on each coset of \(A\), hence on the whole group since the cosets are open on both sides.
\end{proof}

\begin{proposition}\label{prop:obstruction-persistence}
  Let \(K\) be a \(G\)-field and let \(L/K\) be a Galois extension.
  Suppose that \(\pi_{L/K}\) is surjective and that the exact sequence~\eqref{eq:action-lift-extension} does not split.
  Then for every \(G\)-field extension \(E/K\), there exist a nontrivial closed subgroup \(A\leq\Gal(L/K)\) and a continuous surjective homomorphism
  \[
    \Gal(E)\longtwoheadrightarrow A.
  \]
\end{proposition}

\begin{proof}
  Embed \(L\) over \(K\) in \(E^\sep\).
  Since \(L/K\) is Galois, restriction gives
  \[
    \Gal(E)\longtwoheadrightarrow\Gal(EL/E)\longhookrightarrow\Gal(L/K).
  \]
  The restriction maps \(\Gal(E)\to\Gal(EL/E)\) and \(\Gal(EL/E)\to\Gal(L/K)\) are continuous, so the image \(A\) of their composite is closed by compactness.

  If \(A=1\), then \(EL=E\), so \(L\subseteq E\).
  For each \(g\in G\), choose \((g,\tau)\in\G(L/K)\) using the surjectivity of \(\pi_{L/K}\).
  Then \(\sigma_g^E|_L\circ\tau^{-1}\) is a \(K\)-embedding of \(L\) into \(E\).
  By normality of \(L/K\), \(\sigma_g^E(L)=(\sigma_g^E|_L\circ\tau^{-1})(L)=L\).
  Hence \(g\mapsto(g,\sigma_g^E|_L)\) splits \eqref{eq:action-lift-extension}, a contradiction.
\end{proof}

\subsection{Cyclic extensions and the flatness criterion}\label{subsec:flatness-criterion}
In the proof of \cref{thm:nonflat-cyclic-extensions} we first find a cyclic extension of degree \(p\) over an elementary extension of a p.e.c.~\(G\)-field \(K\).
We then use \cref{fact:finite-galois-first-order} to show that \(K\) has a cyclic extension of degree \(p\).

Let \(K\) be a field and \(m\geq1\).
For a tuple \(\bar a=(a_0,\ldots,a_{m-1})\) of elements of \(K\) or of indeterminates, put
\[
  S_{\bar a}(X)=\sum_{i<m}a_iX^i,\quad
  P_{\bar a}(X)=X^m+S_{\bar a}(X),\quad
  \Delta(\bar a)=\Disc(P_{\bar a}).
\]
For indeterminates \(a_i\), we have \(\Delta(\bar a)\in\ZZ[a_0,\ldots,a_{m-1}]\).
For a monic \(f=X^m+\sum_{i<m}f_iX^i\in K[X]\), write \(\bar f=(f_0,\ldots,f_{m-1})\), so \(f=P_{\bar f}\).
Put \(\mathcal A_f=K[X]/(f)\) and \(\alpha=X+(f)\).
Each \(x\in\mathcal A_f\) has unique coordinates \(\bar x\in K^m\) with \(x=S_{\bar x}(\alpha)\).
Since \(f\) is monic, the coordinates of \(x+y\) and \(xy\) are given by polynomials in \(\bar x,\bar y,\bar f\) with integer coefficients.

Let \(\operatorname{Irr}_m(\bar f)\) exclude monic factors of \(f\) of degrees \(1,\ldots,m-1\), and put
\begin{equation}\label{eq:separable-code}
  \operatorname{Sep}_m(\bar f):=\operatorname{Irr}_m(\bar f)\land\Delta(\bar f)\ne0.
\end{equation}
Since we quantify universally over the coefficients of the possible factors, \(\operatorname{Sep}_m\) is a parameter-free universal formula.
For \(m=1\), \(\operatorname{Sep}_1(\bar f)\) always holds.
We have \(K\models\operatorname{Sep}_m(\bar f)\) if and only if \(\mathcal A_f/K\) is a separable field extension of degree \(m\).

\begin{fact}\label{fact:finite-galois-first-order}
  For every finite group \(Q\), there is a sentence \(\theta_Q\) in the language of fields such that a field \(K\) satisfies \(\theta_Q\) if and only if \(K\) has a finite Galois extension with group isomorphic to \(Q\).
\end{fact}

\begin{proof}
  Put \(m=|Q|\).
  Let \(\bar f\) and \(\bar u_q\) (\(q\in Q\)) be \(m\)-tuples of variables, and write \(f=P_{\bar f}\) and \(u_q=S_{\bar u_q}\).
  Let \(\theta_Q\) assert that there are tuples \(\bar f\) and \(\bar u_q\) for \(q\in Q\) such that \(\operatorname{Sep}_m(\bar f)\) holds, the \(\bar u_q\) are pairwise distinct, and the following congruences hold.
  \[
    u_1(X)\equiv X,\quad f(u_q(X))\equiv0,\quad
    u_r(u_q(X))\equiv u_{qr}(X)\pmod{f(X)}
    \quad(q,r\in Q).
  \]
  Since \(f\) is monic, the coefficients of the remainders modulo \(f\) lie in \(\ZZ[\bar f,(\bar u_q)_{q\in Q}]\).
  Thus the congruences are quantifier-free conditions on the tuples.
  For example, the first is equivalent to \(\bar u_1=(0,1,0,\ldots,0)\) for \(m\geq2\) and to \(\bar u_1=(-f_0)\) for \(m=1\).

  Suppose first that \(L/K\) is finite Galois with \(Q\xrightarrow{\sim}\Gal(L/K)\), \(q\mapsto\sigma_q\).
  Choose a primitive element \(\alpha\) of \(L/K\).
  The minimal polynomial \(f\) of \(\alpha\) over \(K\) is separable of degree \(m\), so \(K\models\operatorname{Sep}_m(\bar f)\).
  Write \(\sigma_q(\alpha)=u_q(\alpha)\) with \(u_q\in K[X]\) of degree less than \(m\).
  The basis \(1,\alpha,\ldots,\alpha^{m-1}\) determines \(\bar u_q\) uniquely.
  Since \(L=K(\alpha)\), distinct \(K\)-automorphisms have distinct images of \(\alpha\), so the tuples are pairwise distinct.
  To check the congruences modulo \(f\), it suffices to evaluate at \(\alpha\).
  We have \(u_1(\alpha)=\alpha\), \(f(u_q(\alpha))=\sigma_q(f(\alpha))=0\), and
  \[
    u_r(u_q(\alpha))=\sigma_q(u_r(\alpha))=\sigma_q\sigma_r(\alpha)=u_{qr}(\alpha).
  \]
  Hence \(K\models\theta_Q\).

  Conversely, suppose that \(K\models\theta_Q\), witnessed by \(\bar f\) and the \(\bar u_q\).
  By \(\operatorname{Sep}_m(\bar f)\), \(\mathcal A_f\) is a field of degree \(m\) over \(K\).
  The second congruence gives \(f(u_q(\alpha))=0\), so \(\alpha\mapsto u_q(\alpha)\) defines a unique \(K\)-endomorphism \(\sigma_q\) of \(\mathcal A_f\).
  The first and third congruences give \(\sigma_1=\id\) and \(\sigma_q\sigma_r=\sigma_{qr}\).
  Thus each \(\sigma_q\) is an automorphism, and its inverse is \(\sigma_{q^{-1}}\).
  Since the tuples \(\bar u_q\) are pairwise distinct, so are the elements \(u_q(\alpha)\).
  Thus \(f\) has \(m\) distinct roots in \(\mathcal A_f=K(\alpha)\), and hence \(\mathcal A_f/K\) is Galois.
  Moreover, the homomorphism
  \[
    Q\longrightarrow\Gal(\mathcal A_f/K),\quad q\longmapsto\sigma_q
  \]
  is injective, and hence an isomorphism since both groups have order \(m\).
\end{proof}

\begin{theorem}\label{thm:nonflat-cyclic-extensions}
  Let \(p\) be a prime.
  If \(I_{G,p}\) is not flat, then every p.e.c.~\(G\)-field, regardless of its characteristic, has a cyclic Galois extension of degree \(p\).
\end{theorem}

\begin{proof}
  By \cref{fact:compact-flatness}, some compact \(\FF_p[G]\)-module \(A\) admits a normalized \(2\)-cocycle \(\alpha\) with nonzero class in \(H^2(G,A)\).
  Continuous characters separate points of \(A\) by Pontryagin duality.
  Since \(pA=0\), every continuous character of \(A\) takes values in the group of \(p\)-th roots of unity in \(\mathbb C\).
  Thus \(A\) is a closed subgroup of a product of copies of \(C_p\), hence profinite.

  Give \(\mathcal E=A\times G\) the product topology and the group law
  \[
    (a,g)(b,h)=(a+gb+\alpha(g,h),gh).
  \]
  Since \(G\) is discrete and acts continuously on \(A\), \(\mathcal E\) is a Hausdorff topological group and the projection onto \(G\) has open kernel \(A\).
  A homomorphic section \(g\mapsto(u_g,g)\) would give \(\alpha(g,h)=u_{gh}-u_g-gu_h\), contrary to \([\alpha]\ne0\).

  Let \(K\) be a p.e.c.~\(G\)-field.
  Apply \cref{prop:regular-extension-realization} to the nonsplit extension \(\mathcal E\to G\).
  We obtain a regular \(G\)-field extension \(L/K\), a Galois extension \(E/L\) and a topological group isomorphism \(\mathcal E\xrightarrow{\sim}\G(E/L)\) commuting with the projections to \(G\).
  Since \(L/K\) is regular and \(K\) is p.e.c., \cref{prop:pec-diagram} gives a \(G\)-field embedding \(L\hookrightarrow K_1\) over \(K\) for some \(K_1\succeq_G K\).
  As \(\G(E/L)\to G\) does not split, \cref{prop:obstruction-persistence} gives a continuous surjection from \(\Gal(K_1)\) onto a nontrivial closed subgroup \(B\) of \(\Gal(E/L)\cong A\).
  Some coordinate projection maps \(B\) onto \(C_p\).
  Thus \(K_1\) has a cyclic Galois extension of degree \(p\), and so does \(K\) by \cref{fact:finite-galois-first-order} and elementarity.
\end{proof}

\begin{corollary}\label{cor:field-tests-flatness}
  Fix a prime \(p\) and a characteristic \(\chi\), where \(\chi\) is zero or a prime.
  The following conditions are equivalent:
  \begin{enumerate}
    \item \(I_{G,p}\) is flat as a left \(\FF_p[G]\)-module;
    \item there exists an e.c.~\(G\)-field of characteristic \(\chi\) with no cyclic Galois extension of degree \(p\);
    \item there exists a p.e.c.~\(G\)-field of characteristic \(\chi\) with no cyclic Galois extension of degree \(p\).
  \end{enumerate}
\end{corollary}

\begin{proof}
  Assume (i).
  Choose an e.c.~\(G\)-field \(K\) of characteristic \(\chi\) by applying \cref{fact:ec-extension} to the prime field with trivial action.
  Let \(L\) be the compositum in \(K^\sep\) of all cyclic Galois extensions of \(K\) of degree \(p\), with \(L=K\) if there are none.
  The extension \(L/K\) is Galois, and restriction embeds \(A=\Gal(L/K)\) as a closed subgroup of a product of copies of \(C_p\).
  Every lift of \(\sigma_g\) to \(K^\sep\) permutes the cyclic Galois extensions of \(K\) of degree \(p\) in \(K^\sep\) and hence fixes \(L\) setwise.
  Thus \(\pi_{L/K}\) is surjective, and conjugation by lifts makes \(A\) a compact \(\FF_p[G]\)-module.

  By \cref{fact:compact-flatness}, \(H^2(G,A)=0\).
  Choose lifts \(s(g)\in\G(L/K)\) with \(s(1)=1\).
  The associated cocycle is a coboundary, so there are \(u_g\in A\) such that
  \[
    s(g)s(h)s(gh)^{-1}=u_g(g\cdot u_h)u_{gh}^{-1}.
  \]
  Hence \(g\mapsto u_g^{-1}s(g)\) is a homomorphic section of \(\pi_{L/K}\), so the sequence~\eqref{eq:action-lift-extension} splits.
  Thus \(G\) acts on \(L\) extending its action on \(K\).
  As \(K\) is \(G\)-closed by \cref{fact:g-closed-characterization}, we have \(L=K\), proving (ii).

  Every e.c.~\(G\)-field is p.e.c., so (ii) implies (iii).
  The implication (iii)\(\Rightarrow\)(i) is the contrapositive of \cref{thm:nonflat-cyclic-extensions}.
\end{proof}

\section{Ascent of pseudo-existential closedness}\label{sec:ascent}
We show that pseudo-existential closedness passes to finite separable \(G\)-field extensions.
In the proof of \cref{thm:cohomological-obstruction}, we apply \cref{prop:finite-separable-ascent} to the maximal separable subextension \(L_s/K\) of a finite extension \(L/K\).
In that application, \(N\) is a finite normal subgroup of \(G\) acting faithfully on \(L\), and \(K\) is p.e.c.~as a \((G/N)\)-field.
Since \(L/L_s\) is purely inseparable, \(N\) also acts faithfully on \(L_s\).
For cyclotomic extensions, we first restrict the action to a finite-index normal subgroup so that we can extend it while fixing the adjoined root of unity.

\subsection{Finite separable ascent}\label{subsec:finite-separable-ascent}
We first recall how to lift a single automorphism to a Galois closure.

\begin{fact}\label{fact:galois-closure-lift}
  Let \(L/K\) be finite separable with Galois closure \(\hat L\).
  Restriction gives an exact sequence
  \[
    1\longrightarrow\Gal(\hat L/L)\longrightarrow\Aut(\hat L,L,K)
    \xlongrightarrow{\operatorname{res}_L}\Aut(L,K)\longrightarrow1.
  \]
\end{fact}

\begin{proof}
  Take \(L\subseteq\hat L\subseteq K^\sep\).
  Since \(K^\sep\) is also a separable closure of \(L\), any \(\eta\in\Aut(L,K)\) extends to an automorphism \(\tilde\eta\) of \(K^\sep\).
  The map \(\iota\mapsto\tilde\eta\circ\iota\circ\eta^{-1}\) permutes the \(K\)-embeddings \(\iota\colon L\hookrightarrow K^\sep\).
  Since \(\hat L\) is the compositum of the fields \(\iota(L)\), we have \(\tilde\eta(\hat L)=\hat L\).
  The kernel consists of the automorphisms of \(\hat L\) fixing \(L\) pointwise.
\end{proof}

We need to write elements of a regular extension of \(L\) in coordinates over a regular extension of \(K\).
The individual lifts in \cref{fact:galois-closure-lift} need not give a \(G\)-action on \(\hat L\), so we work with the group of all lifts.

\begin{lemma}
  \label{lem:regular-restriction-scalars}
  Let \(L/K\) be a finite separable \(G\)-field extension.
  For every regular \(G\)-field extension \(L'/L\), there exist a regular \(G\)-field extension \(K'/K\) and a \(G\)-field embedding
  \[
    L'\longhookrightarrow L\otimes_K K'
  \]
  over \(L\).
  Here \(L\otimes_K K'\) is a field equipped with the diagonal \(G\)-action.
\end{lemma}

\begin{proof}
  Let \(\hat L\) be the Galois closure of \(L/K\) in \(K^\sep\).
  Put \(\mathcal H=\G(\hat L/L)\).
  Each lift of \(\sigma_g^L\) to \(\hat L\) also lifts \(\sigma_g^K\), and such lifts exist by \cref{fact:galois-closure-lift}.
  We therefore have a commutative diagram with exact rows.
  \[
    \begin{tikzcd}
      1 \arrow[r] & \Gal(\hat L/L) \arrow[r] \arrow[d, hook]
      & \mathcal H \arrow[r, "\pi_{\hat L/L}"] \arrow[d, hook]
      & G \arrow[r] \arrow[d, equal] & 1 \\
      1 \arrow[r] & \Gal(\hat L/K) \arrow[r]
      & \G(\hat L/K) \arrow[r, "\pi_{\hat L/K}"']
      & G \arrow[r] & 1
    \end{tikzcd}
  \]
  The group \(\G(\hat L/K)\) acts on \(\hat L\) by \((g,\tau)\cdot x=\tau(x)\).
  Put \(A=\Gal(\hat L/K)\) and \(B=\Gal(\hat L/L)\).
  For \((g,\tau)\in\mathcal H\), we have \(\tau|_L=\sigma_g^{L'}|_L\), so \((g,\tau)\mapsto\tau\otimes\sigma_g^{L'}\) defines an \(\mathcal H\)-action on \(\hat L\otimes_L L'\).

  By \cref{fact:regular-operations}~\ref{it:regular-base-change}, \(\hat L\otimes_L L'\) is an integral domain whose fraction field is regular over \(\hat L\).
  Since \(\hat L/L\) is finite, the integral domain \(\hat L\otimes_L L'\) is finite-dimensional over \(L'\) and hence a field.
  Applying \cref{lem:regular-induction} to \(\mathcal H\leq\G(\hat L/K)\), we obtain a regular \(\G(\hat L/K)\)-field extension \(W/\hat L\) and an \(\mathcal H\)-field embedding \(\iota\colon\hat L\otimes_L L'\hookrightarrow W\) over \(\hat L\).

  Put \(K'=W^A\). The quotient \(\G(\hat L/K)/A\cong G\) acts on \(K'\), extending the given action on \(K\).
  Since \(A\) acts faithfully on \(\hat L\), \cref{lem:regular-fixed-fields} applied to \(W/\hat L\) gives both the regularity of \(K'/K\) and the isomorphism
  \[
    \mu\colon L\otimes_K K'=\hat L^B\otimes_{\hat L^A}W^A\xlongrightarrow{\sim}W^B.
  \]
  Write \(\pi=\pi_{\hat L/L}\). Since \(B=\ker\pi\), the quotient \(\mathcal H/B\cong G\) acts on \(W^B\).
  The two quotient actions of \(G\) agree on \(K'\subseteq W^B\) because
  \[
    \pi_{\hat L/K}|_{\mathcal H}=\pi_{\hat L/L}.
  \]
  Thus each \((g,\tau)\in\mathcal H\) acts on \(L\) by \(\sigma_g^L\) and on \(K'\) by \(\sigma_g^{K'}\).
  Hence \(\mu\) is \(G\)-equivariant for the diagonal action.

  \Needspace{11\baselineskip}
  By \cref{rem:fixed-field-adjunction}, the composite \(\mathcal H\)-field embedding \(L'_\pi\hookrightarrow W\) in the top row corresponds to a \(G\)-field embedding \(L'\hookrightarrow W^B\).
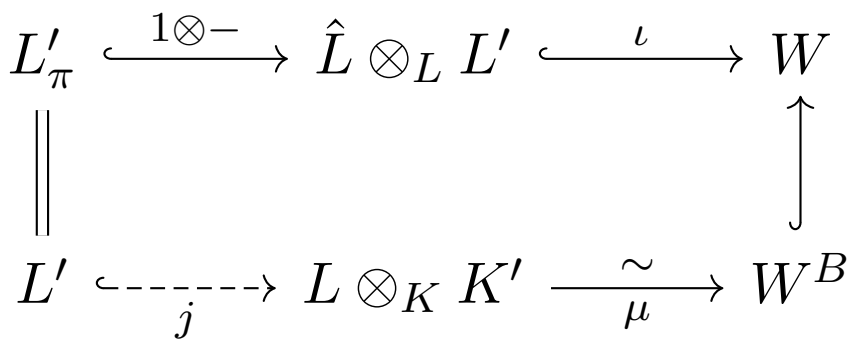
  \[
    \begin{tikzcd}[column sep=3em,row sep=2.1em]
      L'_\pi \arrow[r,hook,"{1\otimes-}"] & \hat L\otimes_L L' \arrow[r,hook,"\iota"] & W \\
      L' \arrow[u,equal] \arrow[r,dashed,hook,"j"']
      & L\otimes_K K' \arrow[r,"\mu"',"\sim"] & W^B \arrow[u,hook]
    \end{tikzcd}
  \]
  The left vertical arrow is the identity on the underlying field.
  Composing the embedding \(L'\hookrightarrow W^B\) with \(\mu^{-1}\) gives the \(G\)-field embedding \(j(x)=\mu^{-1}(\iota(1\otimes x))\) for \(x\in L'\).
  Since \(\iota\) fixes \(\hat L\) pointwise, \(j(\ell)=\ell\otimes1\) for \(\ell\in L\).
\end{proof}

\begin{proposition}[Finite separable ascent]\label{prop:finite-separable-ascent}
  Let \(N\trianglelefteq G\) and let \(\pi\colon G\twoheadrightarrow G/N\) be the quotient map.
  Let \(K\) be a p.e.c.~\((G/N)\)-field.
  If \(L/K_\pi\) is a finite separable \(G\)-field extension and \(N\) acts faithfully on \(L\), then \(L\) is a p.e.c.~\(G\)-field.
\end{proposition}

\begin{proof}
  Since \(N\) fixes \(K\) pointwise and acts faithfully on \(L\), it embeds in the finite group \(\Aut(L/K)\).
  Let \(L'/L\) be a regular \(G\)-field extension.
  By \cref{prop:pec-diagram}, it suffices to embed \(L'\) over \(L\) into an elementary extension of \(L\) in \(\LL_G\).

  The fixed fields \(L^N\) and \((L')^N\) are \(\pi(G)\)-fields extending \(K\), and \(L^N/K\) is finite separable.
  By \cref{lem:regular-fixed-fields} with \(B=\{1\}\), the extension \((L')^N/L^N\) is regular and multiplication induces an isomorphism
  \[
    L\otimes_{L^N}(L')^N\xlongrightarrow{\sim}L'.
  \]
  The multiplication map fixes \(L\) pointwise and is \(G\)-equivariant when \(G\) acts on \((L')^N\) through \(\pi\).

  Applying \cref{lem:regular-restriction-scalars} to \(L^N/K\) and \((L')^N/L^N\), we obtain a regular \(\pi(G)\)-field extension \(K'/K\) and a \(\pi(G)\)-field embedding \((L')^N\hookrightarrow L^N\otimes_K K'\) over \(L^N\).
  Since \(K\) is p.e.c., \cref{prop:pec-diagram} gives a \(\pi(G)\)-field embedding \(K'\hookrightarrow K_1\) over \(K\) for some \(K_1\succeq_{\pi(G)}K\).
  We apply \(L\otimes_{L^N}(-)\) to the embedding of \((L')^N\) and \(L\otimes_K(-)\) to \(K'\hookrightarrow K_1\).
  With \(G\) acting on \(K'\) and \(K_1\) through \(\pi\) and diagonally on tensor products, we obtain the following \(G\)-equivariant embeddings over \(L\).
  \[
    L'\cong L\otimes_{L^N} (L')^N
    \longhookrightarrow L\otimes_{L^N}(L^N\otimes_K K')
    \cong L\otimes_K K'
    \longhookrightarrow L\otimes_K K_1=:L_1.
  \]

  Write \(L=K[T]/(f)\) by the primitive element theorem.
  Irreducibility in fixed degree is first-order in the coefficients, so \(f\) remains irreducible in \(K_1[T]\), and \(L_1\) is a field.
  A \(K\)-basis \((e_i)_{i<m}\) of \(L\) is also a \(K_1\)-basis of \(L_1\).
  In coordinates with respect to \((e_i)_{i<m}\), the ring operations on \(L\) and \(L_1\) are given by the same polynomials over \(K\).
  For \(g\in G\), let \(A_g\in\GL_m(K)\) have as its \(j\)-th column the coordinates of \(\sigma_g^L(e_j)\).
  In \(L\) and \(L_1\), the action of \(\sigma_g\) on coordinate columns is given by \(\mathbf b\mapsto A_g\sigma_{\pi(g)}(\mathbf b)\), where \(\sigma_{\pi(g)}\) acts entrywise.
  To translate an \(\LL_G\)-formula over \(L\) into an \(\LL_{\pi(G)}\)-formula over \(K\), we express equality coordinatewise and replace each quantifier by a block of \(m\) quantifiers of the same kind.
  We leave the Boolean connectives unchanged.
  Since the coordinate translation with respect to \((e_i)_{i<m}\) is identical for \(L\) and \(L_1\), \(K\preceq_{\pi(G)}K_1\) implies \(L\preceq_G L_1\).
\end{proof}

\begin{remark}
  For \(N=\{1\}\), \cref{prop:finite-separable-ascent} extends finite separable ascent for PAC fields \cite[Corollary~11.2.5]{FriedJarden2008} to fields with a compatible \(G\)-action.
\end{remark}

\begin{corollary}\label{cor:finite-normal-pec}
  Let \(G\) be a group, let \(N\trianglelefteq G\) be finite, and let \(K\) be a \(G\)-field.
  Then \(K\) is p.e.c.~as a \(G\)-field if and only if \(N\) acts faithfully on \(K\) and \(K^N\) is p.e.c.~as a \((G/N)\)-field.
\end{corollary}

\begin{proof}
  If \(K\) is p.e.c., the action of \(N\) is faithful by \cref{cor:pac-fixed-fields}, and \(K^N\) is p.e.c.~by \cref{prop:normal-fixed-descent}.
  Conversely, suppose that \(N\) acts faithfully on \(K\) and that \(K^N\) is p.e.c.~as a \((G/N)\)-field.
  By \cref{fact:artin-fixed-field}~\ref{it:artin-finite}, \(K/K^N\) is a finite Galois extension with group \(N\).
  Applying \cref{prop:finite-separable-ascent} to \(K/K^N\), we conclude that \(K\) is p.e.c.~as a \(G\)-field.
\end{proof}

\begin{remark}
  When \(N=G\), \cref{cor:finite-normal-pec} says that \(K\) is p.e.c.~as a \(G\)-field if and only if the action is faithful and \(K^G\) is PAC, as in \cite[Theorem~8.12]{BeyarslanKowalski2026Melnikov}.
\end{remark}

\subsection{Cyclotomic ascent}\label{subsec:cyclotomic-ascent}
Let \(p\) be a prime different from \(\operatorname{char}K\).
To apply \cref{lem:obstruction-finite-satisfiability}, we need a primitive \(p\)-th root of unity in \(K^G\).
Let \(k\) be the prime field of \(K\) and choose a primitive \(p\)-th root of unity \(\zeta\) in \(K^\alg\).
Any extension of the action to \(K(\zeta)\) fixing \(\zeta\) must fix \(K\cap k(\zeta)\) pointwise.
We therefore restrict the action to the kernel \(N\) of \(G\to\Aut(K\cap k(\zeta))\).
By \cref{lem:cyclotomic-extensions} applied to \(k\), the index \([G:N]\) divides \(p-1\).
We will use injectivity on \(p\)-th-power classes in \cref{lem:independent-cyclic-equations}.

\begin{fact}[Cyclotomic extensions]\label{lem:cyclotomic-extensions}
  Let \(K\) be a field of characteristic \(\chi\), let \(p\ne\chi\) be prime, and let \(\zeta\in K^\alg\) be a primitive \(p\)-th root of unity.
  Put \(L=K(\zeta)\).
  Then \(L/K\) is finite Galois, with \([L:K]\mid p-1\), and the natural map
  \[
    K^\times/(K^\times)^p\longrightarrow L^\times/(L^\times)^p
  \]
  is injective.
\end{fact}

\begin{proof}
  The extension \(L/K\) is the splitting field of the separable polynomial \(X^p-1\), and the action on \(\zeta\) embeds \(\Gal(L/K)\) into \((\ZZ/p\ZZ)^\times\).
  Thus \(d=[L:K]\) divides \(p-1\).
  If \(a\in K^\times\) is a \(p\)-th power in \(L\), say \(a=b^p\), then
  \[
    a^d=\operatorname{N}_{L/K}(a)=\operatorname{N}_{L/K}(b)^p.
  \]
  Since \(d\) is relatively prime to \(p\), this implies \(a\in(K^\times)^p\), proving injectivity.
\end{proof}

\begin{lemma}[Cyclotomic ascent]\label{lem:cyclotomic-ascent}
  Let \(K\) be a p.e.c.~\(G\)-field of characteristic \(\chi\), let \(p\ne\chi\) be prime, and let \(\zeta\in K^\alg\) be a primitive \(p\)-th root of unity.
  Then there exists a normal subgroup \(N\) of \(G\) with \([G:N]\mid p-1\) such that \(K(\zeta)\) can be endowed with the structure of a p.e.c.~\(N\)-field extension of \(K\) in which \(\zeta\) is fixed by \(N\).
\end{lemma}

\begin{proof}
  Let \(k\) be the prime field of \(K\), and put \(F=K\cap k(\zeta)\).
  By \cref{lem:cyclotomic-extensions} applied to \(k\), the group \(\Gal(k(\zeta)/k)\) is abelian of order dividing \(p-1\).
  Hence \(F/k\) is Galois. As \(k\) is the prime field, every automorphism of \(K\) fixes \(F\) setwise.
  Set
  \[
    N=\ker\bigl(G\longrightarrow\Gal(F/k)\bigr).
  \]
  Then \(N\trianglelefteq G\), \([G:N]\mid p-1\), and \(N\) fixes \(F\) pointwise.

  \Needspace{16\baselineskip}
  Since \(k(\zeta)/F\) is Galois and \(K\cap k(\zeta)=F\), the fields \(K\) and \(k(\zeta)\) are linearly disjoint over \(F\) by \cref{fact:galois-disjointness}.
  The lower right square is therefore a pullback as in \cref{subsec:regular-extensions}.
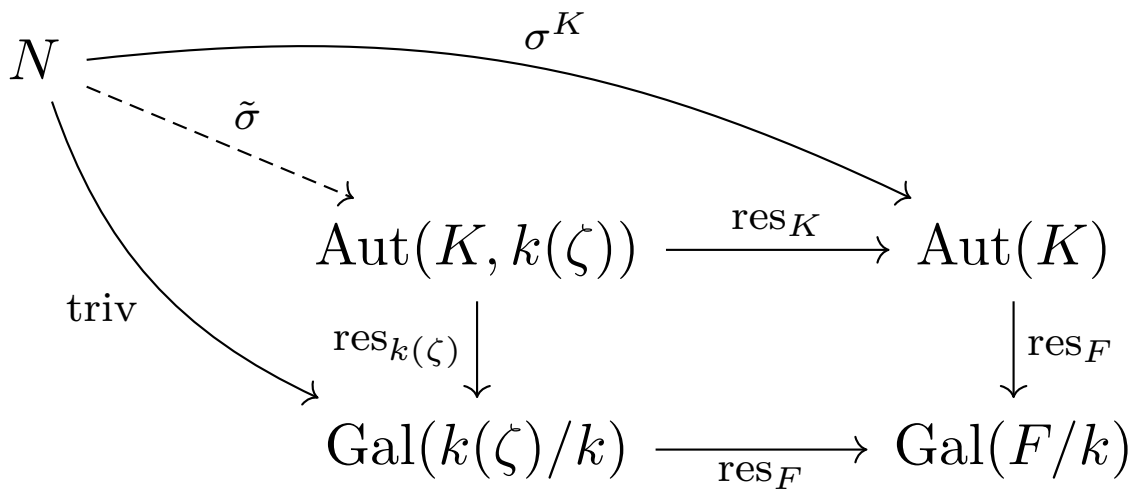
  \[
    \begin{tikzcd}[column sep=3.5em,row sep=1.7em]
      N \arrow[drr,bend left=16,"\sigma^K"] \arrow[ddr,bend right=23,"\mathrm{triv}"']
      \arrow[dr,dashed,"\tilde\sigma"] & & \\
      & \Aut(K,k(\zeta)) \arrow[r,"\operatorname{res}_K"] \arrow[d,"\operatorname{res}_{k(\zeta)}"']
      & \Aut(K) \arrow[d,"\operatorname{res}_{F}"] \\
      & \Gal(k(\zeta)/k) \arrow[r,"\operatorname{res}_{F}"'] & \Gal(F/k)
    \end{tikzcd}
  \]
  For each \(g\in N\), \(\sigma_g^K\) and \(\id_{k(\zeta)}\) agree on \(F\), so they extend to a unique simultaneous automorphism \(\tilde\sigma_g\) of \(K\) and \(k(\zeta)\).
  By uniqueness, \(\tilde\sigma_g\tilde\sigma_h=\tilde\sigma_{gh}\) for all \(g,h\in N\).
  Thus \(\tilde\sigma\) defines an \(N\)-action on \(K(\zeta)\) fixing \(\zeta\).
  By \cref{cor:subgroup-descent}, \(K\) is p.e.c.~as an \(N\)-field.
  Since \(K(\zeta)/K\) is finite separable, \cref{prop:finite-separable-ascent} applied to \(N\) and its trivial subgroup gives the result.
\end{proof}

\section{Cohomological obstructions}\label{sec:cohomological-obstructions}
We begin with a consequence of \cref{thm:cohomological-obstruction}.
Let \(G\) be finitely generated.
Suppose that finitely presented subgroups \(H_i\) of \(G\) contain a common finitely generated subgroup \(H\) and converge to \(H\).
Suppose also that there is a prime \(p\) such that, for each \(i\), some nonzero class in \(H^2(H_i,\FF_p)\) restricts to zero on \(H\).
Then there is no \(\ast\)-saturated p.e.c.~\(G\)-field.

We extend the method of \cite[Proposition~6.1 and Theorem~6.2]{YanagawaBS2026}.
The method goes back to Hrushovski's proof that the theory of \(\ZZ^2\)-fields has no model companion \cite[Theorem~3.2]{Kikyo2004}.
Beyarslan and Kowalski \cite[Theorem~6.7]{BeyarslanKowalski2023} state the following result of Hrushovski.
There is no \(\aleph_0\)-saturated p.e.c.~\(\ZZ^2\)-field containing a primitive cube root of unity \(\zeta_3\) such that \(\sigma_{(1,0)}(\zeta_3)=\sigma_{(0,1)}(\zeta_3)=\zeta_3^2\).

We can formulate both Hrushovski's argument and the Baumslag--Solitar argument in terms of a type in the coefficients of a system of equations and inequations.
In each case, one of the equations is \(\sigma(x)=x+c\), where \(\sigma\) is one of the given automorphisms.
The type includes the conditions \(\sum_{j<k}\sigma^j(c)\ne0\) for every \(k\geq1\) and the assertion that the system has no solution in the field.
Since \(\sigma^k(x)-x=\sum_{j<k}\sigma^j(c)\), the first coordinate \(x\) of any solution in an extension must have an infinite \(\sigma\)-orbit.
To realize any finite subset of the type, one chooses the coefficients using a periodic orbit of suitable length.
Given a realization of the full type, one can construct a regular extension in which the system has a solution.
Pseudo-existential closedness then gives a solution in the original field, a contradiction.

Here we use the actions on \(G/H_i\) in place of periodic orbits.
Since \(H_i\to H\), for any finite \(S\subseteq G\setminus H\) we can choose \(i\) with \(H_i\cap S=\varnothing\).
Under the hypotheses of \cref{lem:obstruction-finite-satisfiability}, we can choose \(z\in K\) with
\[
  H_i\leq\operatorname{Stab}_G(z),\quad \operatorname{Stab}_G(z)\cap S=\varnothing.
\]
Thus the cocycle \(g\mapsto\sigma_g(z)-z\) vanishes on \(H\) and is nonzero on \(S\).
Choose generators \(g_0,\ldots,g_{d-1}\) of \(G\) and put \(b_j=\sigma_{g_j}(z)-z\) for \(j<d\).
Using a nonzero class in the kernel of restriction from \(H_i\) to \(H\), we can choose \(e\) so that the system in \eqref{eq:cyclic-forbidden-formula} with coefficients \((\bar b,e)\) has no solution in \(K\).
If \(K\) were \(\ast\)-saturated, we could realize all the conditions in \eqref{eq:cyclic-universal-type} simultaneously.
We would obtain a cocycle \(\beta\) vanishing on \(H\) with \(\beta(g)\ne0\) for every \(g\notin H\), and a coefficient \(e\) fixed by \(H\) for which the system still has no solution in \(K\).
In particular, \(\ker\beta=H\).
But then \cref{prop:obstruction-regular-realization} gives a solution \((u,v)\) in a regular extension with \(\operatorname{Stab}_G(u)=H\), contradicting pseudo-existential closedness.
We apply \cref{thm:cohomological-obstruction} in \cref{sec:torsion-dichotomy,sec:separable-closedness}.

\subsection{Cocycles and cyclic equations}\label{subsec:cohomology-vanishing}
Modules are left modules, and \(\FF_p\) is always regarded as a trivial module.
We write \(K^+\) for the additive group of a field \(K\).

\Needspace{7\baselineskip}
\begin{lemma}\label{lem:regular-cocycle}
  Let \(K\) be a \(G\)-field and let \([\alpha]\in H^2(G,K^\times)\).
  Then there is a purely transcendental \(G\)-field extension \(E/K\) such that
  \[
    [\alpha]\in\ker\bigl(H^2(G,K^\times)\longrightarrow H^2(G,E^\times)\bigr).
  \]
  The same holds with \(K^+\) and \(E^+\) in place of \(K^\times\) and \(E^\times\).
\end{lemma}

\begin{proof}
  Let \(\alpha\) be a normalized \(2\)-cocycle representing the given class in \(H^2(G,K^\times)\).
  Put
  \[
    R=K[T_h^{\pm1}:h\in G\setminus\{1\}],\quad T_1=1.
  \]
  For each \(g\in G\), we extend the automorphism \(\sigma_g\) of \(K\) to an endomorphism of \(R\) by setting
  \[
    \sigma_g(T_h)=\alpha(g,h)\frac{T_{gh}}{T_g}.
  \]
  The extension is well-defined because each \(\alpha(g,h)T_{gh}/T_g\) is a unit in \(R\).
  The cocycle identity gives
  \[
    \sigma_g\sigma_h(T_t)
    =\frac{\sigma_g(\alpha(h,t))\alpha(g,ht)}{\alpha(g,h)}
    \frac{T_{ght}}{T_{gh}}
    =\alpha(gh,t)\frac{T_{ght}}{T_{gh}}
    =\sigma_{gh}(T_t).
  \]
  Normalization gives \(\sigma_1=\id\), and hence \(\sigma_{g^{-1}}\) is the inverse of \(\sigma_g\).
  The action on \(R\) extends to \(E=\Frac(R)\).
  The \(1\)-cochain \(u\colon G\to E^\times\) defined by \(u(g)=T_g\) satisfies
  \[
    (\delta u)(g,h)=\frac{T_g\sigma_g(T_h)}{T_{gh}}=\alpha(g,h).
  \]
  Thus the image of \([\alpha]\) in \(H^2(G,E^\times)\) is zero.
  The extension \(E/K\) is purely transcendental and therefore regular, even when the set of variables is infinite.
  The additive case follows by the same construction in additive notation, using a polynomial ring instead of a Laurent polynomial ring.
\end{proof}

Let \(K\) be a \(G\)-field and take coefficients in \(K^\times\) or \(K^+\).
For a finitely presented group \(G\), we can test whether a given \(2\)-cocycle is a coboundary by solving a finite system of difference equations and inequations over \(K\).
For \(1\)-cocycles, finite generation suffices.

\begin{lemma}[Cohomology vanishing]\label{lem:cocycle-absorption}
  Let \(K\) be a p.e.c.~\(G\)-field.
  \begin{enumerate}
    \item\label{it:absorb-two} If \(G\) is finitely presented, then \(H^2(G,K^\times)=H^2(G,K^+)=0\).
    \item\label{it:absorb-one} If \(G\) is finitely generated, then \(H^1(G,K^\times)=H^1(G,K^+)=0\).
  \end{enumerate}
\end{lemma}

\begin{proof}
  For \ref{it:absorb-two}, choose a finite presentation \(G=\langle s_0,\ldots,s_{d-1}\mid r_0,\ldots,r_{m-1}\rangle\).
  Let \(\alpha\) be a normalized \(2\)-cocycle representing an arbitrary class in \(H^2(G,K^\times)\).
  For any \(G\)-field extension \(E/K\), including \(E=K\), give \(E^\times\times G\) the group law
  \[
    (u,g)(v,h)=
    \bigl(u\sigma_g(v)\alpha(g,h)^{-1},gh\bigr).
  \]
  The cocycle identity is exactly the associativity condition.
  A section \(g\mapsto(u_g,g)\) of the projection to \(G\) is a homomorphism if and only if \(\delta u=\alpha\).
  The lifts \((x_j,s_j)\) of the generators define a homomorphic section of \(E^\times\times G\to G\) if and only if the finitely many relators evaluate to the identity.
  The relator equations, together with \(x_j\ne0\) for \(j<d\), form a finite system of difference equations and inequations over \(K\).
  Evaluating a fixed relator uses only finitely many values of \(\alpha\) and finitely many operators.
  Inverses of field elements can be expressed by additional variables with equations \(vw=1\).

  By \cref{lem:regular-cocycle}, there is a purely transcendental \(G\)-field extension \(E/K\) over which \(\alpha=\delta v\) for some cochain \(v\colon G\to E^\times\).
  Thus \(g\mapsto(v_g,g)\) is a homomorphic section of \(E^\times\times G\to G\).
  Taking \(x_j=v_{s_j}\) for \(j<d\) and assigning the corresponding inverses to the auxiliary variables gives a solution of the system in \(E\).
  Pseudo-existential closedness gives a solution in \(K\).
  The presentation then gives a homomorphic section and hence a cochain \(u\colon G\to K^\times\) with \(\delta u=\alpha\), so \(H^2(G,K^\times)=0\).
  For an additive cocycle, use instead the product
  \[
    (u,g)(v,h)=\bigl(u+\sigma_g(v)-\alpha(g,h),gh\bigr)
  \]
  on \(K^+\times G\).
  Using the presentation \(G=\langle s_0,\ldots,s_{d-1}\mid r_0,\ldots,r_{m-1}\rangle\) and \cref{lem:regular-cocycle}, we obtain \(H^2(G,K^+)=0\).

  For \ref{it:absorb-one}, let \(\eta\) be a \(K^\times\)-valued \(1\)-cocycle.
  By the cocycle identity, the rule \(\sigma_g(z)=\eta_gz\) extends the \(G\)-action on \(K\) to \(K(z)\), where \(z\) is transcendental over \(K\).
  For a finite generating tuple \(s_0,\ldots,s_{d-1}\), pseudo-existential closedness implies that the system
  \[
    z\ne0,\quad \sigma_{s_j}(z)=\eta_{s_j}z\quad(j<d)
  \]
  has a solution in \(K\).
  Two \(1\)-cocycles agreeing on generators agree on their inverses and products, so \(\eta_g=\sigma_g(z)/z\) for all \(g\).
  Thus \(H^1(G,K^\times)=0\).
  In the additive case, use the regular extension defined by \(\sigma_g(z)=z+\eta_g\) and apply pseudo-existential closedness to the corresponding finite system.
  We obtain \(\eta_g=\sigma_g(z)-z\) for all \(g\), and hence \(H^1(G,K^+)=0\).
\end{proof}

Throughout the rest of this section, \(p\) is a fixed prime and \(\chi\) is either \(0\) or a prime.
For a field \(K\) of characteristic \(\chi\), define a group \((A(K),\star)\) and a polynomial \(P(X)\) by
\[
  \renewcommand{\arraystretch}{1.2}
  \begin{array}{c|c|c}
              & (A(K),\star)     & P(X)   \\
    \hline
    \chi\ne p & (K^\times,\cdot) & X^p    \\
    \chi=p    & (K^+,+)          & X^p-X.
  \end{array}
\]
Write \(a^{-1_A}\) for the inverse of \(a\) in \(A(K)\).
Let \(P_K\colon A(K)\to A(K)\) be the homomorphism \(a\mapsto P(a)\).
Then \(A(K)/P(A(K))\) is an \(\FF_p\)-vector space.
If \(K\) is a \(G\)-field, then \(P_K\) is \(G\)-equivariant, so \(G\) acts on
\[
  \ker P_K=
  \begin{cases}
    \mu_p(K) & (\chi\neq p), \\
    \FF_p    & (\chi=p),
  \end{cases}
\]
where \(\mu_p(K)\) is the group of \(p\)-th roots of unity in \(K\).

Let \(K\) be a \(G\)-field and write \([e]\) for the class of \(e\in A(K)\) in \(A(K)/P(A(K))\).
For \(S\leq G\), let \(\Delta_S=\partial_S\circ\eta_S\) be the composite of the connecting maps
\[
  \bigl(A(K)/P(A(K))\bigr)^S
  \xlongrightarrow{\eta_S} H^1(S,P(A(K)))
  \xlongrightarrow{\partial_S} H^2(S,\ker P_K)
\]
for the two exact sequences
\[
  \begin{gathered}
    0\longrightarrow P(A(K))\longrightarrow A(K)\longrightarrow A(K)/P(A(K))\longrightarrow0,\\
    0\longrightarrow\ker P_K\longrightarrow A(K)\xlongrightarrow{P_K}P(A(K))\longrightarrow0.
  \end{gathered}
\]

\begin{lemma}\label{lem:fixed-neutralization}
  Suppose that \(G\) is finitely presented, \(H\leq G\) is finitely generated, and \(K\) is a p.e.c.~\(G\)-field of characteristic \(\chi\).
  Let
  \[
    0\ne c\in\ker\bigl(H^2(G,\ker P_K)\xlongrightarrow{\mathrm{res}}H^2(H,\ker P_K)\bigr).
  \]
  Then there is \(e\in A(K^H)\) such that \([e]\) is \(G\)-invariant and \(\Delta_G([e])=c\).
  In particular, \(e\notin A(K^G)\star P(A(K))\).
\end{lemma}

\begin{proof}
  By \cref{cor:subgroup-descent,lem:cocycle-absorption}, \(H^1(S,A(K))=0\) for \(S=G,H\).
  Thus \(\eta_S\) is surjective and \(\partial_S\) is injective.
  Since \(G\) is finitely presented, \(H^2(G,A(K))=0\) as well, so \(\partial_G\) is surjective.
  Restriction to \(H\) gives a commutative diagram with exact rows.
  \[
    \begin{array}{ccccccc}
      A(K^G)         & \longrightarrow & \bigl(A(K)/P(A(K))\bigr)^G & \xlongrightarrow{\Delta_G} & H^2(G,\ker P_K)                          & \longrightarrow & 0 \\
      \big\downarrow &                 & \big\downarrow             &                        & \big\downarrow{\scriptstyle\mathrm{res}}                       \\
      A(K^H)         & \longrightarrow & \bigl(A(K)/P(A(K))\bigr)^H & \xlongrightarrow{\Delta_H} & H^2(H,\ker P_K).
    \end{array}
  \]
  Choose \(\xi\in\bigl(A(K)/P(A(K))\bigr)^G\) with \(\Delta_G(\xi)=c\).
  Then \(\Delta_H(\xi)=\mathrm{res}(c)=0\).
  Exactness of the lower row gives \(e\in A(K^H)\) representing \(\xi\).
  Since \(\Delta_G([e])=c\ne0\), exactness of the upper row rules out any representative of \([e]\) in \(A(K^G)\).
\end{proof}

In \cref{prop:obstruction-regular-realization} we will adjoin solutions of cyclic equations indexed by \(G/H\).
Once we have defined the \(G\)-equivariant family, we can apply \cref{lem:equivariant-tensor-fields} if the quotient ring for each finite subfamily is an integral domain after extending scalars from \(K\) to \(K^\alg\).
The next fact gives a condition under which the extended ring is a field.

\begin{fact}\label{lem:independent-cyclic-equations}
  Let \(F\) be a field of characteristic \(\chi\), and let \(w_0,\ldots,w_{m-1}\in A(F)\) have \(\FF_p\)-linearly independent images in \(A(F)/P(A(F))\).
  Then
  \[
    R=F[Y_0,\ldots,Y_{m-1}]/\bigl(P(Y_j)-w_j:j<m\bigr)
  \]
  is a field extension of \(F\) of degree \(p^m\), and the monomials \(\prod_{j<m}Y_j^{n_j}\) with \(0\leq n_j<p\) form a basis of \(R\) over \(F\).
\end{fact}

\begin{proof}
  We have an isomorphism of \(F\)-algebras
  \[
    R\cong\bigotimes_{j<m}F[Y_j]/(P(Y_j)-w_j),
  \]
  where the tensor product is taken over \(F\).
  Each defining polynomial is monic of degree \(p\), so the monomials \(\prod_{j<m}Y_j^{n_j}\) with \(0\leq n_j<p\) form a basis of \(R\) over \(F\).
  In particular, \(\dim_F R=p^m\).
  Let \(F'=F\) if \(\chi=p\), and let \(F'=F(\zeta_p)\) for a primitive \(p\)-th root of unity \(\zeta_p\in F^\alg\) if \(\chi\ne p\).
  By \cref{lem:cyclotomic-extensions} (needed only when \(\chi\ne p\)), the images of the \(w_j\) in \(A(F')/P(A(F'))\) are still linearly independent.

  For each \(j<m\) choose a root \(y_j\in F^\alg\) of \(P(Y)-w_j\), and let \(E=F'(y_0,\ldots,y_{m-1})\).
  Then \(y_j\in A(E)\) for all \(j<m\).
  By the choice of \(F'\), we have \(\ker P_{F'}=\ker P_{F^\alg}\) and \(|\ker P_{F'}|=p\).
  Thus the roots of \(P(Y)-w_j\) are the \(p\) distinct elements \(y_j\star c\) with \(c\in\ker P_{F'}\).
  Hence \(E/F'\) is Galois, and the map
  \[
    \rho\colon\Gal(E/F')\longrightarrow(\ker P_{F'})^m,\quad
    \tau\longmapsto\bigl(\tau(y_j)\star y_j^{-1_A}\bigr)_{j<m},
  \]
  is injective.
  Since \(\Gal(E/F')\) fixes \(\ker P_{F'}\) pointwise, \(\rho\) is a homomorphism.

  For \(n\geq0\), write \([n]_A a\) for \(a^n\) if \(\chi\ne p\), and for \(na\) if \(\chi=p\).
  Suppose that \(\rho\) is not surjective.
  Then, by linear algebra over \(\FF_p\), there are integers \(0\leq n_j<p\), not all zero, such that \(([n_0]_A c_0)\star\cdots\star([n_{m-1}]_A c_{m-1})\) is the neutral element of \(A(F')\) for every \((c_j)_{j<m}\) in the image of \(\rho\).
  It follows that
  \[
    z=([n_0]_A y_0)\star\cdots\star([n_{m-1}]_A y_{m-1})
  \]
  is fixed by \(\Gal(E/F')\), so \(z\in A(F')\).
  Applying \(P\), we obtain
  \[
    ([n_0]_A w_0)\star\cdots\star([n_{m-1}]_A w_{m-1})
    =P(z)\in P(A(F')),
  \]
  which contradicts the linear independence of the images of the \(w_j\) in \(A(F')/P(A(F'))\).
  Therefore \(\rho\) is an isomorphism, and \([E:F']=p^m\).

  The \(F'\)-algebra homomorphism \(R\otimes_F F'\to E\) sending \(Y_j\) to \(y_j\) is surjective, and both sides have dimension \(p^m\) over \(F'\), so it is an isomorphism.
  Since \(R\) embeds into \(R\otimes_F F'\), the ring \(R\) is an integral domain of finite dimension over \(F\), and hence a field.
\end{proof}

\subsection{An obstruction from convergent sequences of subgroups}\label{subsec:converging-subgroups}
We define a set \(q(\bar x,e)\) of parameter-free universal formulas.
Under the hypotheses of \cref{lem:obstruction-finite-satisfiability}, \(q\) is finitely satisfiable in \(K\).
Yet no p.e.c.~\(G\)-field of characteristic \(\chi\) realizes \(q\) (\cref{cor:obstruction-type-omitted}).

Let \(G\) be finitely generated and let \(H\leq G\).
Fix generators \(g_0,\ldots,g_{d-1}\) of \(G\), let \(F_d\) be the free group on \(s_0,\ldots,s_{d-1}\), and let
\[
  \pi\colon F_d\longtwoheadrightarrow G,\quad s_j\longmapsto g_j\quad(j<d).
\]
We identify each element of \(F_d\) with its reduced word.
For \(\bar x=(x_0,\ldots,x_{d-1})\), define the \(\LL_G\)-terms \(\mathcal B_w(\bar x)\) recursively by
\[
  \begin{gathered}
    \mathcal B_1(\bar x):=0,\quad
    \mathcal B_{s_j}(\bar x):=x_j,\quad
    \mathcal B_{s_j^{-1}}(\bar x):=-\sigma_{g_j^{-1}}(x_j),\\
    \mathcal B_{ws}(\bar x):=\mathcal B_w(\bar x)+\sigma_{\pi(w)}\bigl(\mathcal B_s(\bar x)\bigr),
  \end{gathered}
\]
where in the last line \(w\ne1\), \(s\) is a single letter and the concatenation \(ws\) is reduced.

Let \(K\) be a \(G\)-field and \(\bar b\in K^d\).
After evaluation at \(\bar b\), the recursion for \(\mathcal B_{ws}\) remains valid when \(w=1\) or when \(w\) ends in \(s^{-1}\).
When \(w\) ends in \(s^{-1}\), the contributions of \(s^{-1}\) and \(s\) cancel since
\[
  \mathcal B_{s^{-1}}(\bar b)+\sigma_{\pi(s^{-1})}\bigl(\mathcal B_s(\bar b)\bigr)=0.
\]
Induction on the length of \(v\) now gives
\begin{equation}\label{eq:word-cocycle-terms}
  \mathcal B_{uv}(\bar b)=\mathcal B_u(\bar b)+\sigma_{\pi(u)}\bigl(\mathcal B_v(\bar b)\bigr)
  \quad(u,v\in F_d).
\end{equation}
For each \(g\in G\) fix \(w_g\in F_d\) with \(\pi(w_g)=g\), where \(w_1=1\), and let
\begin{equation}\label{eq:kernel-type}
  \Sigma(\bar x):=\{\mathcal B_w(\bar x)=0:w\in\ker\pi\}\cup\{\mathcal B_{w_h}(\bar x)=0:h\in H\}\cup\{\mathcal B_{w_g}(\bar x)\ne0:g\notin H\}.
\end{equation}
Suppose that \(\bar b\) realizes \(\Sigma\) in \(K\).
If \(\pi(u)=\pi(v)\), then \(v^{-1}u\in\ker\pi\), so \(\mathcal B_{v^{-1}u}(\bar b)=0\) by \eqref{eq:kernel-type}.
Applying \eqref{eq:word-cocycle-terms} to \(u=v(v^{-1}u)\), we obtain
\[
  \mathcal B_u(\bar b)=\mathcal B_v(\bar b)+\sigma_{\pi(v)}(\mathcal B_{v^{-1}u}(\bar b))=\mathcal B_v(\bar b).
\]
Hence \(\beta(g)=\mathcal B_{w_g}(\bar b)\) is independent of the lift.
Taking \(w_gw_h\) as a lift of \(gh\) gives the cocycle identity by \eqref{eq:word-cocycle-terms}, and \eqref{eq:kernel-type} determines the kernel. Thus
\begin{equation}\label{eq:beta-kernel}
  \beta(g)=\mathcal B_{w_g}(\bar b),\quad
  \beta(gh)=\beta(g)+\sigma_g(\beta(h)),\quad\ker\beta=H.
\end{equation}
If \(u\) is an element of a \(G\)-field extension of \(K\) such that \(\sigma_g(u)=u+\beta(g)\) for all \(g\in G\), then the stabilizer of \(u\) in \(G\) is \(H\).

In formulas we write \(v\in A\) for \(v\ne0\) if \(\chi\ne p\), and for \(v=v\) if \(\chi=p\).
Define
\[
  \Theta(u,v,e):=u\ne0\ \land\ v\in A\ \land\ P(v)=e\star\frac1u.
\]
Clearing the denominator and writing out \(\star\), we regard \(\Theta\) as a quantifier-free formula in the language of rings.
Let
\begin{equation}\label{eq:cyclic-forbidden-formula}
  \Phi(\bar x,e):=\exists u\,\exists v\left(\Theta(u,v,e)\ \land\ \bigwedge_{j<d}\sigma_{g_j}(u)=u+x_j\right).
\end{equation}
Thus \(\Phi(\bar b,e)\) holds in a \(G\)-field \(K\) if and only if there is \(u\in K^\times\) with \(\sigma_{g_j}(u)=u+b_j\) for all \(j<d\) such that the equation \(P(v)=e\star(1/u)\) has a solution \(v\in A(K)\).
Finally, let
\begin{equation}\label{eq:cyclic-universal-type}
  q(\bar x,e):=\Sigma(\bar x)\cup\{e\in A\}\cup\{\sigma_h(e)=e:h\in H\}\cup\{\neg\Phi(\bar x,e)\}.
\end{equation}
Thus \(q\) consists of parameter-free universal formulas in the \(d+1\) variables \(\bar x,e\).

We equip the set \(\Sub(G)\) of subgroups of \(G\) with the Chabauty topology, induced from \(\{0,1\}^G\) by identifying each subgroup with its characteristic function.
Thus \(H_i\to H\) if and only if for every \(g\in G\) there is \(i_0\) such that \(g\in H_i\iff g\in H\) for all \(i\geq i_0\).
Note that \(q\) does not depend on the sequence \((H_i)\) in \cref{lem:obstruction-finite-satisfiability}.

\Needspace{5\baselineskip}
\begin{lemma}\label{lem:obstruction-finite-satisfiability}
  Suppose that \(H\) is finitely generated, and let \((H_i)_{i<\omega}\) be a sequence of finitely presented subgroups of \(G\) containing \(H\) such that \(H_i\to H\) and
  \[
    \ker\bigl(H^2(H_i,\FF_p)\xlongrightarrow{\mathrm{res}}H^2(H,\FF_p)\bigr)\ne0\quad\text{for every } i<\omega.
  \]
  Then \(q(\bar x,e)\) is finitely satisfiable in every p.e.c.~\(G\)-field \(K\) of characteristic \(\chi\) such that \(X^p-1\) splits over \(K^G\).
\end{lemma}

\begin{proof}
  Fix a finite subset \(q_0\subseteq q\), and let \(\Sigma_0=q_0\cap\Sigma\).
  Choose a finite \(S\subseteq G\setminus H\) such that every inequality in \(\Sigma_0\) has the form \(\mathcal B_{w_s}(\bar x)\ne0\) for some \(s\in S\).
  Since \(H_i\to H\), we can choose \(i\) with \(H_i\cap S=\varnothing\).
  As \(H_i\) is finitely presented, it is finitely generated.
  By \cref{cor:pac-fixed-fields}, there is \(z\in K^{H_i}\) with \(\sigma_s(z)\ne z\) for every \(s\in S\).
  Put \(b_j=\sigma_{g_j}(z)-z\) for \(j<d\).
  By \eqref{eq:word-cocycle-terms} and induction on the length of \(w\),
  \[
    \mathcal B_w(\bar b)=\sigma_{\pi(w)}(z)-z\quad(w\in F_d).
  \]
  Since \(H\leq H_i\), we have \(\mathcal B_w(\bar b)=0\) for \(w\in\ker\pi\) and for \(w=w_h\) with \(h\in H\).
  For each \(s\in S\), our choice of \(z\) gives \(\mathcal B_{w_s}(\bar b)=\sigma_s(z)-z\ne0\).
  Thus \(\bar b\) realizes \(\Sigma_0\).

  Since \(X^p-1\) splits over \(K^G\), we can identify \(\ker P_K\) with the trivial \(G\)-module \(\FF_p\).
  For \(\chi\ne p\) choose a primitive \(p\)-th root of unity in \(K^G\), and for \(\chi=p\) use the prime subfield.
  Choose a nonzero class \(c_i\in H^2(H_i,\ker P_K)\) whose restriction to \(H\) vanishes.
  By \cref{cor:subgroup-descent}, \(K\) is p.e.c.~as an \(H_i\)-field.
  Since \(H_i\) is finitely presented and \(H\) is finitely generated, \cref{lem:fixed-neutralization} gives \(e_i\in A(K^H)\) with \(\Delta_{H_i}([e_i])=c_i\ne0\).

  Suppose that \(u,v\in K\) witness \(\Phi(\bar b,e_i)\).
  Then \(\sigma_{g_j}(u-z)=u-z\) for every \(j<d\), so \(u-z\in K^G\).
  Since \(z\in K^{H_i}\) and \(u\ne0\), we have \(u\in(K^{H_i})^\times\).
  The equation \(P(v)=e_i\star(1/u)\) gives
  \[
    e_i=(1/u)^{-1_A}\star P(v)\in A(K^{H_i})\star P(A(K)).
  \]
  Thus \(\Delta_{H_i}([e_i])=0\), contrary to our choice of \(e_i\).
  Hence \(K\models\neg\Phi(\bar b,e_i)\).
  As \(e_i\in A(K^H)\), the tuple \((\bar b,e_i)\) realizes \(q_0\) in \(K\).
\end{proof}

We now use the equality \(\ker\beta=H\) to solve one cyclic equation for each coset in \(G/H\).
We do not need any assumption on the roots of unity in \(K\).

\begin{proposition}\label{prop:obstruction-regular-realization}
  Let \(K\) be a \(G\)-field of characteristic \(\chi\), and let \((\bar b,e)\) be a realization of \(q\setminus\{\neg\Phi\}\) in \(K\).
  Then there is a regular \(G\)-field extension \(E/K\) such that \(E\models\Phi(\bar b,e)\).
\end{proposition}

\begin{proof}
  Let \(\beta\colon G\to K^+\) be the cocycle in \eqref{eq:beta-kernel}.
  Take \(u\) transcendental over \(K\) and put \(L=K(u)\).
  By the cocycle identity, the rule
  \[
    \sigma_g(u)=u+\beta(g)
  \]
  extends the \(G\)-action on \(K\) to \(L\).
  Since \(\beta(g_j)=b_j\), we have \(\sigma_{g_j}(u)=u+b_j\) for every \(j<d\).
  If \(v\) solves \(P(v)=e\star(1/u)\) in a \(G\)-field extension of \(K(u)\), then
  \[
    P(\sigma_g(v))=\sigma_g(e\star(1/u))
    =\sigma_g(e)\star\frac{1}{u+\beta(g)}=:W_{gH}\quad(g\in G).
  \]
  Since \(H\) fixes both \(e\) and \(u\), \(W_{gH}\) depends only on the coset \(gH\).
  Moreover, \(\sigma_g(W_\lambda)=W_{g\lambda}\) for all \(g\in G\) and \(\lambda\in G/H\).

  We show that the classes \([W_\lambda]\), \(\lambda\in G/H\), are linearly independent over \(\FF_p\) in \(A(K^\alg(u))/P(A(K^\alg(u)))\).
  Since \(\beta(g^{-1}h)=\sigma_{g^{-1}}(\beta(h)-\beta(g))\) and \(\ker\beta=H\), we have \(\beta(g)=\beta(h)\) if and only if \(gH=hH\).
  Thus the poles \(u=-\beta(g)\) are distinct as \(gH\) ranges over \(G/H\).
  Suppose \(\chi\ne p\) and that \(\prod_\lambda W_\lambda^{n_\lambda}\) is a \(p\)-th power in \(K^\alg(u)\), where \(0\leq n_\lambda<p\) and only finitely many \(n_\lambda\) are nonzero.
  Taking the valuation at \(u=-\beta(g)\) gives \(p\mid n_{gH}\), since \(W_{gH}\) has a simple pole there and every other \(W_\lambda\) is a unit.
  As \(gH\) was arbitrary, all the exponents vanish.
  If \(\chi=p\), every nontrivial \(\FF_p\)-linear combination of the \(W_\lambda\) has a simple pole and hence lies outside \(P(A(K^\alg(u)))\).
  Indeed, for \(f\in K^\alg(u)\), every pole of \(f^p-f\) has order divisible by \(p\).

  For \(\lambda\in G/H\) put
  \[
    \mathcal F(\lambda)=L[Y_\lambda]/(P(Y_\lambda)-W_\lambda).
  \]
  The maps \(\tau_{g,\lambda}\colon\mathcal F(\lambda)\to\mathcal F(g\lambda)\) acting by \(\sigma_g\) on \(L\) and sending \(Y_\lambda\) to \(Y_{g\lambda}\) are well-defined because \(P\) has prime-field coefficients and \(\sigma_g(W_\lambda)=W_{g\lambda}\).
  The maps \(\tau_{g,\lambda}\) satisfy the group law on coefficients and generators, so \(\mathcal F\) is a \(G\)-equivariant family of \(L\)-algebras over \(G/H\).
  For each finite subextension \(C/K\) of \(K^\alg/K\), the ring \(L\otimes_K C\) is a finite-dimensional integral domain over \(L\), hence a field.
  The multiplication map \(L\otimes_K C\to C(u)\) is injective, with image containing both \(C\) and \(u\).
  Taking the union over \(C\) gives \(L\otimes_K K^\alg\cong K^\alg(u)\).
  For each finite \(U\subseteq G/H\), the ring \(\mathcal F_U\otimes_K K^\alg\) is the tensor product over \(K^\alg(u)\) of the algebras \(K^\alg(u)[Y_\lambda]/(P(Y_\lambda)-W_\lambda)\) for \(\lambda\in U\).
  Since the classes \([W_\lambda]\) are linearly independent over \(\FF_p\), the tensor product is a field by \cref{lem:independent-cyclic-equations}.
  Thus \(E=\Frac(\mathcal F_{G/H})\) is a regular \(G\)-field extension of \(K\) by \cref{lem:equivariant-tensor-fields}.
  The image \(v\) of \(Y_H\) satisfies \(P(v)=e\star(1/u)\), and \(v\ne0\) when \(\chi\ne p\) since \(e\ne0\).
  Hence \(u,v\) witness \(\Phi(\bar b,e)\) in \(E\).
\end{proof}

\begin{corollary}\label{cor:obstruction-type-omitted}
  No p.e.c.~\(G\)-field of characteristic \(\chi\) realizes \(q(\bar x,e)\).
\end{corollary}

\begin{proof}
  Suppose that \((\bar b,e)\) realizes \(q\) in \(K\).
  By \cref{prop:obstruction-regular-realization}, \(\Phi(\bar b,e)\) holds in a regular \(G\)-field extension of \(K\).
  Since \(\Phi\) is existential and \(K\) is p.e.c., it holds in \(K\), contrary to \(\neg\Phi\in q\).
\end{proof}

Under the hypotheses of \cref{lem:obstruction-finite-satisfiability}, \(K\) cannot be \(\ast\)-saturated, since \(q\) is finitely satisfiable in \(K\) but omitted there.
For the application in \cref{sec:separable-closedness}, the group \(G\) acts on a finite extension of \(K\), whereas on \(K\) the action factors through \(G/N\).
We will express \(q\) in coordinates so that we can apply \(\ast\)-saturation in the base field.
We will also remove the assumption on \(p\)-th roots of unity.

\begin{theorem}[Cohomological obstruction]\label{thm:cohomological-obstruction}
  Suppose that \(G\) is finitely generated, \(N\trianglelefteq G\) is finite, and \(H\leq G\) is finitely generated.
  Let \((H_i)_{i<\omega}\) be a sequence of finitely presented subgroups of \(G\) containing \(H\) such that \(H_i\to H\) and, for some prime \(p\),
  \[
    \ker\bigl(H^2(H_i,\FF_p)\xlongrightarrow{\mathrm{res}}H^2(H,\FF_p)\bigr)\ne0\quad\text{for every } i<\omega.
  \]
  Let \(K\) be a \(\ast\)-saturated p.e.c.~\((G/N)\)-field, and let \(\pi_N\colon G\twoheadrightarrow G/N\) be the quotient map.
  Then there is no finite \(G\)-field extension \(L/K_{\pi_N}\) on which \(N\) acts faithfully.
\end{theorem}

\begin{proof}
  Suppose that \(L/K_{\pi_N}\) is a finite \(G\)-field extension on which \(N\) acts faithfully, and write \(\chi=\operatorname{char}K\).
  Let \(L_s\) be the maximal separable subextension of \(L/K\).
  Every element of \(G\) fixes \(K\) setwise and therefore preserves separability over \(K\), so it maps \(L_s\) onto itself.
  Suppose \(\chi>0\).
  For each \(x\in L\), the minimal polynomial of \(x\) over \(K\) has the form \(h(X^{\chi^r})\) with \(r\geq0\) and \(h\in K[X]\) separable.
  Thus \(x^{\chi^r}\in L_s\), so \(L/L_s\) is purely inseparable.
  If \(n\in N\) fixes \(L_s\) pointwise, then \(\sigma_n(x)^{\chi^r}=x^{\chi^r}\), whence \(\sigma_n(x)=x\).
  In characteristic zero \(L_s=L\).
  Hence \(N\) acts faithfully on \(L_s\), and we may replace \(L\) by \(L_s\).
  Now \(L\) is p.e.c.~as a \(G\)-field by \cref{prop:finite-separable-ascent}.

  \emph{The case where \(X^p-1\) splits over \(L^G\).}
  This includes the case \(\chi=p\).
  By \cref{lem:obstruction-finite-satisfiability}, \(q\) is finitely satisfiable in \(L\).
  In \cref{prop:finite-separable-ascent} we used the coefficients of the action as parameters.
  Here we apply \(\ast\)-saturation in \(K\) over the empty set, so we fix the degree \(m=[L:K]\) and let the coefficients defining \(L\) and its action vary.

  As in \cref{subsec:flatness-criterion}, choose a primitive element \(\alpha\) of \(L/K\) with minimal polynomial \(f=P_{\bar f}\) and identify \(L\) with \(\mathcal A_f\).
  For each generator \(g_j\), write
  \[
    \sigma_{g_j}(\alpha)=u_j(\alpha),\quad
    \sigma_{g_j^{-1}}(\alpha)=v_j(\alpha),\quad
    u_j=S_{\bar u_j},\quad v_j=S_{\bar v_j}.
  \]
  We now treat \(\bar c=(\bar f,(\bar u_j,\bar v_j)_{j<d})\) as a tuple of \((1+2d)m\) variables.

  We define a set \(\mathcal D_m(\bar c)\) of parameter-free universal \(\LL_{G/N}\)-formulas.
  First require \(\operatorname{Sep}_m(\bar f)\) as in \eqref{eq:separable-code}.
  We adapt the proof of \cref{fact:finite-galois-first-order} to the \(G/N\)-action on the coefficients.
  For \(f=P_{\bar f}\), put \(\alpha=X+(f)\) in \(\mathcal A_f\).
  For each \(j<d\), we seek an automorphism \(\tau_j\) of \(\mathcal A_f\) extending \(\sigma_{g_jN}\) and sending \(\alpha\) to \(u_j(\alpha)\).
  We require \(\tau_j^{-1}\) to extend \(\sigma_{g_j^{-1}N}\) and send \(\alpha\) to \(v_j(\alpha)\).
  The automorphism \(\tau_j\) exists if and only if
  \[
    \begin{aligned}
      \sigma_{g_jN}(f)(u_j(X))        & \equiv0,  &
      \sigma_{g_j^{-1}N}(f)(v_j(X))   & \equiv0,    \\
      \sigma_{g_jN}(v_j)(u_j(X))      & \equiv X, &
      \sigma_{g_j^{-1}N}(u_j)(v_j(X)) & \equiv X
    \end{aligned}
    \pmod{f(X)}.
  \]
  The operators on polynomials act coefficientwise.
  For each \(j<d\), include in \(\mathcal D_m\) the four congruences modulo \(f(X)\) expressing the existence of \(\tau_j\).
  Recall the two surjections
  \[
    F_d\xlongrightarrow{\pi}G\xlongrightarrow{\pi_N}G/N.
  \]
  For any tuple \(\bar c\) satisfying \(\operatorname{Sep}_m(\bar f)\) and the four congruences modulo \(f(X)\) for each \(j<d\), the assignment \(s_j\mapsto\tau_j\) defines an action \(\tau\) of \(F_d\) on \(\mathcal A_f\) with
  \[
    \tau(s_j)|_K=\sigma_{g_jN},\quad \tau(s_j)(\alpha)=u_j(\alpha)\quad(j<d).
  \]
  Using the chosen lifts \(w_n\in F_d\) of \(n\in N\), we add to \(\mathcal D_m\) the conditions
  \[
    \tau(w)(\alpha)=\alpha\quad(w\in\ker\pi),\quad
    \tau(w_n)(\alpha)\ne\alpha\quad(1\ne n\in N).
  \]
  Since \(\tau(w)|_K=\sigma_{\pi_N(\pi(w))}\) and \(\mathcal A_f=K(\alpha)\), the equalities say exactly that the action factors through \(G\).
  As \(N\) fixes \(K\) pointwise, the finitely many inequalities then express faithfulness of the \(N\)-action.
  For each word \(w\), we compute the coordinates of \(\tau(w)(\alpha)\) by successive substitutions and reduction modulo \(f\).
  Each condition on the action is therefore quantifier-free.
  The remaining condition \(\operatorname{Sep}_m(\bar f)\) is universal by \eqref{eq:separable-code}.
  Since \(G\) is finitely generated, \(\bar c\) is finite even if there are infinitely many relations.

  We translate the field operations in the power basis of \(\alpha\) and use the rule
  \[
    \sigma_{g_j}\bigl(S_{\bar a}(\alpha)\bigr)
    =S_{\sigma_{g_jN}(\bar a)}\bigl(u_j(\alpha)\bigr)
    \quad(\bar a\in K^m),
  \]
  with the analogous rule for \(g_j^{-1}\) and \(v_j\).
  Write \(\bar z^\flat\) for the coordinates of \(\bar z\) in the power basis \(1,\alpha,\ldots,\alpha^{m-1}\), and express each \(\sigma_g\) using the chosen word \(w_g\).
  If \(t_i\) and \(t'_i\) are the coordinates of \(t\) and \(t'\), respectively, then \(t=t'\) translates to \(\bigwedge_{i<m}(t_i=t'_i)\) and \(t\ne t'\) to \(\bigvee_{i<m}(t_i\ne t'_i)\).
  Each universal quantifier becomes a block of \(m\) universal quantifiers, one for each coordinate.
  Thus for every parameter-free universal \(\LL_G\)-formula \(\varphi(\bar z)\) there is a parameter-free universal \(\LL_{G/N}\)-formula \(\varphi^\flat(\bar c,\bar z^\flat)\) such that
  \[
    \mathcal A_f\models\varphi(\bar z)
    \quad\Longleftrightarrow\quad
    K\models\varphi^\flat(\bar c,\bar z^\flat)
  \]
  whenever \(\bar c\) realizes \(\mathcal D_m\).

  Writing \(\bar z=(\bar x,e)\), consider the following set of parameter-free universal formulas.
  \begin{equation}\label{eq:finite-action-code-type}
    \mathcal D_m(\bar c)\cup
    \bigl\{\varphi^\flat(\bar c,\bar z^\flat):\varphi(\bar z)\in q\bigr\}.
  \end{equation}
  The free variables in \eqref{eq:finite-action-code-type} are the \((1+2d)m\) entries of \(\bar c\) and the \((d+1)m\) entries of \(\bar z^\flat\).
  Let \(q_0\subseteq q\) be finite.
  Since \(q\) is finitely satisfiable in \(L\), choose \(\bar a\) in \(L\) realizing \(q_0\).
  For the coefficient tuple \(\bar c\) of \(L/K\) and its \(G\)-action, we have
  \[
    K\models\mathcal D_m(\bar c)\cup
    \bigl\{\varphi^\flat(\bar c,\bar a^\flat):\varphi\in q_0\bigr\}.
  \]
  The original coefficients satisfy all of \(\mathcal D_m\), and each finite subset of \eqref{eq:finite-action-code-type} involves only finitely many formulas translated from \(q\).
  Thus \eqref{eq:finite-action-code-type} is finitely satisfiable in \(K\).

  By \(\ast\)-saturation, choose a realization \((\bar c',\bar a')\) of \eqref{eq:finite-action-code-type} in \(K\).
  The tuple \(\bar c'\) defines a finite separable \(G\)-field extension \(L'/K_{\pi_N}\) on which \(N\) acts faithfully.
  By the translation \(\varphi\mapsto\varphi^\flat\), \(\bar a'\) gives the coordinates of a realization of \(q\) in \(L'\).
  But \(L'\) is p.e.c.~by \cref{prop:finite-separable-ascent} and hence omits \(q\) by \cref{cor:obstruction-type-omitted}, which requires no splitting assumption on \(L'\).

  \Needspace{5\baselineskip}
  \emph{Removing the splitting hypothesis.}
  Suppose \(\chi\ne p\), and choose a primitive \(p\)-th root of unity \(\zeta\in L^\alg\).
  Since \(L\) is p.e.c., \cref{lem:cyclotomic-ascent} gives a normal subgroup \(G'\) of \(G\) of index dividing \(p-1\) whose action on \(L\) extends to \(L(\zeta)\) fixing \(\zeta\).
  Put \(N'=N\cap G'\).
  The group \(N'\) acts faithfully on \(L\), hence on \(L(\zeta)\), and \(G'/N'\) embeds naturally in \(G/N\).
  By \cref{cor:subgroup-descent}, \(K\) is a \(\ast\)-saturated p.e.c.~\((G'/N')\)-field.
  The extension \(L(\zeta)/K\) is finite separable and \(X^p-1\) splits over \(L(\zeta)^{G'}\).

  Put
  \[
    H'=H\cap G',\quad H_i'=H_i\cap G'\quad(i<\omega).
  \]
  By the Reidemeister--Schreier theorem \cite[Chapter~II, Section~4]{LyndonSchupp1977}, \(G'\) and \(H'\) are finitely generated and each \(H_i'\) is finitely presented.
  We have \(H'\leq H_i'\) and \(H_i'\to H'\) in \(\Sub(G')\), since membership of an element of \(G'\) in \(H_i'\) is exactly its membership in \(H_i\).
  Set \(m_i=[H_i:H_i']\), which divides \([G:G']\) and is therefore prime to \(p\).
  The restriction--corestriction formula \cite[Chapter~III, Section~9]{Brown1982} gives
  \[
    \operatorname{cor}_{H_i'}^{H_i}\circ\operatorname{res}_{H_i'}^{H_i}
    =m_i\,\id\quad\text{on }H^2(H_i,\FF_p).
  \]
  Restriction to \(H_i'\) is therefore injective.
  If \(\xi_i\ne0\) restricts to zero on \(H\), its restriction \(\xi_i'\) to \(H_i'\) is nonzero and satisfies
  \[
    \operatorname{res}_{H'}^{H_i'}(\xi_i')
    =\operatorname{res}_{H'}^H\bigl(\operatorname{res}_H^{H_i}(\xi_i)\bigr)=0.
  \]
  Applying the splitting case to \(G',N',H',(H_i')\), with base field \(K\) and extension \(L(\zeta)\), gives the required contradiction.
\end{proof}

Taking \(N=\{1\}\) and \(L=K\) recovers the nonexistence assertion at the start of this section.

\section{The torsion dichotomy}\label{sec:torsion-dichotomy}
We apply \cref{thm:cohomological-obstruction} to prove that if a \(\ast\)-saturated p.e.c.~\(G\)-field exists, then \(G\) is torsion-free or locally finite.

\subsection{Prime-order subgroups and mixed torsion}\label{subsec:prime-order-subgroups}
We use two sequences of subgroups, one converging to the trivial subgroup and the other to a subgroup of order \(p\).

\begin{proposition}\label{prop:finite-prime-subgroups}
  If \(G\) is finitely generated and admits a \(\ast\)-saturated p.e.c.~\(G\)-field, then, for each prime \(p\), it has only finitely many subgroups of order \(p\).
\end{proposition}

\begin{proof}
  Let \(K\) be a \(\ast\)-saturated p.e.c.~\(G\)-field.
  Suppose that \(G\) has a sequence \((P_i)_{i<\omega}\) of distinct subgroups of order \(p\).
  Each nonidentity element belongs to at most one \(P_i\), so \(P_i\to\{1\}\) in \(\Sub(G)\).
  Each \(P_i\cong C_p\) is finitely presented, and \(H^2(P_i,\FF_p)\ne0\).
  Indeed, the central extension
  \[
    1\longrightarrow C_p\longrightarrow C_{p^2}\longrightarrow C_p\longrightarrow1
  \]
  does not split, since every element of order \(p\) in \(C_{p^2}\) lies in the kernel.
  The nonzero class in \(H^2(P_i,\FF_p)\) defined by the central extension \(C_{p^2}\twoheadrightarrow C_p\) restricts to zero on \(\{1\}\).
  This contradicts \cref{thm:cohomological-obstruction} with \(N=H=\{1\}\), \(H_i=P_i\) and \(L=K\).
\end{proof}

The next lemma gives a sequence of subgroups of \(C_p\times\ZZ\) for two applications of \cref{thm:cohomological-obstruction}.
In \cref{prop:cpz-obstruction} we take \(N=\{1\}\) and \(L=K\).
In \cref{prop:no-finite-separable-action} we take \(N=H=\langle a\rangle\cong C_p\).
Then \(N\) fixes \(K\) pointwise and acts faithfully on the Galois closure \(\hat L\) of a finite separable extension \(L/K\).

\begin{lemma}\label{lem:cpz-cohomology}
  Let \(p\) be prime and \(G=\langle a, t\mid a^p=1, [a,t]=1\rangle\).
  Put
  \[
    H=\langle a\rangle,\quad H_i=\langle a,t^{(p+1)^i}\rangle\quad(i<\omega).
  \]
  Then \(H\) and all \(H_i\) are finitely presented, \(H_i\to H\) in \(\Sub(G)\), and
  \[
    \ker\bigl(H^2(H_i,\FF_p)\xlongrightarrow{\mathrm{res}}H^2(H,\FF_p)\bigr)\ne0
    \quad(i<\omega).
  \]
\end{lemma}

\begin{proof}
  Put \(d_i=(p+1)^i\).
  We have \(H\cong C_p\) and \(H_i\cong C_p\times\ZZ\), so all these groups are finitely presented.
  Each \(H_i\) contains \(H\).
  If \(a^jt^n\notin H\), then \(n\ne0\), so \(d_i\nmid n\) for all sufficiently large \(i\).
  Thus \(H_i\to H\).

  Consider the central extension of \(G\) by \(\langle z\rangle\cong C_p\) given by
  \[
    \widetilde G=(\langle A\rangle\times\langle z\rangle)\rtimes\langle T\rangle
    \longrightarrow G,\quad A\longmapsto a,\quad z\longmapsto1,\quad T\longmapsto t,
  \]
  where \(A\) has order \(p\), \(T\) has infinite order, \(TAT^{-1}=zA\) and \(TzT^{-1}=z\).
  The extension splits over \(H\) via \(a\mapsto A\).
  Over \(H_i\), however, the commuting elements \(t^{d_i}\) and \(a\) have no commuting lifts.
  Indeed,
  \[
    T^{d_i}AT^{-d_i}A^{-1}=z^{d_i}=z\ne1,
  \]
  and changing either lift by a power of the central element \(z\) leaves the commutator unchanged.
  Hence the class of the extension restricts to a nonzero element of \(H^2(H_i,\FF_p)\) whose restriction to \(H\) is zero.
\end{proof}

\begin{proposition}\label{prop:cpz-obstruction}
  Let \(p\) be a prime and let \(G\) be a group containing a subgroup isomorphic to \(C_p\times\ZZ\).
  Then no \(\ast\)-saturated p.e.c.~\(G\)-field exists in any characteristic.
\end{proposition}

\begin{proof}
  If \(K\) were a \(\ast\)-saturated p.e.c.~\(G\)-field, it would be a \(\ast\)-saturated p.e.c.~\((C_p\times\ZZ)\)-field by \cref{cor:subgroup-descent}.
  This contradicts \cref{thm:cohomological-obstruction} applied to \(C_p\times\ZZ\) with \(N=\{1\}\), \(L=K\) and the subgroups of \cref{lem:cpz-cohomology}.
\end{proof}

\begin{lemma}\label{lem:mixed-torsion}
  If \(G\) admits a \(\ast\)-saturated p.e.c.~\(G\)-field, it cannot contain both a nonidentity element of finite order and an element of infinite order.
\end{lemma}

\begin{proof}
  Suppose that \(G\) contains an element \(x\) of order \(n>1\) and an element \(t\) of infinite order.
  Choose a prime \(p\mid n\) and put \(a=x^{n/p}\).
  Then \(a\) has order \(p\).
  By \cref{cor:subgroup-descent,prop:finite-prime-subgroups}, the group \(\langle a,t\rangle\) has only finitely many subgroups of order \(p\), whose union contains every conjugate of \(a\) in \(\langle a,t\rangle\).
  Thus some positive power \(t^m\) commutes with \(a\).
  Since \(\langle a\rangle\cap\langle t^m\rangle=\{1\}\), we have \(\langle a,t^m\rangle\cong C_p\times\ZZ\), contrary to \cref{prop:cpz-obstruction}.
\end{proof}

\subsection{Finite normal closures and the dichotomy}\label{subsec:finite-normal-closures}
By \cref{lem:mixed-torsion}, a group \(G\) admitting a \(\ast\)-saturated p.e.c.~\(G\)-field is either torsion-free or a torsion group.
To prove that every finitely generated torsion group \(G\) admitting a \(\ast\)-saturated p.e.c.~\(G\)-field is finite, we use the following form of Dietzmann's lemma \cite[Lemma~14.5.7]{Robinson1996}.

\begin{fact}[Dietzmann's lemma]\label{lem:dicman}
  If a finite-order element \(x\) of a group \(G\) has a finite conjugacy class \(x^G=\{gxg^{-1}:g\in G\}\), its normal closure \(\langle x^G\rangle\) is finite.
\end{fact}

\begin{theorem}\label{thm:fg-torsion-dichotomy}
  If \(G\) is finitely generated and admits a \(\ast\)-saturated p.e.c.~\(G\)-field, then \(G\) is finite or torsion-free.
\end{theorem}

\begin{proof}
  Let \(K\) be a \(\ast\)-saturated p.e.c.~\(G\)-field.
  By \cref{lem:mixed-torsion}, we may assume that \(G\) is a torsion group.
  We prove that \(G\) is finite by induction on the product \(P\) of the orders of a finite tuple of generators of \(G\).
  If \(P=1\), then \(G\) is trivial.

  Otherwise choose a generator \(x\) of order \(n>1\) and a prime \(p\mid n\).
  The element \(a=x^{n/p}\) has order \(p\).
  By \cref{prop:finite-prime-subgroups}, \(G\) has only finitely many elements of order \(p\), so \(a^G\) is finite.
  By \cref{lem:dicman}, the normal closure \(N=\langle a^G\rangle\) of \(a\) in \(G\) is finite.
  Hence \(K^N\) is a \(\ast\)-saturated p.e.c.~\((G/N)\)-field by \cref{prop:normal-fixed-descent}.
  In \(G/N\) the order of \(xN\) divides \(n/p\), and none of the other orders increases.
  The product of the orders of the images is therefore at most \(P/p<P\).
  By induction \(G/N\) is finite, and so is \(G\).
\end{proof}

\Needspace{5\baselineskip}
\begin{theorem}[Torsion dichotomy]
  \label{thm:torsion-dichotomy}
  Let \(G\) be any group.
  If a \(\ast\)-saturated p.e.c.~\(G\)-field exists, then \(G\) is torsion-free or locally finite.
\end{theorem}

\begin{proof}
  Suppose that \(G\) contains a nonidentity element \(a\) of finite order.
  For any finite subset \(S\subseteq G\), the subgroup \(H=\langle S,a\rangle\) admits a \(\ast\)-saturated p.e.c.~\(H\)-field by \cref{cor:subgroup-descent}.
  Since \(H\) contains \(a\), it is finite by \cref{thm:fg-torsion-dichotomy}.
  Thus \(\langle S\rangle\) is finite for every finite subset \(S\subseteq G\), so \(G\) is locally finite.
\end{proof}

\section{Forcing separable closedness}\label{sec:separable-closedness}
By \cref{thm:torsion-dichotomy}, if a \(\ast\)-saturated p.e.c.~\(G\)-field exists and \(G\) is not locally finite, then \(G\) is torsion-free and contains an element of infinite order.
In this section we prove that if \(G\) contains an element of infinite order, then every \(\ast\)-saturated p.e.c.~\(G\)-field is separably closed (\cref{thm:separable-closure}).
By \cref{cor:subgroup-descent}, it suffices to prove this for \(G=\ZZ\).
We write a \(\ZZ\)-field as \((K,\sigma)\), where \(n\in\ZZ\) acts as \(\sigma^n\).

Let \((K,\sigma)\) be a \(\ast\)-saturated p.e.c.~\(\ZZ\)-field.
We first use \cref{thm:cohomological-obstruction} to show that \(\sigma\) cannot extend to an automorphism of any proper finite separable extension of \(K\) (\cref{prop:no-finite-separable-action}).
It remains to show that the underlying field \(K\) has no proper finite separable extension.
Suppose that \(L/K\) is a proper finite separable extension, with no action assumed on \(L\).
Using characteristic polynomials, we construct a set of parameter-free universal formulas in finitely many variables. Every finite subset has a realization in \(K\), but the whole set does not.
This contradicts the \(\ast\)-saturation of \(K\).

\Needspace{10\baselineskip}
\subsection{Finite separable \texorpdfstring{\(\ZZ\)}{Z}-field extensions}\label{subsec:finite-separable-z-extensions}
\begin{proposition}\label{prop:no-finite-separable-action}
  If \(K\) is a \(\ast\)-saturated p.e.c.~\(\ZZ\)-field, then \(K\) has no proper finite separable \(\ZZ\)-field extension.
\end{proposition}

\begin{proof}
  Suppose that \(L/K\) is a proper finite separable extension and that \(\eta\in\Aut(L,K)\) extends \(\sigma\).
  Let \(\hat L\) be the Galois closure of \(L/K\).
  By \cref{fact:galois-closure-lift}, we can lift \(\eta\) to some \(\hat\eta\in\Aut(\hat L,L,K)\).

  The group \(\Gamma=\Gal(\hat L/K)\) is finite, and it is nontrivial because \(\hat L\supseteq L\ne K\).
  Since \(\hat\eta(K)=K\), conjugation by \(\hat\eta\) is an automorphism of \(\Gamma\).
  As \(\Aut(\Gamma)\) is finite, there is \(r\geq1\) such that \(\hat\eta^r\) commutes with every element of \(\Gamma\).
  Choose a prime \(p\) dividing \(|\Gamma|\) and an element \(\tau\in\Gamma\) of order \(p\).
  Let
  \[
    G=\langle a,t\mid a^p=1,\ [a,t]=1\rangle,
    \quad N=\langle a\rangle.
  \]
  Since \(\tau^p=1\) and \(\tau\) commutes with \(\hat\eta^r\), the assignments \(a\mapsto\tau\) and \(t\mapsto\hat\eta^r\) define an action of \(G\) on \(\hat L\).
  The subgroup \(N\) acts faithfully on \(\hat L\) and trivially on \(K\).
  Let \(\pi_N\colon G\twoheadrightarrow G/N\) be the quotient map and identify \(G/N\) with \(\ZZ\) via \(tN\mapsto1\).
  Then \(tN\) acts on \(K\) as \(\sigma^r\).
  By \cref{cor:subgroup-descent} applied to \(r\ZZ\leq\ZZ\), \((K,\sigma^r)\) is a \(\ast\)-saturated p.e.c.~\(\ZZ\)-field.

  We use the same sequence \(H_i=\langle a,t^{(p+1)^i}\rangle\) as in \cref{prop:cpz-obstruction}, now with \(N=H=\langle a\rangle\).
  By \cref{lem:cpz-cohomology}, \cref{thm:cohomological-obstruction} rules out the finite \(G\)-field extension \(\hat L/(K,\sigma^r)_{\pi_N}\) just constructed.
  Here we use \(\ast\)-saturation only for the base field \((K,\sigma^r)\).
\end{proof}

\subsection{Characteristic polynomials and regular extensions}\label{subsec:characteristic-polynomials}

In this subsection and the next, we use the notation of \cref{subsec:flatness-criterion} with \(m\geq2\).
Let \(K\) be a field and \(f=P_{\bar f}\in K[X]\) a monic polynomial of degree \(m\).
In \(\mathcal A_f=K[X]/(f)\), write \(\alpha=X+(f)\).
Since \(\alpha^m=-S_{\bar f}(\alpha)\), multiplication by \(\alpha\) in the ordered basis \(1,\alpha,\ldots,\alpha^{m-1}\) is represented by the companion matrix
\[
  M_\alpha=
  \begin{pmatrix}
    0      & \cdots & 0      & -f_0     \\
    1      & \ddots & \vdots & -f_1     \\
    \vdots & \ddots & 0      & \vdots   \\
    0      & \cdots & 1      & -f_{m-1}
  \end{pmatrix}.
\]
For \(x=S_{\bar x}(\alpha)\), multiplication by \(x\) is represented by \(M_x=S_{\bar x}(M_\alpha)=\sum_{j<m}x_jM_\alpha^j\).
Define \(\mathbf c_{\bar f}\colon K^m\to K^m\) by
\begin{equation}\label{eq:characteristic-map}
  P_{\mathbf c_{\bar f}(\bar x)}(X)
  =\det(XI_m-M_x);
\end{equation}
that is, \(\mathbf c_{\bar f}(\bar x)\) consists of the non-leading coefficients of the characteristic polynomial of multiplication by \(x\) on \(\mathcal A_f\).
Each coordinate of \(\mathbf c_{\bar f}(\bar x)\) is a polynomial in \(\bar f,\bar x\) with integer coefficients.

Now suppose that \(K\models\operatorname{Sep}_m(\bar f)\), so \(L=\mathcal A_f\) is a separable field extension of \(K\) of degree \(m\).
Then for \(x=S_{\bar x}(\alpha)\in L\),
\begin{equation}\label{eq:primitive-test}
  \Delta(\mathbf c_{\bar f}(\bar x))\ne0
  \quad\Longleftrightarrow\quad K(x)=L.
\end{equation}
Indeed, let \(h_x\) be the minimal polynomial of \(x\) over \(K\).
Choose a basis of \(L\) over \(K(x)\).
For each basis element \(v\), multiplication by \(x\) on \(K(x)v\) has characteristic polynomial \(h_x\) over \(K\).
Thus the characteristic polynomial of multiplication by \(x\) on \(L\) is \(h_x^{[L:K(x)]}\).
Since \(h_x\) is separable, \(h_x^{[L:K(x)]}\) is separable exactly when \(K(x)=L\).

Suppose now that \((K,\sigma)\) is a p.e.c.~\(\ZZ\)-field.
In \cref{subsec:extending-automorphisms} we show that if \(\bar b\in K^m\) satisfies \(\Delta(\bar b-\sigma^j(\bar b))\ne0\) for every \(j\geq1\), then there is a primitive element \(x\) of \(L/K\) for which \(\sigma\) fixes every coefficient of \(h_x+S_{\bar b}\).

To see why we add \(S_{\bar b}\), consider a periodic tuple \(\bar b\), say \(\sigma^n(\bar b)=\bar b\) for some \(n\geq1\).
If \(\sigma\) fixes the coefficients of \(h_x+S_{\bar b}\) for a primitive element \(x\) of \(L/K\), then \(\sigma^n(h_x)=h_x\), so \(\sigma^n\) extends to an automorphism of \(L=K(x)\) fixing \(x\).

For \(\bar b\) satisfying the discriminant conditions, we seek \(\bar x\) such that \(\bar t=\mathbf c_{\bar f}(\bar x)+\bar b\) is fixed by \(\sigma\) and \(\Delta(\bar t-\bar b)\ne0\).
First take \(\bar t\) algebraically independent over \(K\) and extend \(\sigma\) to \(K(\bar t)\) by fixing \(\bar t\).
Then \(\Delta(\bar t-\bar b)\ne0\), since over \(K^\alg\) there are monic polynomials of degree \(m\) with distinct roots.
Any solution \(\bar x\) in a \(\ZZ\)-field extension of \(K(\bar t)\) satisfies
\(\mathbf c_{\sigma^j(\bar f)}(\sigma^j(\bar x))+\sigma^j(\bar b)=\bar t\) for every \(j\in\ZZ\).
The next lemma gives a condition under which we can solve any finite subsystem in a regular extension of \(K\), treating the tuples \(\sigma^j(\bar x)\) as separate unknowns.

\Needspace{13\baselineskip}
\begin{lemma}\label{lem:independent-symmetric-covers}
  Let \(\bar t=(t_0,\ldots,t_{m-1})\) be algebraically independent over \(K\), let \(s\geq1\), and let \(f^{(0)},\ldots,f^{(s-1)}\in K[X]\) be monic separable polynomials of degree \(m\).
  For \(\bar b_0,\ldots,\bar b_{s-1}\in K^m\),~let
  \[
    B_{f^{(i)},\bar b_i}
    =K(\bar t)[\bar x_i]\big/
    \bigl(t_j-(\mathbf c_{\overline{f^{(i)}}}(\bar x_i))_j-b_{i,j}:j<m\bigr)\quad(i<s),
  \]
  where each \(\bar x_i\) is an \(m\)-tuple of indeterminates over \(K(\bar t)\).
  Then each \(B_{f^{(i)},\bar b_i}\) is a finite field extension of \(K(\bar t)\).
  If, moreover, \(\Delta(\bar b_i-\bar b_j)\ne0\) for all \(i<j<s\), then
  \[
    \Bigl(\bigotimes_{i<s}B_{f^{(i)},\bar b_i}\Bigr)\otimes_K K^\alg
  \]
  is a field, where the first tensor product is over \(K(\bar t)\); in particular, \(\bigotimes_{i<s}B_{f^{(i)},\bar b_i}\) is a field which is regular over \(K\).
\end{lemma}

\begin{proof}
  Let \(C=K^\alg(\bar t)\).
  Since \(K^\alg/K\) is algebraic, \(K(\bar t)\otimes_K K^\alg=C\).
  Hence \(E_i=B_{f^{(i)},\bar b_i}\otimes_K K^\alg\) is the \(C\)-algebra defined by the same equations as \(B_{f^{(i)},\bar b_i}\), and
  \[
    \Bigl(\bigotimes_{i<s}B_{f^{(i)},\bar b_i}\Bigr)\otimes_K K^\alg\cong\bigotimes_{i<s}E_i,
  \]
  where the tensor product on the right is over \(C\).

  First fix \(i<s\), and write \(f=f^{(i)}\), \(\bar b=\bar b_i\) and \(\bar x=\bar x_i\).
  Let \(\alpha_0,\ldots,\alpha_{m-1}\in K^\alg\) be the distinct roots of \(f\).
  For \(k<m\), evaluation at \(\alpha_k\) defines a \(K[\bar x]\)-algebra homomorphism
  \[
    \operatorname{ev}_{\alpha_k}\colon\mathcal A_f[\bar x]\longrightarrow K^\alg[\bar x],
    \quad \alpha\longmapsto\alpha_k.
  \]
  Set \(x=S_{\bar x}(\alpha)\in\mathcal A_f[\bar x]\) and
  \[
    y_k=\operatorname{ev}_{\alpha_k}(x)=S_{\bar x}(\alpha_k)=\sum_{j<m}x_j\alpha_k^j\quad(k<m).
  \]
  Since the Vandermonde matrix \(V=(\alpha_k^j)_{k,j<m}\) is invertible, \(K^\alg[\bar x]=K^\alg[y_0,\ldots,y_{m-1}]\).
  For \(z\in\mathcal A_f[\bar x]\), we have \(\operatorname{ev}_{\alpha_k}(xz)=y_k\operatorname{ev}_{\alpha_k}(z)\), so \(VM_x=\operatorname{diag}(y_0,\ldots,y_{m-1})V\).
  Hence
  \[
    \det(XI_m-M_x)=\prod_{k<m}(X-y_k).
  \]
  Put \(\bar y=(y_0,\ldots,y_{m-1})\) and write
  \[
    \prod_{k<m}(X-y_k)+S_{\bar b}(X)=X^m+\sum_{j<m}a_j(\bar y)X^j,
    \quad \bar a=(a_j(\bar y))_{j<m}.
  \]
  Each \(y_k\) is integral over \(K^\alg[\bar a]\), being a root of the monic polynomial \(P_{\bar a-\bar b}\).
  Thus \(K^\alg[\bar y]\) is finite over \(K^\alg[\bar a]\).
  Hence \(K^\alg(\bar a)\) has transcendence degree \(m\) over \(K^\alg\), giving an embedding
  \[
    K^\alg[\bar t]\longhookrightarrow K^\alg[\bar y],\quad t_j\longmapsto a_j(\bar y).
  \]
  The equations defining \(E_i\) are \(t_j=a_j(\bar y)\) for \(j<m\), so
  \[
    E_i\cong K^\alg(\bar t)\otimes_{K^\alg[\bar t]}K^\alg[\bar y]\cong K^\alg(\bar y).
  \]
  Indeed, localizing \(K^\alg[\bar y]\) at the nonzero elements of \(K^\alg[\bar a]\) gives a finite-dimensional integral domain over \(K^\alg(\bar a)\), hence a field.
  Thus \(E_i\) is the splitting field of \(P_{\bar t-\bar b}=\prod_{k<m}(X-y_k)\) over \(C\).
  Since the \(y_k\) are algebraically independent over \(K^\alg\), every permutation of them induces a \(K^\alg\)-automorphism of \(E_i\) fixing the coefficients \(t_j-b_j\), hence fixing \(C\) pointwise.
  Conversely, every \(C\)-automorphism of \(E_i\) permutes the roots, so \(\Gal(E_i/C)\cong S_m\).
  Since \(B_{f^{(i)},\bar b_i}\otimes_{K(\bar t)}C\cong E_i\) and \([E_i:C]=m!\), we have \(\dim_{K(\bar t)}B_{f^{(i)},\bar b_i}=m!\).
  Moreover, \(B_{f^{(i)},\bar b_i}\) embeds into the field \(E_i\), so it is a finite-dimensional integral domain over \(K(\bar t)\), hence a field.

  Assume now that \(\Delta(\bar b_i-\bar b_j)\ne0\) whenever \(i<j<s\).
  We prove by induction on \(s\) that \(\bigotimes_{i<s}E_i\) is a field.
  The case \(s=1\) was proved above.
  For \(s\geq2\), it suffices by the induction hypothesis to show that \(E_0\) and the compositum of \(E_1,\ldots,E_{s-1}\) are linearly disjoint over \(C\).
  To this end, we embed the \(E_i\) in a common overfield of \(C\) so that every \(C\)-automorphism of \(E_0\) extends to an automorphism of the overfield fixing \(E_1,\ldots,E_{s-1}\) pointwise.
  Write \(E_0=K^\alg(y_0,\ldots,y_{m-1})\) with \(P_{\bar t-\bar b_0}(X)=\prod_{k<m}(X-y_k)\) as above, and let \(\Omega\) be the fraction field of \(K^\alg[[y_0,\ldots,y_{m-1}]]\), so that \(C\subseteq E_0\subseteq\Omega\).
  For \(0<i<s\),
  \[
    P_{\bar t-\bar b_i}(X)
    =\prod_{k<m}(X-y_k)+S_{\bar b_0-\bar b_i}(X),
  \]
  and the reduction of this polynomial modulo \((y_0,\ldots,y_{m-1})\) is \(P_{\bar b_0-\bar b_i}\).
  Since \(\Delta(\bar b_0-\bar b_i)\ne0\), the roots of \(P_{\bar b_0-\bar b_i}\) in \(K^\alg\) are simple, so by Hensel's lemma \cite[Theorem~7.3]{Eisenbud1995} each of them lifts uniquely to a root of \(P_{\bar t-\bar b_i}\) in \(K^\alg[[y_0,\ldots,y_{m-1}]]\).
  Hence \(P_{\bar t-\bar b_i}\) splits in \(\Omega\), and since \(E_i\) is a splitting field of \(P_{\bar t-\bar b_i}\) over \(C\), there is a \(C\)-embedding of \(E_i\) into \(\Omega\).
  Let \(E'\) be the compositum of \(E_1,\ldots,E_{s-1}\) in \(\Omega\).

  For \(\rho\in S_m\), let \(\widetilde\rho\) be the \(K^\alg\)-automorphism of \(\Omega\) induced by the substitution \(y_k\mapsto y_{\rho(k)}\) on \(K^\alg[[y_0,\ldots,y_{m-1}]]\).
  The automorphism \(\widetilde\rho\) fixes \(C\) pointwise and preserves the constant term of every power series.
  For \(0<i<s\), let \(r\) be a root of \(P_{\bar t-\bar b_i}\) in \(K^\alg[[y_0,\ldots,y_{m-1}]]\).
  Then
  \[
    P_{\bar t-\bar b_i}(\widetilde\rho(r))=0,
    \quad \widetilde\rho(r)\equiv r\pmod{(y_0,\ldots,y_{m-1})}.
  \]
  Uniqueness in Hensel's lemma gives \(\widetilde\rho(r)=r\), so \(\widetilde\rho\) fixes \(E'\) pointwise.
  Thus every element of \(\Gal(E_0/C)\cong S_m\) lifts to an automorphism of \(E_0E'\) fixing \(E'\) pointwise.
  Since \(E_0/C\) is Galois, \cref{fact:galois-disjointness} gives linear disjointness of \(E_0\) and \(E'\) over \(C\).
  By the induction hypothesis, \(\bigotimes_{0<i<s}E_i\) is a field, so it is isomorphic to \(E'\).
  Therefore \(\bigotimes_{i<s}E_i\cong E_0\otimes_C E'\cong E_0E'\) is a field.

  Finally, put \(B=\bigotimes_{i<s}B_{f^{(i)},\bar b_i}\).
  The algebra \(B\) is finite-dimensional over \(K(\bar t)\) and embeds into the field \(B\otimes_K K^\alg\cong\bigotimes_{i<s}E_i\).
  Thus \(B\) is an integral domain and hence a field.
  Moreover, \(B\) is regular over \(K\) because \(B\otimes_K K^\alg\) is an integral domain.
\end{proof}

\subsection{Universal formulas and separable closedness}\label{subsec:extending-automorphisms}

In the language of \(\ZZ\)-fields, let
\begin{equation}\label{eq:Phi}
  \Phi_m(\bar f,\bar b)
  :=\exists\bar x\left(
  \begin{aligned}
     & \Delta(\mathbf c_{\bar f}(\bar x))\ne0             \\[-2pt]
     & {}\land\ \sigma(\mathbf c_{\bar f}(\bar x)+\bar b)
    =\mathbf c_{\bar f}(\bar x)+\bar b
  \end{aligned}\right).
\end{equation}
Suppose that \(K\models\operatorname{Sep}_m(\bar f)\), and put \(f=P_{\bar f}\).
By \eqref{eq:primitive-test}, \((K,\sigma)\models\Phi_m(\bar f,\bar b)\) if and only if some primitive element \(x\) of \(\mathcal A_f/K\) has minimal polynomial \(h_x\) with \(h_x+S_{\bar b}\in K^\sigma[X]\).
Here \(K^\sigma\) denotes the fixed field of \(\sigma\).
Let
\begin{equation}\label{eq:Sigma}
  \Sigma_m(\bar f,\bar b):=
  \{\operatorname{Sep}_m(\bar f),\ \neg\Phi_m(\bar f,\bar b)\}
  \cup\{\Delta(\bar b-\sigma^j(\bar b))\ne0:j\geq1\}.
\end{equation}
Since \(\operatorname{Sep}_m\) in \eqref{eq:separable-code} is universal and \(\Phi_m\) is existential, \(\Sigma_m\) is a set of parameter-free universal formulas in the \(2m\) variables \(\bar f,\bar b\).
In the proof of \cref{thm:separable-closure}, we use periodic tuples \(\bar b\) to satisfy any finite subset of the discriminant conditions, although no periodic tuple satisfies them all.

\Needspace{7\baselineskip}
\begin{lemma}\label{lem:Sigma-omitted}
  No p.e.c.~\(\ZZ\)-field realizes \(\Sigma_m\).
\end{lemma}

\begin{proof}
  Suppose that \((\bar f,\bar b)\) realizes \(\Sigma_m\) in a p.e.c.~\(\ZZ\)-field \((K,\sigma)\), and let \(f=P_{\bar f}\).
  Let \(\bar t\) be an \(m\)-tuple algebraically independent over \(K\), extend \(\sigma\) to \(K(\bar t)\) by \(\sigma(\bar t)=\bar t\), and let
  \[
    B_j=B_{\sigma^j(f),\sigma^j(\bar b)}\quad(j\in\ZZ).
  \]
  Each \(\sigma^j(f)\) is monic of degree \(m\), and it is separable since \(\Delta(\sigma^j(\bar f))=\sigma^j(\Delta(\bar f))\ne0\).
  Let \(U\subseteq\ZZ\) be finite and nonempty, and write \(U=\{j_0,\ldots,j_{s-1}\}\) with \(j_0<\cdots<j_{s-1}\).
  For \(k<\ell<s\), we have \(j_\ell-j_k\geq1\), so the discriminant conditions in \(\Sigma_m\) give
  \[
    \Delta(\sigma^{j_k}\bar b-\sigma^{j_\ell}\bar b)
    =\sigma^{j_k}\bigl(\Delta(\bar b-\sigma^{j_\ell-j_k}\bar b)\bigr)\ne0,
  \]
  since \(\Delta\) has integer coefficients.
  Apply \cref{lem:independent-symmetric-covers} to the ordered family \(B_{j_0},\ldots,B_{j_{s-1}}\).
  It follows that \(\bigl(\bigotimes_{j\in U}B_j\bigr)\otimes_K K^\alg\) is a field, where the first tensor product is over \(K(\bar t)\).
  For \(U=\varnothing\) we get \(K(\bar t)\otimes_K K^\alg=K^\alg(\bar t)\).

  Since the coordinates of \(\mathbf c_{\bar f}(\bar x)\) are polynomials in \(\bar f,\bar x\) with integer coefficients, the shift \(\bar x_j\mapsto\bar x_{j+1}\), together with \(\sigma\) on \(K(\bar t)\), defines a ring isomorphism \(\tau_j\colon B_j\to B_{j+1}\).
  The inverse \(\tau_j^{-1}\) sends \(\bar x_{j+1}\) to \(\bar x_j\) and acts on \(K(\bar t)\) by \(\sigma^{-1}\).
  Thus \((B_j)_{j\in\ZZ}\) is a \(\ZZ\)-equivariant family of \(K(\bar t)\)-algebras over \(\ZZ\), where \(\ZZ\) acts on itself by translation.
  By \cref{lem:equivariant-tensor-fields}, the fraction field \(E\) of \(\bigotimes_{j\in\ZZ}B_j\) is a regular \(\ZZ\)-field extension of \(K\).
  The image \(\bar x\) of \(\bar x_0\) in \(E\) satisfies
  \[
    \mathbf c_{\bar f}(\bar x)+\bar b=\bar t,
    \quad \sigma(\bar t)=\bar t,
    \quad \Delta(\mathbf c_{\bar f}(\bar x))=\Delta(\bar t-\bar b)\ne0,
  \]
  where the last inequality holds because \(\bar t-\bar b\) is algebraically independent over \(K\) and \(\Delta\ne0\).
  Hence \(E\models\Phi_m(\bar f,\bar b)\).
  Since \(K\) is p.e.c.\ and \(E/K\) is regular, \(K\models\Phi_m(\bar f,\bar b)\), which contradicts \(\neg\Phi_m(\bar f,\bar b)\in\Sigma_m\).
\end{proof}

\begin{theorem}\label{thm:separable-closure}
  Let \(K\) be a \(\ast\)-saturated p.e.c.~\(G\)-field.
  If \(G\) contains an element of infinite order, then \(K\) is separably closed.
\end{theorem}

\begin{proof}
  By \cref{cor:subgroup-descent}, it suffices to consider a \(\ast\)-saturated p.e.c.~\(\ZZ\)-field \((K,\sigma)\).
  Suppose that \(K\) has a proper finite separable extension \(L\), and let \(m=[L:K]\geq2\).
  Choose a primitive element \(\alpha\) of \(L/K\) with minimal polynomial \(f=P_{\bar f}\).
  Then \(K\models\operatorname{Sep}_m(\bar f)\), and we identify \(L\) with \(\mathcal A_f\).
  We show that \(\Sigma_m\) is finitely satisfiable in \(K\).

  Let \(\Sigma_0\subseteq\Sigma_m\) be finite.
  Choose \(d\geq1\) such that \(j\leq d\) for every formula \(\Delta(\bar b-\sigma^j(\bar b))\ne0\) in \(\Sigma_0\), and let \(n>d\).
  There is \(\bar b\in K^m\) such that
  \begin{equation}\label{eq:one-period}
    \sigma^n(\bar b)=\bar b,
    \quad \Delta(\bar b-\sigma^j\bar b)\ne0
    \quad(1\leq j\leq d).
  \end{equation}
  Indeed, let \(\bar Z_0,\ldots,\bar Z_{n-1}\) be \(m\)-tuples which together are algebraically independent over \(K\), and put \(E=K(\bar Z_0,\ldots,\bar Z_{n-1})\).
  Extending \(\sigma\) by \(\sigma(\bar Z_k)=\bar Z_{k+1}\) for \(k<n-1\) and \(\sigma(\bar Z_{n-1})=\bar Z_0\) makes \(E\) a regular \(\ZZ\)-field extension of \(K\).
  For \(1\leq j\leq d\), the tuple \(\bar Z_0-\sigma^j(\bar Z_0)=\bar Z_0-\bar Z_j\) is algebraically independent over \(K\), so \(\Delta(\bar Z_0-\bar Z_j)\ne0\).
  Thus \(\bar Z_0\) satisfies \eqref{eq:one-period}, and since \(K\) is p.e.c., some \(\bar b\in K^m\) satisfies \eqref{eq:one-period}.

  We claim that \(K\models\neg\Phi_m(\bar f,\bar b)\).
  Otherwise, let \(\bar x\in K^m\) witness \(\Phi_m(\bar f,\bar b)\), and let \(x=S_{\bar x}(\alpha)\in L\).
  By \eqref{eq:primitive-test}, \(K(x)=L\), so the minimal polynomial of \(x\) is \(h_x=P_{\mathbf c_{\bar f}(\bar x)}\), and the second conjunct of \(\Phi_m\) gives
  \[
    h_x+S_{\bar b}\in K^\sigma[X].
  \]
  \Needspace{6\baselineskip}
  Since \(\sigma^n(\bar b)=\bar b\), it follows that \(\sigma^n(h_x)=h_x\).
  Hence
  \[
    S_{\bar c}(x)\longmapsto S_{\sigma^n(\bar c)}(x)\quad(\bar c\in K^m)
  \]
  is an automorphism of \(L=K[x]\) extending \(\sigma^n\); its inverse is defined in the same way using \(\sigma^{-n}\).
  By \cref{cor:subgroup-descent}, \((K,\sigma^n)\) is a \(\ast\)-saturated p.e.c.~\(\ZZ\)-field, so this contradicts \cref{prop:no-finite-separable-action}.

  Therefore \((\bar f,\bar b)\) realizes \(\Sigma_0\), and \(\Sigma_m\) is finitely satisfiable in \(K\).
  By \(\ast\)-saturation, there is a realization \((\bar f',\bar b')\) of the type \(\Sigma_m\) in \(K\) (possibly with \(\bar f'\ne\bar f\)), contrary to \cref{lem:Sigma-omitted}.
  Hence \(K\) has no proper finite separable extension, that is, \(K\) is separably closed.
\end{proof}

\section{Additive reducts and coherence}\label{sec:additive-reducts-coherence}
Let \(K\) be a \(\ast\)-saturated p.e.c.~\(G\)-field of characteristic \(\chi\), and let \(k_\chi\) be its prime field.
We show that the additive group \(K^+\) is a \(\ast\)-saturated e.c.~module over \(k_\chi[G]\) (\cref{prop:additive-reduct-star-ec}).
Using \cref{lem:ec-elementary-component} and the theorem of Eklof and Sabbagh, we deduce that \(k_\chi[G]\) is coherent (\cref{prop:star-pec-coherence}).

\subsection{Module extensions and additive reducts}\label{subsec:additive-reducts}
All fields in this section have characteristic \(\chi\).
Modules are unital left modules.
For a ring \(R\) with identity \(1\ne0\), let \(T_R\) be the theory of \(R\)-modules in the language
\[
  \LL_R=\{0,+,-\}\cup\{\rho_r:r\in R\},
\]
where \(\rho_r\) is multiplication by \(r\).
If \(T_R\) has a model companion, we denote it by \(T_R^*\).

Let \(K\) be a \(G\)-field.
The group \(K^+\) is a \(k_\chi[G]\)-module via
\[
  \Bigl(\sum_g a_g g\Bigr)x=\sum_g a_g\sigma_g(x)
  \quad\Bigl(\sum_g a_g g\in k_\chi[G],\ x\in K^+\Bigr).
\]
We call the \(k_\chi[G]\)-module \(K^+\) the \emph{additive reduct} of \(K\).
Every embedding of \(G\)-fields \(K\to L\) is also an embedding of \(k_\chi[G]\)-modules \(K^+\to L^+\).

Each \(\LL_{k_\chi[G]}\)-term \(t(x_0,\ldots,x_{n-1})\) is interpreted in \(K^+\) as a map of the form \(\bar x\mapsto\sum_{i<n}\sum_g a_{i,g}\sigma_g(x_i)\), with finitely many nonzero \(a_{i,g}\in k_\chi\).
If \(\chi>0\), each \(a_{i,g}\) is an integer multiple of \(1\).
If \(\chi=0\), we clear denominators in each atomic formula.
Hence every \(\LL_{k_\chi[G]}\)-formula \(\varphi(\bar x)\) has a translation \(\varphi'(\bar x)\), an \(\LL_G\)-formula without parameters and with the same quantifiers, such that for every \(G\)-field \(K\) and every tuple \(\bar a\) in \(K\),
\[
  K\models\varphi'(\bar a)\quad\Longleftrightarrow\quad K^+\models\varphi(\bar a).
\]
We write \(\varphi\) for \(\varphi'\) as well.
For formulas with parameters, the translation \(\varphi\mapsto\varphi'\) introduces no new parameters.

\begin{lemma}\label{lem:additive-module-realization}
  Let \(K\) be a \(G\)-field, and let \(M\) be a \(k_\chi[G]\)-module containing \(K^+\) as a submodule.
  Then there are a purely transcendental \(G\)-field extension \(L/K\) and an injective \(k_\chi[G]\)-linear map \(M\to L^+\) extending the inclusion \(K^+\subseteq L^+\).
\end{lemma}

\begin{proof}
  Choose \(b_i\in M\) for \(i\in I\) whose images form a \(k_\chi\)-basis of \(M/K^+\).
  Let \(L=K(t_i:i\in I)\), where the \(t_i\) are algebraically independent over \(K\).
  Each element of \(M\) has a unique expression \(a+\sum_i c_i b_i\) with \(a\in K^+\) and finitely many nonzero coefficients \(c_i\in k_\chi\).
  We obtain an injective \(k_\chi\)-linear map \(\iota\colon M\to L^+\) by setting
  \[
    \iota\Bigl(a+\sum_i c_i b_i\Bigr)=a+\sum_i c_i t_i.
  \]
  For \(g\in G\), define an endomorphism \(\sigma_g\) of \(K[t_i:i\in I]\) by
  \[
    \sigma_g|_K=\sigma_g^K,\quad \sigma_g(t_i)=\iota(gb_i).
  \]
  The \(k_\chi\)-linear maps \(b\mapsto\sigma_g(\iota(b))\) and \(b\mapsto\iota(gb)\) agree on \(K^+\) and on each \(b_i\), so \(\sigma_g(\iota(b))=\iota(gb)\) for every \(b\in M\).
  Hence \(\sigma_g\sigma_h(t_i)=\iota(ghb_i)=\sigma_{gh}(t_i)\).
  The identity \(\sigma_g\sigma_h=\sigma_{gh}\) also holds on \(K\), and \(\sigma_1=\id\).
  Thus each \(\sigma_g\) has inverse \(\sigma_{g^{-1}}\), so the action extends to \(L\) and \(\iota\) is \(k_\chi[G]\)-linear.
\end{proof}

\begin{proposition}\label{prop:additive-reduct-star-ec}
  Let \(K\) be a \(G\)-field.
  If \(K\) is p.e.c., then \(K^+\) is an e.c.~\(k_\chi[G]\)-module.
  If \(K\) is \(\ast\)-saturated, then \(K^+\) is \(\ast\)-saturated as a \(k_\chi[G]\)-module.
\end{proposition}

\begin{proof}
  Suppose first that \(K\) is p.e.c.\ and that a finite system of module equations and inequations over \(K^+\) has a solution \(\bar a\) in a module extension \(M\) of \(K^+\).
  By \cref{lem:additive-module-realization}, we may identify \(M\) over \(K^+\) with a submodule of \(L^+\) for some purely transcendental \(G\)-field extension \(L/K\).
  Then \(\bar a\) solves the translated system in \(L\).
  Since \(L/K\) is regular and \(K\) is p.e.c., the translated system has a solution \(\bar b\) in \(K\).
  Thus \(\bar b\) satisfies the module equations and inequations in \(K^+\).
  Every quantifier-free module formula is equivalent to a finite disjunction of conjunctions of equations and inequations, so \(K^+\) is e.c.

  Now suppose that \(K\) is \(\ast\)-saturated.
  Let \(\Sigma(\bar x)\) be a set of parameter-free universal module formulas in finitely many variables, finitely satisfiable in \(K^+\).
  The translations of the formulas in \(\Sigma\) are parameter-free and universal, and every finite subset is realized in \(K\).
  By \(\ast\)-saturation, some tuple in \(K\) realizes all the translations and hence realizes \(\Sigma\) in \(K^+\).
\end{proof}

\subsection{Model companions and coherence}\label{subsec:simmons-coherence}
The theory \(T_R\) has JEP, since any two \(R\)-modules embed into their direct sum.
Thus, by \cref{lem:ec-elementary-component}, the existence of a \(\ast\)-saturated e.c.~\(R\)-module implies that \(T_R\) has a model companion.

Recall that a ring is \emph{left coherent} if every finitely generated left ideal is finitely presented.
We define \emph{right coherence} analogously.

\begin{fact}[Eklof--Sabbagh {\cite[Theorems~4.1 and~4.8]{EklofSabbagh1971}}]\label{fact:module-companion-coherence}
  Let \(R\) be a ring with identity \(1\ne0\).
  Then \(T_R\) has a model companion if and only if \(R\) is left coherent.
\end{fact}

The \(k_\chi\)-linear map \(k_\chi[G]\to k_\chi[G]^{\mathrm{op}}\) sending \(g\) to \(g^{-1}\) is a ring isomorphism, so \(k_\chi[G]\) is left coherent if and only if it is right coherent.
We call \(k_\chi[G]\) \emph{coherent} if \(k_\chi[G]\) is left coherent or, equivalently, right coherent.

\Needspace{7\baselineskip}
\begin{theorem}\label{prop:star-pec-coherence}
  If there is a \(\ast\)-saturated p.e.c.~\(G\)-field of characteristic \(\chi\), then \(k_\chi[G]\) is coherent.
\end{theorem}

\begin{proof}
  Let \(K\) be a \(\ast\)-saturated p.e.c.~\(G\)-field, and put \(R=k_\chi[G]\).
  By \cref{prop:additive-reduct-star-ec}, \(K^+\) is a \(\ast\)-saturated e.c.~\(R\)-module.
  Since \(T_R\) has JEP, \cref{lem:ec-elementary-component} shows that \(\operatorname{Th}_{\LL_R}(K^+)\) is a model companion of \(T_R\).
  Hence \(R\) is left coherent by \cref{fact:module-companion-coherence}, and therefore coherent.
\end{proof}

If \(G\TCF_\chi\) exists, it has a \(\ast\)-saturated model, which is e.c.\ and hence p.e.c.
Hence \cref{prop:star-pec-coherence,fact:module-companion-coherence} give the following necessary condition for the existence of \(G\TCF_\chi\).

\begin{corollary}\label{cor:field-companion-module-companion}
  If \(G\TCF_\chi\) exists, then \(T_{k_\chi[G]}^*\) exists.
\end{corollary}

\section{The local dichotomy}\label{sec:local-dichotomy}
By the torsion dichotomy (\cref{thm:torsion-dichotomy}), if a \(\ast\)-saturated p.e.c.~\(G\)-field exists, then \(G\) is torsion-free or locally finite.
We prove the local dichotomy (\cref{thm:local-dichotomy}) by showing that in the torsion-free case \(G\) is locally free.
We then prove the converse in \cref{subsec:star-pec-existence}, completing the proof of \cref{thm:intro-star-pec}.

\Needspace{7\baselineskip}
\subsection{Flatness, coherence, and positive characteristic}\label{subsec:positive-characteristic}
We use the following two standard results.

\begin{fact}[{Lam \cite[Theorem~(4.30)]{Lam1999}}]\label{fact:fp-flat-projective}
  Let \(R\) be a ring.
  Every finitely presented flat left \(R\)-module is projective.
\end{fact}

Lam states the theorem for right modules, so we apply it to the opposite ring \(R^{\mathrm{op}}\).

For a field \(k\), let \(\operatorname{cd}_k(G)\) be the projective dimension of the trivial left \(k[G]\)-module \(k\).

\begin{fact}[Swan, as recalled by Dunwoody {\cite[p.~193]{Dunwoody1979}}]\label{fact:dunwoody}
  Let \(k\) be a field and let \(G\) be a torsion-free group.
  If \(\operatorname{cd}_k(G)\leq1\), then \(G\) is free.
\end{fact}

\begin{lemma}\label{lem:coherent-flat-free}
  Let \(k\) be a field and let \(G\) be a finitely generated torsion-free group.
  If \(k[G]\) is left coherent and \(I_{G,k}\) is flat, then \(G\) is free.
\end{lemma}

\begin{proof}
  If a finite set \(S\) generates \(G\), the elements \(s-1\) with \(s\in S\) generate \(I_{G,k}\) as a left ideal.
  By coherence, \(I_{G,k}\) is finitely presented, hence projective by \cref{fact:fp-flat-projective}.
  The exact sequence \(0\to I_{G,k}\to k[G]\to k\to0\) gives \(\operatorname{cd}_k(G)\leq1\), so \(G\) is free by \cref{fact:dunwoody}.
\end{proof}

\begin{corollary}\label{cor:positive-characteristic-local-freeness}
  Let \(G\) be torsion-free.
  If there is a \(\ast\)-saturated p.e.c.~\(G\)-field of positive characteristic, then \(G\) is locally free.
\end{corollary}

\begin{proof}
  Let \(K\) be a \(\ast\)-saturated p.e.c.~\(G\)-field of characteristic \(p>0\), and let \(H\leq G\) be finitely generated.
  If \(H=\{1\}\), then \(H\) is free.
  Otherwise, \(H\) contains an element of infinite order.
  By \cref{cor:subgroup-descent}, \(K\) is a \(\ast\)-saturated p.e.c.~\(H\)-field.
  By \cref{thm:separable-closure}, \(K\) is separably closed, so it has no cyclic Galois extension of degree \(p\).
  Hence \(I_{H,p}\) is flat by \cref{cor:field-tests-flatness}, and \(\FF_p[H]\) is coherent by \cref{prop:star-pec-coherence}.
  By \cref{lem:coherent-flat-free}, \(H\) is free.
  Thus \(G\) is locally free.
\end{proof}

\subsection{Rational flatness when \texorpdfstring{\(G\)}{G} fixes all \texorpdfstring{\(p\)}{p}-power roots of unity}\label{subsec:rational-flatness}
Let \(G\) be nontrivial and torsion-free, and suppose that \(K\) is a \(\ast\)-saturated p.e.c.~\(G\)-field of characteristic zero.
Then \(\QQ[G]\) is coherent by \cref{prop:star-pec-coherence}, whereas \cref{thm:separable-closure,cor:field-tests-flatness} give flatness of \(I_{G,p}\) over \(\FF_p[G]\) for every prime \(p\).
To apply \cref{lem:coherent-flat-free} over \(\QQ\), we prove that \(I_{G,0}\) is flat if \(G\) fixes all \(p\)-power roots of unity for some prime \(p\).

For any group \(G\), put \(R=\QQ[G]\) and \(S=\ZZ[G]\).
For \(a=\sum_g n_g g\in S\) and \(x\ne0\) in a \(G\)-field, write
\[
  a(x)=\prod_g\sigma_g(x)^{n_g}.
\]
Thus \((a+b)(x)=a(x)b(x)\) and \((ga)(x)=\sigma_g(a(x))\).
For an abelian group \(V\) and a field \(F\), we write \(F[V]\) for the group algebra with basis \((t_v)_{v\in V}\) and multiplication \(t_vt_w=t_{v+w}\).

We will need to solve finitely many equations \(a_i(x)=u_{a_i}\) when the map \(j\mapsto u_j\) commutes with the \(G\)-action only up to \(p\)-power roots of unity.
We can do so after raising the right-hand sides to a common power of \(p\).

\Needspace{9\baselineskip}
\begin{lemma}\label{lem:power-solvability}
  Let \(K\) be a \(\ast\)-saturated e.c.~\(G\)-field, let \(K\preceq_G K_1\), and let \(J\) be a left ideal of \(R\).
  Let \(j\mapsto u_j\) be a homomorphism from the additive group of \(J\) to \(K_1^\times\).
  Suppose that, for some prime \(p\), the element \(\sigma_g(u_j)/u_{gj}\) has \(p\)-power order for all \(g\in G\) and \(j\in J\).
  Then for any \(a_0,\ldots,a_{m-1}\in J\cap S\), there are \(n\geq0\) and \(x\in K_1^\times\) such that
  \[
    a_i(x)=u_{a_i}^{p^n}\quad(i<m).
  \]
\end{lemma}

\begin{proof}
  First let \(M\equiv_{\LL_G} K\) and let \(f\colon J\to M^\times\) be \(S\)-linear.
  We show that the equations \(a_i(x)=f(a_i)\) have a common solution in \(M^\times\).
  In the group algebra of the additive group of \(R\), impose the relations \(t_j=f(j)\) for \(j\in J\).
  Put
  \[
    B=M[R]/(t_j-f(j):j\in J).
  \]
  To see that \(B\) is an integral domain, choose a \(\QQ\)-linear complement \(V\) of \(J\) in \(R\).
  The map \(t_{j+v}\mapsto f(j)t_v\) identifies \(B\) with \(M[V]\), with inverse sending \(t_v\) to its class in \(B\).
  Every finitely generated subgroup \(U\) of \(V\) is torsion-free abelian and hence free abelian.
  Thus \(M[U]\) is a Laurent polynomial ring over \(M\).
  As the directed union of the rings \(M[U]\) over all finitely generated subgroups \(U\leq V\), \(M[V]\) is an integral domain.

  The action \(\sigma_g(t_r)=t_{gr}\) on \(M[R]\), extending the action on \(M\), descends to \(B\) since \(\sigma_g(f(j))=f(gj)\).
  Write \(\bar t_r\) for the image of \(t_r\) in \(B\).
  For each \(i<m\), write \(a_i=\sum_g n_{i,g}g\).
  Since \(\sigma_g(\bar t_{1_R})=\bar t_g\), we obtain in \(\Frac(B)\)
  \[
    a_i(\bar t_{1_R})=\prod_g\bar t_g^{n_{i,g}}=\bar t_{a_i}=f(a_i).
  \]
  By \cref{lem:ec-elementary-component}, \(M\) is e.c., so the equations have a solution in \(M^\times\).

  Now introduce new constants \(y_j\) for \(j\in J\).
  Let \(\Sigma\) consist of the conditions
  \[
    y_j\ne0,\quad y_{j+j'}=y_jy_{j'},\quad \sigma_g(y_j)=y_{gj}
    \quad(j,j'\in J,\ g\in G).
  \]
  The conditions in \(\Sigma\) say exactly that \(j\mapsto y_j\) is \(S\)-linear.
  By the first part of the proof and compactness, some finite \(\Sigma_0\subseteq\Sigma\) satisfies
  \[
    \operatorname{Th}_{\LL_G}(K)\cup\Sigma_0
    \models \exists x\,\Bigl(x\ne0\land\bigwedge_{i<m}a_i(x)=y_{a_i}\Bigr),
  \]
  where we clear negative exponents in the equations.
  Choose \(n\) so that \((\sigma_g(u_j)/u_{gj})^{p^n}=1\) for every equation \(\sigma_g(y_j)=y_{gj}\) in \(\Sigma_0\).
  Interpreting \(y_j\) as \(u_j^{p^n}\) in \(K_1\) satisfies \(\Sigma_0\), as required.
\end{proof}

\begin{proposition}\label{prop:rational-flatness}
  Let \(G\) be any group and let \(K\) be an algebraically closed \(\ast\)-saturated e.c.~\(G\)-field of characteristic zero.
  Suppose that, for some prime \(p\), the group \(G\) fixes pointwise
  \[
    \mu_{p^\infty}(K)=\bigcup_{n\geq1}\{a\in K^\times:a^{p^n}=1\}.
  \]
  Then \(I_{G,0}\) is flat over \(\QQ[G]\).
\end{proposition}

\begin{proof}
  Regard \(I=I_{G,0}\) as a right \(R\)-module, as we may by \cref{subsec:flatness-cohomology}.
  If \(I\) is not flat, then by \cite[(4.12)]{Lam1999} there is a finitely generated left ideal \(J\) of \(R\) for which multiplication \(I\otimes_R J\to I\) is not injective.
  Since the elements \(g-1\) span \(I\) over \(\QQ\), we may choose
  \[
    0\ne z=\sum_{i<m}(g_i-1)\otimes a_i\in I\otimes_R J,\quad
    \sum_{i<m}(g_i-1)a_i=0.
  \]
  Multiplying \(z\) by a common denominator, we may assume \(a_i\in J\cap S\) for all \(i<m\).

  Put \(D=\mu_{p^\infty}(K)\).
  Since \(K\) is algebraically closed of characteristic zero, \(D\) is isomorphic to the Pr\"ufer group \(C_{p^\infty}=\varinjlim_n C_{p^n}\) and is divisible.
  The nonzero vector \(z\) in the \(\QQ\)-vector space \(I\otimes_R J\) has infinite order, so we may define a homomorphism \(\lambda_0\colon\ZZ z\to D\) by sending \(z\) to a primitive \(p\)-th root of unity.
  By divisibility of \(D\), \(\lambda_0\) extends to a homomorphism of abelian groups
  \[
    \lambda\colon I\otimes_R J\longrightarrow D,\quad \lambda(z)\ne1.
  \]
  Extend the action of \(G\) on \(K\) to \(K[J]\) by setting
  \[
    \sigma_g(t_j)=\lambda((g-1)\otimes j)t_{gj}.
  \]
  Each \(\sigma_g\) respects \(t_jt_{j'}=t_{j+j'}\) because \(\lambda\) is a homomorphism.
  Since \(G\) fixes \(D\) pointwise, \(\sigma_g\sigma_h=\sigma_{gh}\) follows from
  \[
    (gh-1)\otimes j=(g-1)\otimes hj+(h-1)\otimes j.
  \]
  Also \(\sigma_1=\id\), so the maps are automorphisms.

  As \(J\) is torsion-free, \(K[J]\) is an integral domain.
  Since \(K\) is algebraically closed, \(\Frac(K[J])/K\) is regular.
  By \cref{prop:pec-diagram}, we can embed \(\Frac(K[J])\) over \(K\) as a \(G\)-field into some \(K_1\succeq_G K\).
  The relation \(\sum_{i<m}(g_i-1)a_i=0\) gives
  \begin{equation}\label{eq:tensor-character}
    \prod_{i<m}\frac{\sigma_{g_i}(t_{a_i})}{t_{a_i}}
    =\lambda(z)\prod_{i<m}t_{(g_i-1)a_i}=\lambda(z)\ne1.
  \end{equation}

  But \(j\mapsto t_j\) is a homomorphism and \(\sigma_g(t_j)/t_{gj}\in D\) for all \(g\in G\) and \(j\in J\).
  By \cref{lem:power-solvability}, there are \(n\geq0\) and \(x\in K_1^\times\) with \(a_i(x)=t_{a_i}^{p^n}\) for all \(i<m\).
  Since \(\lambda(z)\) has order \(p\), the equality \(\lambda(z)^{p^n}=1\) gives no contradiction when \(n>0\).
  To compute the product in \eqref{eq:tensor-character} itself, we take a \(p^n\)-th root \(y\) of \(x\) in the algebraically closed field \(K_1\).
  Then
  \[
    \left(\frac{t_{a_i}}{a_i(y)}\right)^{p^n}
    =\frac{t_{a_i}^{p^n}}{a_i(x)}=1.
  \]
  All \(p^n\)-th roots of unity in \(K_1\) already lie in \(K\), so \(G\) fixes each ratio \(t_{a_i}/a_i(y)\).
  Consequently,
  \[
    \prod_{i<m}\frac{\sigma_{g_i}(t_{a_i})}{t_{a_i}}
    =\prod_{i<m}\frac{\sigma_{g_i}(a_i(y))}{a_i(y)}
    =\left(\sum_{i<m}(g_i-1)a_i\right)(y)=1,
  \]
  contradicting \eqref{eq:tensor-character}.
\end{proof}

\subsection{Local freeness in characteristic zero}\label{subsec:characteristic-zero}
Let \(G\) be nontrivial and torsion-free, and let \(K\) be a \(\ast\)-saturated p.e.c.~\(G\)-field of characteristic zero.
By \cref{thm:separable-closure}, \(K\) is algebraically closed.
Fix a finitely generated subgroup \(H\leq G\).
We will apply \cref{prop:rational-flatness} with \(p=2\) to finitely generated subgroups of the kernel of the action of \(H\) on the \(2\)-power roots of unity.
Write
\[
  \eta\colon H\longrightarrow\Aut\bigl(\mu_{2^\infty}(K)\bigr)\cong\ZZ_2^\times,
  \quad N=\ker\eta,\quad H_0=\eta^{-1}(1+4\ZZ_2),
\]
where \(\ZZ_2\) is the ring of \(2\)-adic integers.

By \cref{cor:subgroup-descent}, \(K\) is a \(\ast\)-saturated p.e.c.~\(J\)-field for every \(J\leq H\).
Since \(K\) is algebraically closed, it is \(J\)-closed and hence e.c.~as a \(J\)-field by \cref{fact:g-closed-characterization}.
For each finitely generated \(J\leq N\), the ideal \(I_{J,0}\) is flat by \cref{prop:rational-flatness}, and \(\QQ[J]\) is coherent by \cref{prop:star-pec-coherence}.
Thus \(J\) is free by \cref{lem:coherent-flat-free}, so \(N\) is locally free.

To pass from \(N\) to \(H\), we use the intermediate subgroup \(H_0\).
Reduction modulo \(4\) gives \([H:H_0]\leq2\).
Hence \(H_0\) is finitely generated.
The group \(1+4\ZZ_2\) is torsion-free, since \(v_2(u^m-1)=v_2(u-1)+v_2(m)\) for \(1\ne u\in1+4\ZZ_2\) and \(m\geq1\).
It follows that \(H_0/N\cong\eta(H_0)\) is a finitely generated torsion-free abelian group, hence isomorphic to \(\ZZ^r\) for some \(r\geq0\).

We work over \(\FF_3\) because \([H:H_0]\) is invertible in this field.
We use the exact sequence \(1\to N\to H_0\to\ZZ^r\to1\) to embed \(\FF_3[H_0]\) in a division ring (\cref{lem:locally-free-abelian-division}).
We can then deduce projectivity of \(I_{H_0,3}\) from flatness by \cref{fact:flat-projective-division}.

\begin{lemma}\label{lem:locally-free-abelian-division}
  Suppose that
  \[
    1\longrightarrow N\longrightarrow H_0\xlongrightarrow{\pi}\ZZ^r\longrightarrow1
  \]
  is an exact sequence of groups, where \(N\) is locally free and \(r\) is a nonnegative integer.
  Then for every field \(k\), the group algebra \(k[H_0]\) embeds in a division ring.
\end{lemma}

\begin{proof}
  A group is \emph{locally indicable} if each of its nontrivial finitely generated subgroups maps onto \(\ZZ\).
  Both \(N\) and \(H_0\) are locally indicable.
  Indeed, let \(J\leq H_0\) be nontrivial and finitely generated.
  If \(\pi(J)=0\), then \(J\leq N\) is free, so it maps onto \(\ZZ\).
  Otherwise \(\pi(J)\) is free abelian of positive rank and hence maps onto \(\ZZ\).

  It suffices to show that \(H_0\) is a Lewin group in the sense of Jaikin-Zapirain \cite[Section~1]{JaikinZapirain2021}, since the group algebra of a Lewin group over any field embeds in a division ring.
  Let \(J\leq N\) be finitely generated.
  Since \(J\) is free, \(J\times\ZZ\) is free-by-cyclic and hence Lewin by \cite[Theorem~1.1]{JaikinZapirain2021}.
  Thus \(J\) is Lewin by \cite[Theorem~3.7(2)]{JaikinZapirain2021}.
  It follows that \(N\) is Lewin by part~(1) of the same theorem.
  Since \(H_0/N\cong\ZZ^r\) is amenable and locally indicable, part~(3) gives the assertion for \(H_0\).
\end{proof}

\begin{fact}[{J{\o}ndrup \cite[Corollary~4.7]{Jondrup1970}}]\label{fact:flat-projective-division}
  Let \(R\) be a unital subring of a division ring \(\mathcal D\).
  Then every finitely generated flat left \(R\)-module is projective.
\end{fact}

J{\o}ndrup proves the assertion for subrings of right Noetherian rings, and every division ring is right Noetherian.

\Needspace{5\baselineskip}
\begin{proposition}\label{prop:nonlocallyfinite-necessity}
  Let \(G\) be torsion-free and let \(\chi\) be zero or a prime.
  If a \(\ast\)-saturated p.e.c.~\(G\)-field of characteristic \(\chi\) exists, then \(G\) is locally free.
\end{proposition}

\begin{proof}
  The trivial group is free, and \cref{cor:positive-characteristic-local-freeness} covers positive characteristic.
  Assume now that \(G\ne\{1\}\) and let \(K\) be a \(\ast\)-saturated p.e.c.~\(G\)-field of characteristic zero.
  Since \(G\) contains an element of infinite order, \(K\) is separably closed by \cref{thm:separable-closure} and hence algebraically closed.
  For each finitely generated subgroup \(H\leq G\) we constructed \(N\trianglelefteq H_0\leq H\) with \(N\) locally free, \(H_0/N\) free abelian of finite rank and \([H:H_0]\leq2\).

  By \cref{cor:subgroup-descent}, \(K\) is p.e.c.~as an \(H_0\)-field.
  Since \(K\) is algebraically closed, it has no cyclic Galois extension of degree \(3\).
  Hence \(I_{H_0,3}\) is flat by \cref{cor:field-tests-flatness} with \(p=3\) and \(\chi=0\).
  Since \(H_0\) is finitely generated, \(I_{H_0,3}\) is finitely generated as a left ideal.
  Moreover, \(\FF_3[H_0]\) embeds in a division ring by \cref{lem:locally-free-abelian-division}.
  Thus \(I_{H_0,3}\) is projective by \cref{fact:flat-projective-division}.
  The augmentation sequence gives \(\operatorname{cd}_{\FF_3}(H_0)\leq1\).

  Inducing the augmentation sequence from \(H_0\) to \(H\) gives a projective resolution
  \[
    0\longrightarrow \FF_3[H]\otimes_{\FF_3[H_0]}I_{H_0,3}
    \longrightarrow \FF_3[H]\longrightarrow \FF_3[H/H_0]\longrightarrow 0.
  \]
  Here we identify \(\FF_3[H]\otimes_{\FF_3[H_0]}\FF_3\) with the permutation module \(\FF_3[H/H_0]\).
  Induction preserves projectives and is exact since \(\FF_3[H]\) is free as a right \(\FF_3[H_0]\)-module.
  The index \([H:H_0]\) is invertible in \(\FF_3\), so the augmentation \(\FF_3[H/H_0]\to\FF_3\) has the \(H\)-equivariant section
  \[
    1\longmapsto [H:H_0]^{-1}\sum_{c\in H/H_0}c.
  \]
  By the resolution induced from the augmentation sequence for \(H_0\), both \(\FF_3[H/H_0]\) and its direct summand \(\FF_3\) have projective dimension at most one over \(\FF_3[H]\).
  Thus \(\operatorname{cd}_{\FF_3}(H)\leq1\), and \(H\) is free by \cref{fact:dunwoody}.
  Since \(H\) was arbitrary, \(G\) is locally free.
\end{proof}

\begin{theorem}[Local dichotomy]\label{thm:local-dichotomy}
  If a group \(G\) admits a \(\ast\)-saturated p.e.c.~\(G\)-field, then \(G\) is locally free or locally finite.
\end{theorem}

\begin{proof}
  By \cref{thm:torsion-dichotomy}, \(G\) is torsion-free or locally finite.
  In the torsion-free case, \(G\) is locally free by \cref{prop:nonlocallyfinite-necessity}.
\end{proof}

\Needspace{10\baselineskip}
\subsection{Existence of \texorpdfstring{\(\ast\)}{*}-saturated p.e.c.~\texorpdfstring{\(G\)}{G}-fields}\label{subsec:star-pec-existence}
Suppose that \(G\) is locally free or locally finite.
We show that every elementary extension of an e.c.~\(G\)-field is p.e.c.
Taking a \(\ast\)-saturated elementary extension will then give the converse of \cref{thm:local-dichotomy}.

It suffices to check pseudo-existential closedness on finitely generated subgroups.
Indeed, suppose that a \(G\)-field \(K\) is p.e.c.~as an \(H\)-field for every finitely generated \(H\leq G\).
Let \(\varphi\) be an existential \(\LL_G\)-sentence over \(K\) which holds in a regular \(G\)-field extension \(L/K\).
Let \(H\) be generated by the finitely many \(g\) for which \(\sigma_g\) occurs in \(\varphi\).
Then \(\varphi\) is an \(\LL_H\)-sentence over \(K\) and \(L/K\) is a regular \(H\)-field extension, so \(K\models\varphi\).
The same argument with arbitrary extensions shows that \(K\) is e.c.~as a \(G\)-field if it is e.c.~as an \(H\)-field for every finitely generated \(H\leq G\).

\begin{lemma}\label{lem:locally-free-algebraic-closure}
  Let \(G\) be locally free.
  Then the action of \(G\) on a \(G\)-field \(K\) extends to an action on an algebraic closure of \(K\).
  If \(K\) is e.c.~as a \(G\)-field, then \(K\) is algebraically closed and is e.c.~as an \(H\)-field for every subgroup \(H\leq G\).
\end{lemma}

\begin{proof}
  Put
  \[
    \Sigma:=G\TF\cup\mathrm{ACF}\cup\Diag_{\qf}(K).
  \]
  For a finite subset \(\Sigma_0\subseteq\Sigma\), put \(H=\langle g\in G:\sigma_g\text{ occurs in }\Sigma_0\rangle\).
  By the choice of axioms in \cref{subsec:notation}, \(\Sigma_0\cap(G\TF)\subseteq H\TF\).

  Since \(G\) is locally free, \(H\) is free of finite rank.
  For each \(s\) in a free basis \(X\) of \(H\), extend \(\sigma_s\) to an automorphism \(\tau_s\) of \(K^\alg\).
  The automorphisms \(\tau_s\) for \(s\in X\) determine an \(H\)-action on \(K^\alg\) extending the action on \(K\).
  The inclusion \(K\hookrightarrow K^\alg\) therefore preserves every formula in \(\Sigma_0\cap\Diag_{\qf}(K)\).
  Interpreting the remaining operators \(\sigma_g\) for \(g\notin H\) arbitrarily, we obtain a model of \(\Sigma_0\).

  By compactness, there is an algebraically closed \(G\)-field \(E\) extending \(K\).
  The elements of \(E\) algebraic over \(K\) form an algebraic closure \(L\) of \(K\), and every \(\sigma_g\) fixes \(L\) setwise.
  Thus the action of \(G\) on \(E\) restricts to an action on \(L\) extending the action on \(K\).

  Now suppose that \(K\) is e.c.~as a \(G\)-field.
  Every nonconstant polynomial over \(K\) has a root in \(L\), hence in \(K\).
  Thus \(K\) is algebraically closed, so it is \(H\)-closed for every \(H\leq G\).
  By \cref{cor:subgroup-descent}, \(K\) is p.e.c.~as an \(H\)-field, hence e.c.~by \cref{fact:g-closed-characterization}.
\end{proof}

\begin{fact}[{\cite[Theorem~16]{Sjogren2005}}]\label{fact:free-group-companion-uniform}
  Let \(F_n\) be a free group of rank \(n<\omega\).
  Then \(F_n\TCF\) exists.
\end{fact}

\begin{proposition}\label{prop:locally-finite-pec}
  Let \(G\) be locally finite.
  A \(G\)-field \(K\) is p.e.c.~if and only if \(G\) acts faithfully on \(K\) and \(K^H\) is PAC for every finite subgroup \(H\leq G\).
  In particular, the class of p.e.c.~\(G\)-fields is elementary.
\end{proposition}

\begin{proof}
  If \(K\) is p.e.c., then \(G\) acts faithfully on \(K\) and \(K^H\) is PAC for every finite \(H\leq G\), by \cref{cor:pac-fixed-fields}.

  Conversely, suppose that \(G\) acts faithfully on \(K\) and that \(K^H\) is PAC for every finite \(H\leq G\).
  For each finite subgroup \(H\leq G\), \cref{cor:finite-normal-pec} applied to \(H\) with \(N=H\) shows that \(K\) is p.e.c.~as an \(H\)-field.
  Since every finitely generated subgroup of \(G\) is finite, \(K\) is p.e.c.~as a \(G\)-field.

  Finally, faithfulness is expressed by the sentences \(\exists x\,\sigma_g(x)\ne x\) for \(g\in G\setminus\{1\}\).
  For a finite subgroup \(H\leq G\), the fixed field \(K^H\) is defined by \(\bigwedge_{h\in H}\sigma_h(x)=x\), and relativizing the axioms for PAC fields \cite[Proposition~11.3.2]{FriedJarden2008} to this formula expresses that \(K^H\) is PAC.
\end{proof}

\Needspace{8\baselineskip}
\begin{theorem}\label{thm:star-pec-classification}
  Let \(G\) be a group and let \(\chi\) be zero or a prime.
  There is a \(\ast\)-saturated p.e.c.~\(G\)-field of characteristic \(\chi\) if and only if \(G\) is locally free or locally finite.
\end{theorem}

\begin{proof}
  The forward implication is \cref{thm:local-dichotomy}.
  For the converse, give the prime field of characteristic \(\chi\) the trivial \(G\)-action and embed it into an e.c.~\(G\)-field \(K\) by \cref{fact:ec-extension}.
  Let \(K^*\) be any elementary extension of \(K\) in \(\LL_G\).

  Suppose first that \(G\) is locally free and let \(H\leq G\) be finitely generated.
  By \cref{lem:locally-free-algebraic-closure}, \(K\) is e.c.~as an \(H\)-field.
  Since \(H\) is free of finite rank, \(H\TCF\) exists by \cref{fact:free-group-companion-uniform}.
  By \cref{fact:model-companion-criterion}, \(K\models H\TCF\).
  As \(K\preceq_H K^*\), we also have \(K^*\models H\TCF\).
  Thus \(K^*\) is e.c.~as an \(H\)-field for every finitely generated subgroup \(H\leq G\), hence e.c.~as a \(G\)-field.

  If \(G\) is locally finite, the class of p.e.c.~\(G\)-fields is elementary by \cref{prop:locally-finite-pec}.
  Since \(K\) is p.e.c., so is \(K^*\).

  Thus if \(G\) is locally free or locally finite, \(K^*\) is p.e.c.~of characteristic \(\chi\), and we may choose \(K^*\) to be \(\ast\)-saturated.
\end{proof}

\section{Absolute Galois groups of e.c.~\texorpdfstring{\(G\)}{G}-fields}\label{sec:absolute-galois-groups}
Let \(K\) be an e.c.~\(G\)-field.
When \(G\) is locally finite, we show that a finite group is a continuous quotient of \(\Gal(K)\) if and only if it is a continuous quotient of \(\mathcal K_H\) for some finite \(H\leq G\) (\cref{prop:finite-galois-quotients}).
To compute the ranks in \cref{thm:intro-bounded-pec} under the assumption \(\mathsf B(G)\), it suffices to consider the elementary abelian quotients \((C_p)^m\) for \(m\geq1\).

\subsection{Lifts of the action and pronilpotence}\label{subsec:frattini-pronilpotence}
For arbitrary \(G\), we prove that \(\Gal(K)\) is pronilpotent whenever \(K\) is separably \(G\)-closed.
A profinite group \(\Gamma\) is \emph{pronilpotent} if every finite continuous quotient of \(\Gamma\) is nilpotent.
For each prime \(p\), the Sylow pro-\(p\) subgroups of \(\Gamma\) exist, are conjugate, and map onto Sylow pro-\(p\) subgroups under continuous epimorphisms \cite[Section~22.9]{FriedJarden2008}.
Fix a Sylow pro-\(p\) subgroup \(P_p\) for each \(p\).
Since \(P_p\) is closed, it is normal in \(\Gamma\) if and only if its image is normal in every finite continuous quotient of \(\Gamma\).
A finite group is nilpotent if and only if all its Sylow subgroups are normal.
Thus \(\Gamma\) is pronilpotent if and only if every \(P_p\) is normal.
If \(\Gamma\) is pronilpotent, the Sylow decompositions of the finite quotients are compatible with the quotient maps, and taking inverse limits gives \(\Gamma\cong\prod_p P_p\).

\begin{definition}\label{def:field-frattini-rank}
  Let \(K\) be a field and let \(p\) be a prime.
  The \emph{Frattini \(p\)-rank} of \(K\) is
  \[
    r_p(K):=\dim_{\FF_p}\Hom_{\mathrm{cts}}(\Gal(K),\FF_p).
  \]
\end{definition}

For a cardinal \(\kappa\), let \(\widehat F_\kappa(p)\) denote the free pro-\(p\) group on a basis of cardinality \(\kappa\) converging to \(1\).
In particular, \(\widehat F_0(p)\) is trivial.

\begin{proposition}\label{prop:galois-free-decomposition}
  If \(K\) is PAC and \(\Gal(K)\) is pronilpotent, then
  \begin{equation}
    \label{eq:galois-free-decomposition}
    \Gal(K)\cong\prod_p\widehat F_{r_p(K)}(p).
  \end{equation}
\end{proposition}

\begin{proof}
  Since \(K\) is PAC, \(\Gal(K)\) is projective \cite[Theorem~11.6.2]{FriedJarden2008}.
  Since \(\Gal(K)\) is pronilpotent, it is the direct product of its Sylow pro-\(p\) subgroups \(\Gamma_p\).
  Each \(\Gamma_p\) is a retract of \(\Gal(K)\), hence projective, and therefore free pro-\(p\) \cite[Proposition~22.7.6]{FriedJarden2008}.
  Every continuous homomorphism \(\Gal(K)\to\FF_p\) is trivial on \(\Gamma_q\) for \(q\ne p\), hence, by continuity, on \(\prod_{q\ne p}\Gamma_q\); conversely, every continuous homomorphism \(\Gamma_p\to\FF_p\) extends to \(\Gal(K)\) via the projection onto \(\Gamma_p\).
  Thus restriction gives an isomorphism
  \[
    \Hom_{\mathrm{cts}}(\Gal(K),\FF_p)
    \cong\Hom_{\mathrm{cts}}(\Gamma_p,\FF_p).
  \]
  If \(\Gamma_p\) is free pro-\(p\) on a basis \(X\) converging to \(1\), then restriction to \(X\) identifies \(\Hom_{\mathrm{cts}}(\Gamma_p,\FF_p)\) with the space of finitely supported functions \(X\to\FF_p\), whose dimension is \(|X|\).
  Hence \(|X|=r_p(K)\), and \(\Gamma_p\cong\widehat F_{r_p(K)}(p)\).
\end{proof}

Recall from \cref{subsec:group-extensions} that the action-lift group of a \(G\)-field \(K\) fits into the exact sequence
\begin{equation}\label{eq:absolute-lift-frattini}
  1\longrightarrow\Gal(K)\longrightarrow\G_G(K)
  \xlongrightarrow{\pi_K}G\longrightarrow1.
\end{equation}
For each \(g\in G\) we can choose a lift \(x_g=(g,\tau_g)\) with \(\tau_g|_K=\sigma_g^K\).
We do not require \(x_gx_h=x_{gh}\).

\begin{lemma}\label{lem:lift-density}
  A \(G\)-field \(K\) is separably \(G\)-closed if and only if, for every choice of lifts \(x_g\), the subgroup
  \[
    \langle x_g:g\in G\rangle\cap\Gal(K)
  \]
  is dense in \(\Gal(K)\).
\end{lemma}

\begin{proof}
  Suppose that \(K\) is separably \(G\)-closed.
  Put \(S=\langle x_g:g\in G\rangle\) and \(U=S\cap\Gal(K)\).
  Since \(U=\ker(\pi_K|_S)\) is normal in \(S\), the group \(S\) preserves \(L=(K^\sep)^U\) setwise.
  As \(U\) fixes \(L\) pointwise, \(S/U\cong G\) acts on \(L\) by \(\sigma_g^L=\tau_g|_L\).
  Thus \(L/K\) is a separable algebraic \(G\)-field extension, so \(L=K\).
  By the Galois correspondence, \(\overline U=\Gal(K)\).

  Conversely, let \(L/K\) be a separable algebraic \(G\)-field extension.
  We may take \(L\subseteq K^\sep\) and \(L^\sep=K^\sep\).
  Choose each \(\tau_g\) to extend \(\sigma_g^L\).
  Every element of \(S=\langle x_g:g\in G\rangle\) then acts on \(L\) through its image in \(G\), so \(S\cap\Gal(K)\subseteq\Gal(L)\).
  By density and closedness of \(\Gal(L)\) in \(\Gal(K)\), we have \(\Gal(L)=\Gal(K)\), whence \(L=K\).
\end{proof}

A continuous epimorphism has the \emph{Frattini property} if no proper closed subgroup of its domain maps onto its codomain.
The density condition in \cref{lem:lift-density} is equivalent to the Frattini property of \(\pi_K\).
In any subgroup mapping onto \(G\), choose a lift \(x_g\) of each \(g\in G\).
Then \(S=\langle x_g:g\in G\rangle\) meets every coset of the open kernel \(\Gal(K)\).
By translation, \(S\) is dense in \(\G_G(K)\) if and only if \(S\cap\Gal(K)\) is dense in \(\Gal(K)\).
For an e.c.~\(G\)-field \(K\), Hoffmann \cite[Corollary~3.46]{Hoffmann2019} proves the Frattini property for a different map, namely the restriction \(\Gal(K^G)\to\Gal(K\cap(K^G)^\sep/K^G)\).

\begin{proposition}\label{prop:ec-galois-free-decomposition}
  If \(K\) is separably \(G\)-closed, then \(\Gal(K)\) is pronilpotent.
  In particular, for every e.c.~\(G\)-field \(K\),
  \[
    \Gal(K)\cong\prod_p\widehat F_{r_p(K)}(p).
  \]
\end{proposition}

\begin{proof}
  Suppose \(K\) is separably \(G\)-closed and let \(P\) be a Sylow pro-\(p\) subgroup of \(\Gal(K)\).
  For each \(g\in G\), choose a lift \(y_g\in\pi_K^{-1}(g)\).
  Since \(\Gal(K)\) is normal in \(\G_G(K)\), the subgroup \(y_gPy_g^{-1}\) is also a Sylow pro-\(p\) subgroup of \(\Gal(K)\).
  By conjugacy, there is \(a_g\in\Gal(K)\) with \(y_gPy_g^{-1}=a_gPa_g^{-1}\).
  The lift \(x_g=a_g^{-1}y_g\) therefore normalizes \(P\), so
  \[
    \langle x_g:g\in G\rangle\cap\Gal(K)\ \leq\ N_{\Gal(K)}(P).
  \]
  By \cref{lem:lift-density}, \(N_{\Gal(K)}(P)\) contains a dense subgroup of \(\Gal(K)\).
  Since \(P\) is closed, its normalizer is closed as well.
  Thus \(N_{\Gal(K)}(P)=\Gal(K)\), proving pronilpotence.

  Every e.c.~\(G\)-field is separably \(G\)-closed and PAC by \cref{fact:g-closed-characterization,cor:pac-fixed-fields}.
  The decomposition follows from \cref{prop:galois-free-decomposition}.
\end{proof}

\subsection{Frattini kernels of finite subgroups}\label{subsec:frattini-lower-bounds}
For a p.e.c.~\(G\)-field \(K\), each finite subgroup \(H\leq G\) gives the lower bound \(r_p(H)\leq r_p(K)\).
In \cref{subsec:galois-axioms} we will need the stronger assertion that for every separable algebraic \(G\)-field extension \(L/K\), the restrictions to \(\Gal(L)\) of continuous characters \(\Gal(K)\to\FF_p\) span a space of dimension at least \(r_p(H)\).

For each finite group \(H\), fix a universal Frattini cover
\begin{equation}\label{eq:finite-universal-cover}
  1\longrightarrow\mathcal K_H\longrightarrow\widetilde H
  \xlongrightarrow{\pi_H}H\longrightarrow1,
\end{equation}
that is, \(\widetilde H\) is projective and \(\pi_H\) has the Frattini property; such a cover is unique up to isomorphism over \(H\) \cite[Proposition~22.6.1]{FriedJarden2008}.

\begin{definition}\label{def:finite-frattini-rank}
  Let \(H\) be a finite group and let \(p\) be a prime.
  The \emph{Frattini \(p\)-rank} of \(H\) is
  \[
    r_p(H):=\dim_{\FF_p}\Hom_{\mathrm{cts}}(\mathcal K_H,\FF_p).
  \]
\end{definition}

\Needspace{8\baselineskip}
\begin{fact}\label{fact:finite-frattini-ranks}
  Let \(H\) be a finite group and let \(p\) be a prime.
  \begin{enumerate}
    \item \(r_p(H)<\aleph_0\).
    \item\label{it:frattini-rank-monotonicity} If \(H'\leq H\), then \(r_p(H')\leq r_p(H)\).
  \end{enumerate}
\end{fact}

\begin{proof}
  (i) By the Frattini property, lifts to \(\widetilde H\) of a finite generating tuple of \(H\) generate \(\widetilde H\) topologically.
  Hence the open subgroup \(\mathcal K_H\) of \(\widetilde H\) is topologically finitely generated, and \(r_p(H)\) is finite.

  (ii) Beyarslan and Kowalski construct a continuous epimorphism \(\mathcal K_H\twoheadrightarrow\mathcal K_{H'}\) in the proof of \cite[Lemma~4.3]{BeyarslanKowalski2019}.
  Pulling back continuous characters to \(\FF_p\) gives \(r_p(H')\leq r_p(H)\).
\end{proof}

\begin{definition}\label{def:group-frattini-rank}
  Let \(G\) be a group and let \(p\) be a prime.
  The \emph{Frattini \(p\)-rank} of \(G\) is
  \[
    r_p(G):=\sup_{H\leq_{\fin}G}r_p(H)\in\{0,1,2,\ldots\}\cup\{\aleph_0\},
  \]
  where \(H\leq_{\fin}G\) ranges over the finite subgroups of \(G\).
\end{definition}

By \cref{fact:finite-frattini-ranks}~\ref{it:frattini-rank-monotonicity}, the definition of \(r_p(G)\) as a supremum over finite subgroups agrees with \cref{def:finite-frattini-rank} when \(G\) is finite.

\Needspace{8\baselineskip}
For the next lemma we adapt an argument of Sj\"ogren \cite[proof of Theorem~5]{Sjogren2005}.

\begin{lemma}\label{lem:finite-action-cover}
  Let \(K\) be a p.e.c.~\(G\)-field and let \(H\leq G\) be finite.
  Identify \(H\) with \(\Gal(K/K^H)\).
  There is a continuous epimorphism \(\lambda_H\colon\Gal(K^H)\twoheadrightarrow\widetilde H\) such that \(\pi_H\circ\lambda_H=\operatorname{res}_K\).
  The map \(\lambda_H\) admits a continuous section.
  For every separable algebraic \(G\)-field extension \(L/K\) in \(K^\sep\), including \(L=K\), we have
  \[
    \lambda_H(\Gal(L))=\mathcal K_H.
  \]
\end{lemma}

\begin{proof}
  By \cref{cor:pac-fixed-fields}, \(H\) acts faithfully on \(K\) and \(K^H\) is PAC.
  By \cref{fact:artin-fixed-field}~\ref{it:artin-finite}, \(K/K^H\) is Galois with group \(H\).
  Thus \(K^\sep\) is a separable closure of \(K^H\), and restriction to \(K\) gives a surjection \(\operatorname{res}_K\colon\Gal(K^H)\twoheadrightarrow H\).
  Equivalently, \((h,\tau)\mapsto\tau\) identifies \(\G_H(K)=\pi_K^{-1}(H)\) with \(\Gal(K^H)\), since the restriction of \(\tau\) to \(K\) determines \(h\).
  Since \(\Gal(K^H)\) is projective \cite[Theorem~11.6.2]{FriedJarden2008}, \(\operatorname{res}_K\) lifts through \(\pi_H\) to a continuous homomorphism \(\lambda_H\colon\Gal(K^H)\to\widetilde H\).
  The image of \(\lambda_H\) is compact and maps onto \(H\), so \(\lambda_H\) is surjective by the Frattini property of \(\pi_H\).
  Projectivity of \(\widetilde H\) gives a continuous section.

  Now let \(L/K\) be as in the statement.
  The action of \(H\) on \(L\) is faithful as well, so \(L/L^H\) is Galois with group \(H\).
  Since \(L/K\) is separable algebraic, \(K^\sep\) is also a separable closure of both \(L\) and \(L^H\).
  Since each \(h\in H\) acts on \(L\) by an extension of \(\sigma_h^K\), we have a commutative diagram with exact rows.
  \[
    \begin{tikzcd}[column sep=3.2em,row sep=2.3em]
      1 \arrow[r] & \Gal(L) \arrow[r] \arrow[d,hook]
      & \Gal(L^H) \arrow[r,"\operatorname{res}_L"] \arrow[d,hook]
      & H \arrow[r] \arrow[d,equal] & 1 \\
      1 \arrow[r] & \Gal(K) \arrow[r] \arrow[d,two heads,"\lambda_H|_{\Gal(K)}"']
      & \Gal(K^H) \arrow[r,"\operatorname{res}_K"] \arrow[d,two heads,"\lambda_H"]
      & H \arrow[r] \arrow[d,equal] & 1 \\
      1 \arrow[r] & \mathcal K_H \arrow[r]
      & \widetilde H \arrow[r,"\pi_H"']
      & H \arrow[r] & 1
    \end{tikzcd}
  \]
  The compact subgroup \(\lambda_H(\Gal(L^H))\) maps onto \(H\), hence equals \(\widetilde H\) by the Frattini property.
  Taking kernels over \(H\) gives
  \[
    \lambda_H(\Gal(L))=\lambda_H(\Gal(L^H))\cap\ker\pi_H=\mathcal K_H.\qedhere
  \]
\end{proof}

\begin{proposition}\label{prop:galois-rank-lower}
  Let \(K\) be a p.e.c.~\(G\)-field and let \(L/K\) be a separable algebraic \(G\)-field extension.
  For each prime \(p\), the image of the restriction map
  \[
    \Hom_{\mathrm{cts}}(\Gal(K),\FF_p)\longrightarrow
    \Hom_{\mathrm{cts}}(\Gal(L),\FF_p)
  \]
  has dimension at least \(r_p(G)\).
  In particular, \(r_p(G)\leq r_p(K)\).
\end{proposition}

\begin{proof}
  Choose a \(K\)-embedding \(L\hookrightarrow K^\sep\) and transport the \(G\)-action on \(L\) to the image of this embedding.
  We identify \(L\) with its image.
  For each finite \(H\leq G\), let \(\lambda_H\) be as in \cref{lem:finite-action-cover}.
  The composite
  \[
    \Hom_{\mathrm{cts}}(\mathcal K_H,\FF_p)
    \xlongrightarrow{(\lambda_H|_{\Gal(K)})^*}
    \Hom_{\mathrm{cts}}(\Gal(K),\FF_p)
    \xlongrightarrow{\mathrm{res}}
    \Hom_{\mathrm{cts}}(\Gal(L),\FF_p)
  \]
  sends \(\eta\) to \(\eta\circ(\lambda_H|_{\Gal(L)})\) and is injective since \(\lambda_H(\Gal(L))=\mathcal K_H\).
  Thus the image of restriction has dimension at least \(r_p(H)\) for every finite \(H\leq G\), hence at least \(r_p(G)\).
  Taking \(L=K\) gives the last assertion.
\end{proof}

\subsection{Finite quotients for locally finite groups}\label{subsec:finite-galois-quotients}
For a profinite group \(\Gamma\), let \(\operatorname{Im}(\Gamma)\) denote the set of isomorphism classes of its finite continuous quotients.
Suppose \(G\) is locally finite and \(K\) is an e.c.~\(G\)-field.
Given an irreducible polynomial \(f\in K[X]\), we use compactness to find a finite subgroup \(H\leq G\) such that \(f\) remains irreducible over every \(H\)-field extension of \(K\).

\begin{proposition}\label{prop:finite-galois-quotients}
  Let \(G\) be locally finite and let \(K\) be an e.c.~\(G\)-field.
  Then
  \[
    \operatorname{Im}(\Gal(K))
    =\bigcup_{H\leq_{\fin}G}\operatorname{Im}(\mathcal K_H).
  \]
\end{proposition}

\begin{proof}
  For every finite \(H\leq G\), \cref{lem:finite-action-cover} gives a continuous surjection \(\Gal(K)\twoheadrightarrow\mathcal K_H\).
  This proves the inclusion from right to left.

  Conversely, let \(Q\) be a finite continuous quotient of \(\Gal(K)\).
  Choose a finite Galois extension \(E/K\) with \(\Gal(E/K)\cong Q\).
  Write \(E=K(\alpha)\), let \(f=P_{\bar f}\) be the minimal polynomial of \(\alpha\) over \(K\), and put \(m=\deg f\).
  We claim that for some finite \(H\leq G\), the polynomial \(f\) remains irreducible in every \(H\)-field extension of \(K\).

  Indeed, \(\neg\operatorname{Irr}_m(\bar f)\) is existential by the definition preceding \eqref{eq:separable-code}.
  Since \(K\) is e.c., a proper factorization of \(f\) in a \(G\)-field extension would give one in \(K\).
  Hence the set
  \[
    G\TF\ \cup\ \Diag_{\qf}(K)\ \cup\ \{\neg\operatorname{Irr}_m(\bar f)\}
  \]
  is inconsistent.
  By compactness, choose a finite inconsistent subset \(\Sigma_0\).
  As in the proof of \cref{lem:locally-free-algebraic-closure}, put
  \(H=\langle g\in G:\sigma_g\text{ occurs in }\Sigma_0\rangle\).
  Since \(G\) is locally finite, \(H\) is finite.
  By \cref{subsec:notation}, \(\Sigma_0\cap(G\TF)\subseteq H\TF\).
  Every \(H\)-field extension of \(K\) satisfies \(\Sigma_0\cap\Diag_{\qf}(K)\).
  If \(f\) were reducible over an \(H\)-field extension of \(K\), we could interpret the symbols \(\sigma_g\) with \(g\notin H\) arbitrarily, since none occurs in \(\Sigma_0\).
  We would obtain a model of \(\Sigma_0\), a contradiction.

  By \cref{fact:ec-extension}, take an e.c.~\(H\)-field \(L\) extending the \(H\)-reduct of \(K\).
  Since \(f\) remains irreducible over \(L\), the tensor product \(E\otimes_K L\cong L[X]/(f)\) is a field.
  Thus \(E\) and \(L\) are linearly disjoint over \(K\).
  By \cref{fact:galois-disjointness}, restriction to \(E\) identifies \(\Gal(EL/L)\) with \(\Gal(E/K)\).
  Since \(EL/L\) is Galois, we obtain a continuous surjection
  \[
    \Gal(L)\longtwoheadrightarrow\Gal(EL/L)\xlongrightarrow{\sim}\Gal(E/K)\cong Q.
  \]
  Since \(H\) is finite and \(L\) is e.c.~as an \(H\)-field, Sj\"ogren's theorem gives \(\Gal(L)\cong\mathcal K_H\) (see \cite[Theorem~3.40(2)]{HoffmannKowalski2018}).
  Hence \(Q\) is a continuous quotient of \(\mathcal K_H\).
\end{proof}

\begin{corollary}\label{cor:local-galois-ranks}
  Let \(G\) be locally finite and let \(K\) be an e.c.~\(G\)-field.
  For each prime \(p\),
  \[
    \min\{r_p(K),\aleph_0\}=r_p(G).
  \]
  In particular, \(r_p(K)=r_p(G)\) whenever \(r_p(G)<\aleph_0\).
\end{corollary}

\begin{proof}
  For each positive integer \(m\), a profinite group \(\Gamma\) admits \((C_p)^m\) as a continuous quotient if and only if it has \(m\) linearly independent continuous \(\FF_p\)-valued characters.
  Indeed, for any \(m\) continuous characters \(\eta_i\colon\Gamma\to\FF_p\), the map \((\eta_1,\ldots,\eta_m)\colon\Gamma\to\FF_p^m\) is surjective precisely when no nonzero linear form vanishes on its image.
  By \cref{prop:finite-galois-quotients},
  \[
    m\leq r_p(K)\quad\Longleftrightarrow\quad
    m\leq r_p(H)\text{ for some }H\leq_{\fin}G.
  \]
  Taking suprema over the positive integers \(m\) on both sides, with \(\sup\varnothing=0\), we obtain
  \[
    \min\{r_p(K),\aleph_0\}=\sup_{H\leq_{\fin}G}r_p(H)=r_p(G).\qedhere
  \]
\end{proof}

\Needspace{8\baselineskip}
\subsection{Boundedness and \texorpdfstring{\(\mathsf B(G)\)}{B(G)}}\label{subsec:boundedness}

\begin{definition}\label{def:primewise-frattini-bound}
  Let \(G\) be a group.
  We say that \(\mathsf B(G)\) holds if
  \[
    r_p(G)<\aleph_0\quad\text{for every prime }p.
  \]
\end{definition}

The bound \(r_p(G)\) may depend on \(p\).
A field \(K\) is \emph{bounded} if for every \(n\geq1\) it has only finitely many separable extensions of degree \(n\) inside a fixed separable closure; equivalently, \(\Gal(K)\) is \emph{small}, that is, it has only finitely many open subgroups of each finite index.

\Needspace{5\baselineskip}
\begin{proposition}\label{prop:bounded-pec-frattini-bound}
  If a bounded p.e.c.~\(G\)-field exists, then \(\mathsf B(G)\) holds.
\end{proposition}

\begin{proof}
  Let \(K\) be a bounded p.e.c.~\(G\)-field and fix a prime \(p\).
  The nonzero continuous characters \(\Gal(K)\to\FF_p\), up to multiplication by \(\FF_p^\times\), correspond to the cyclic extensions of \(K\) of degree \(p\) in \(K^{\sep}\).
  Since \(K^\sep\) contains only finitely many cyclic extensions of \(K\) of degree \(p\), we have \(r_p(K)<\aleph_0\), and \(r_p(G)\leq r_p(K)\) by \cref{prop:galois-rank-lower}.
\end{proof}

\begin{corollary}\label{cor:local-galois-boundedness}
  Let \(G\) be locally finite and let \(K\) be an e.c.~\(G\)-field.
  The following are equivalent:
  \begin{enumerate}
    \item \(K\) is bounded;
    \item \(r_p(K)<\aleph_0\) for every prime \(p\);
    \item \(\mathsf B(G)\) holds.
  \end{enumerate}
  When \(\mathsf B(G)\) holds,
  \begin{equation}\label{eq:finite-local-galois-group}
    \Gal(K)\cong\prod_p\widehat F_{r_p(G)}(p).
  \end{equation}
  In particular, the isomorphism type of \(\Gal(K)\) depends only on \(G\), not on \(K\) or its characteristic.
\end{corollary}

\begin{proof}
  The proof of \cref{prop:bounded-pec-frattini-bound} shows (i)\(\Rightarrow\)(ii), and \cref{cor:local-galois-ranks} gives (ii)\(\Leftrightarrow\)(iii).
  Under (ii), \cref{cor:local-galois-ranks} yields \(r_p(K)=r_p(G)\) for every prime \(p\), so the decomposition in \cref{prop:ec-galois-free-decomposition} gives \eqref{eq:finite-local-galois-group}.

  To prove (i), fix \(n\geq1\) and let \(S_n\) be the symmetric group on \(n\) letters.
  Since \(p\nmid n!\) for \(p>n\), every continuous homomorphism \(\Gal(K)\to S_n\) is trivial on each Sylow pro-\(p\) subgroup for \(p>n\) and hence, by continuity, factors through \(\prod_{p\leq n}\widehat F_{r_p(G)}(p)\).
  The product is topologically finitely generated, so it admits only finitely many continuous homomorphisms to \(S_n\).
  Thus \(\Gal(K)\) has only finitely many continuous actions on \(\{1,\ldots,n\}\), each with at most \(n\) distinct point stabilizers.
  For each open subgroup \(U\) of index \(n\), label its left cosets by \(1,\ldots,n\).
  The action on the cosets is continuous since \(U\) is open, and the stabilizer of the coset \(U\) is \(U\) itself.
  Hence \(\Gal(K)\) has only finitely many open subgroups of index \(n\).
\end{proof}

\Cref{thm:intro-bounded-pec} follows from \cref{cor:local-galois-boundedness}.

For countable \(G\), Beyarslan and Kowalski \cite[Lemma~3.5]{BeyarslanKowalski2024} proved that \(\Gal(K)\) is topologically countably generated whenever \(K\) is \(G\)-closed.
For arbitrary \(G\) we use \cref{lem:lift-density} and adapt their compactness argument \cite[proof of Theorem~3.7]{BeyarslanKowalski2024}.
For a related bound on the ranks of elementary abelian quotients in fixed positive characteristic, compare \cite[Lemma~3.1]{Peng2026}.

\begin{lemma}\label{lem:elementary-closed-boundedness}
  Every elementary class of separably \(G\)-closed fields is uniformly bounded: for each \(n\geq1\) there is \(N_n<\omega\) such that every field in the class has at most \(N_n\) separable extensions of degree \(n\) inside a fixed separable closure.
\end{lemma}

\begin{proof}
  Fix \(n\geq1\) and put \(\kappa=\max\{|G|,\aleph_0\}\).
  Let \(K\) be a separably \(G\)-closed field.
  Choose a lift \(x_g\in\G_G(K)\) of each \(g\in G\).
  By \cref{lem:lift-density}, \(D=\langle x_g:g\in G\rangle\cap\Gal(K)\) is dense in \(\Gal(K)\).
  There are at most \(\kappa\) finite words in the \(x_g\) and their inverses, so \(|D|\leq\kappa\).
  Each continuous homomorphism \(\Gal(K)\to S_n\) is determined by its restriction to \(D\) and gives at most \(n\) point stabilizers.
  Counting coset actions as in \cref{cor:local-galois-boundedness}, we obtain at most \(n(n!)^\kappa\leq2^\kappa\) open subgroups of index \(n\), hence at most \(2^\kappa\) separable extensions of degree \(n\) in \(K^\sep\).

  Now let \(T\) be a theory axiomatizing the given class.
  By \eqref{eq:separable-code} and the primitive element theorem, the tuples satisfying \(\operatorname{Sep}_n\) represent all separable extensions of \(K\) of degree \(n\) up to \(K\)-isomorphism.
  For two tuples \(\bar f,\bar g\) satisfying \(\operatorname{Sep}_n\), we have
  \[
    \mathcal A_f\cong_K\mathcal A_g
    \quad\Longleftrightarrow\quad
    \exists\bar a\in K^n\ \bigl(f(S_{\bar a}(X))\equiv0\pmod{g(X)}\bigr).
  \]
  Indeed, the congruence says that \(f\) has a root in \(\mathcal A_g\), and both extensions have degree \(n\).
  Reduction modulo \(g\) gives a parameter-free formula \(\operatorname{Iso}_n(\bar f,\bar g)\) expressing the existence of a root of \(f\) in \(\mathcal A_g\).
  Each \(K\)-isomorphism class contains at most \(n\) subfields of \(K^{\sep}\), since each extension has exactly \(n\) embeddings into \(K^{\sep}\) over \(K\).

  Suppose there is no uniform finite bound for degree \(n\).
  For each \(m\geq1\), choose \(K_m\models T\) with more than \(mn\) separable extensions of degree \(n\) in \(K_m^{\sep}\).
  Among the separable extensions of \(K_m\) of degree \(n\) in \(K_m^{\sep}\), at most \(n\) belong to any one \(K_m\)-isomorphism class.
  We can therefore choose degree-\(n\) extensions \(E_{m,1},\ldots,E_{m,m}\) of \(K_m\) in \(K_m^\sep\) that are pairwise nonisomorphic over \(K_m\).
  Let \(\bar c_i\), for \(i<(2^\kappa)^+\), be new \(n\)-tuples of constants.
  Let \(\Sigma\) consist of \(\operatorname{Sep}_n(\bar c_i)\) for each \(i\) and \(\neg\operatorname{Iso}_n(\bar c_i,\bar c_j)\) for each pair \(i<j\).
  Every finite subset of \(\Sigma\) involving \(m\geq1\) tuples is realized in \(K_m\) by coefficient tuples representing \(E_{m,1},\ldots,E_{m,m}\).
  By compactness, some \(K\models T\) admits an expansion satisfying \(\Sigma\).
  The separable extensions of \(K\) of degree \(n\) represented by the tuples \(\bar c_i\) are pairwise nonisomorphic over \(K\), giving more than \(2^\kappa\) distinct subfields of \(K^{\sep}\) of degree \(n\) over \(K\), a contradiction.
\end{proof}

\begin{corollary}\label{cor:star-ec-boundedness}
  If \(K\) is a \(\ast\)-saturated e.c.~\(G\)-field, then the models of \(\operatorname{Th}_{\LL_G}(K)\) are uniformly bounded.
  In particular, \(K\) is bounded.
\end{corollary}

\begin{proof}
  By \cref{lem:ec-elementary-component} applied to \(G\TF\), every model of \(\operatorname{Th}_{\LL_G}(K)\) is an e.c.~\(G\)-field, hence separably \(G\)-closed by \cref{fact:g-closed-characterization}.
  Now apply \cref{lem:elementary-closed-boundedness} to the class of models of \(\operatorname{Th}_{\LL_G}(K)\).
\end{proof}

By \cref{cor:star-ec-boundedness,prop:bounded-pec-frattini-bound}, the existence of a \(\ast\)-saturated e.c.~\(G\)-field implies \(\mathsf B(G)\).

\section{A criterion for the existence of a model companion}\label{sec:main-classification}
The necessary conditions in \cref{thm:model-companion-classification} follow from \cref{thm:local-dichotomy,prop:bounded-pec-frattini-bound,cor:star-ec-boundedness}.
For sufficiency, \cref{fact:model-companion-criterion} reduces the problem to axiomatizing the e.c.~\(G\)-fields when \(G\) is locally free or when \(G\) is locally finite and satisfies \(\mathsf B(G)\).

\subsection{Model companions for locally free groups}\label{subsec:locally-free-companions}
If \(G\) is locally free, every finitely generated subgroup \(H\leq G\) is free of finite rank, so \(H\TCF\) exists by \cref{fact:free-group-companion-uniform}.

\begin{definition}\label{def:locally-free-axioms}
  Let \(G\) be locally free.
  Put
  \begin{equation}\label{eq:locally-free-axioms}
    \mathsf{AF}_G=G\TF\cup\bigcup_{H\leq_{\mathrm{fg}}G}H\TCF,
  \end{equation}
  where \(H\) ranges over the finitely generated subgroups of \(G\) and each \(\LL_H\)-sentence is regarded as an \(\LL_G\)-sentence.
  Let \(\mathsf{AF}_{G,\chi}\) be \(\mathsf{AF}_G\) together with the axioms for characteristic \(\chi\).
\end{definition}

\begin{theorem}\label{thm:locally-free-companion}
  Let \(G\) be locally free.
  The models of \(\mathsf{AF}_G\) are precisely the e.c.~\(G\)-fields, and those of \(\mathsf{AF}_{G,\chi}\) are precisely the e.c.~\(G\)-fields of characteristic \(\chi\).
  In particular, \(G\TCF\) and \(G\TCF_\chi\) exist.
\end{theorem}

\begin{proof}
  By \cref{fact:model-companion-criterion}, a \(G\)-field \(K\) satisfies \(\mathsf{AF}_G\) if and only if it is e.c.~as an \(H\)-field for every finitely generated \(H\leq G\).
  By \cref{lem:locally-free-algebraic-closure}, every e.c.~\(G\)-field satisfies \(\mathsf{AF}_G\).
  Conversely, every model of \(\mathsf{AF}_G\) is e.c.~as a \(G\)-field since each existential \(\LL_G\)-formula uses only finitely many operators (see \cref{subsec:star-pec-existence}).

  The assertion about \(\mathsf{AF}_{G,\chi}\) follows, and \(G\TCF\) and \(G\TCF_\chi\) exist by \cref{fact:model-companion-criterion,lem:companion-characteristic}.
\end{proof}

\Needspace{6\baselineskip}
\subsection{Galois axioms and existential closedness}\label{subsec:galois-axioms}
Throughout this subsection, \(G\) is locally finite and satisfies \(\mathsf B(G)\).
For each prime \(p\), put \(n_p=r_p(G)<\aleph_0\).
We adapt the Galois axioms of Beyarslan and Kowalski for torsion abelian groups \cite[Definition~1.3 and Theorem~5.3]{BeyarslanKowalski2023}.
\Cref{prop:finite-galois-quotients} determines the finite continuous quotients of \(\Gal(K)\) when \(K\) is e.c.
We will show that a perfect p.e.c.~\(G\)-field \(K\) is e.c.\ if and only if every finite continuous quotient of \(\Gal(K)\) is nilpotent and no such quotient is isomorphic to \((C_p)^{n_p+1}\) for any prime \(p\).

\Needspace{9\baselineskip}
\begin{proposition}\label{prop:local-axioms-elementary}
  Each of the following conditions on a \(G\)-field \(K\) can be expressed by a set of \(\LL_G\)-sentences.
  \begin{enumerate}
    \item\label{it:local-axioms-perfect-pec} \(K\) is perfect and p.e.c.
    \item\label{it:local-axioms-pronilpotent} \(\Gal(K)\) is pronilpotent.
    \item\label{it:local-axioms-rank-bound} \(r_p(K)\leq n_p\) for every prime \(p\).
  \end{enumerate}
\end{proposition}

\begin{proof}
  (i) By \cref{prop:locally-finite-pec}, the class of p.e.c.~\(G\)-fields is elementary.
  Perfectness is expressed by the sentences
  \[
    p\cdot1=0\ \longrightarrow\ \forall x\,\exists y\,(y^p=x)
    \quad(p\text{ prime}).
  \]

  (ii) For a finite group \(Q\), let \(\theta_Q\) be the sentence of \cref{fact:finite-galois-first-order} expressing that a field has a Galois extension with group \(Q\).
  The quotients of \(\Gal(K)\) by its open normal subgroups are the Galois groups of the finite Galois extensions of \(K\).
  Hence \(\Gal(K)\) is pronilpotent if and only if \(K\models\neg\theta_Q\) for every finite nonnilpotent group \(Q\).

  (iii) As in the proof of \cref{cor:local-galois-ranks}, \(r_p(K)\leq n_p\) if and only if \((C_p)^{n_p+1}\) is not a continuous quotient of \(\Gal(K)\).
  Thus we take the sentences \(\neg\theta_{(C_p)^{n_p+1}}\) for all primes \(p\).
\end{proof}

\begin{definition}\label{def:local-galois-axioms}
  Let \(\mathsf{AG}_G\) consist of \(G\TF\) and the axioms for (i)--(iii) in the proof of \cref{prop:local-axioms-elementary}.
  We obtain \(\mathsf{AG}_{G,\chi}\) by adding the axioms for characteristic~\(\chi\).
\end{definition}

\begin{lemma}\label{lem:local-frattini-sufficiency}
  Every model of \(\mathsf{AG}_G\) is separably \(G\)-closed.
\end{lemma}

\begin{proof}
  Let \(K\models\mathsf{AG}_G\) and let \(L/K\) be a separable algebraic \(G\)-field extension.
  We may take \(L\subseteq K^\sep\).
  For each prime \(p\), consider the restriction map
  \[
    \Hom_{\mathrm{cts}}(\Gal(K),\FF_p)\longrightarrow
    \Hom_{\mathrm{cts}}(\Gal(L),\FF_p).
  \]
  Since \(K\) is p.e.c., the image has dimension at least \(n_p\) by \cref{prop:galois-rank-lower}, whereas the domain has dimension at most \(n_p\) by \cref{prop:local-axioms-elementary}~\ref{it:local-axioms-rank-bound}.
  As \(n_p\) is finite, restriction is injective.

  Suppose \(L\ne K\).
  We shall construct a nonzero character in the kernel of restriction for some prime \(p\).
  Since \(\Gal(L)\) is a proper closed subgroup of \(\Gal(K)\), there is a continuous epimorphism \(\rho\colon\Gal(K)\twoheadrightarrow Q\) onto a finite group with \(\rho(\Gal(L))\ne Q\).
  Choose a maximal subgroup \(U\) of \(Q\) containing \(\rho(\Gal(L))\).
  The group \(Q\) is nilpotent by \cref{prop:local-axioms-elementary}~\ref{it:local-axioms-pronilpotent}, so \(U\) is normal in \(Q\) and \(p=[Q:U]\) is prime.
  The composite \(\Gal(K)\xrightarrow{\rho}Q\to Q/U\cong\FF_p\) is a nonzero character that vanishes on \(\Gal(L)\), contradicting the injectivity of restriction for this~\(p\).\looseness=-1
\end{proof}

\Needspace{5\baselineskip}
\begin{theorem}\label{thm:local-galois-companion}
  Let \(G\) be locally finite and satisfy \(\mathsf B(G)\).
  The models of \(\mathsf{AG}_G\) are precisely the e.c.~\(G\)-fields, and those of \(\mathsf{AG}_{G,\chi}\) are precisely the e.c.~\(G\)-fields of characteristic \(\chi\).
  In particular, \(G\TCF\) and \(G\TCF_\chi\) exist.
\end{theorem}

\begin{proof}
  Let \(K\models\mathsf{AG}_G\).
  Then \(K\) is perfect and p.e.c.~by \cref{prop:local-axioms-elementary}~\ref{it:local-axioms-perfect-pec}, and separably \(G\)-closed by \cref{lem:local-frattini-sufficiency}.
  Hence \(K\) is e.c.~by \cref{fact:g-closed-characterization}.

  Conversely, let \(K\) be an e.c.~\(G\)-field.
  By \cref{fact:g-closed-characterization}, \(K\) is perfect and p.e.c.
  Moreover, \(\Gal(K)\) is pronilpotent by \cref{prop:ec-galois-free-decomposition}, and \(r_p(K)=n_p\) for every prime \(p\) by \cref{cor:local-galois-ranks}.
  Thus \(K\) satisfies (i)--(iii) of \cref{prop:local-axioms-elementary}, so \(K\models\mathsf{AG}_G\).

  The assertion about \(\mathsf{AG}_{G,\chi}\) follows, and \(G\TCF\) and \(G\TCF_\chi\) exist by \cref{fact:model-companion-criterion,lem:companion-characteristic}.
\end{proof}

\Needspace{13\baselineskip}
\subsection{The criterion and characteristic independence}\label{subsec:classification}

\begin{theorem}\label{thm:model-companion-classification}
  Let \(G\) be a group and let \(\chi\) be zero or a prime.
  The following are equivalent:
  \begin{enumerate}
    \item \(G\TCF_\chi\) exists;
    \item there is a \(\ast\)-saturated e.c.~\(G\)-field of characteristic \(\chi\);
    \item there is a \(\ast\)-saturated bounded p.e.c.~\(G\)-field of characteristic \(\chi\);
    \item there are p.e.c.~\(G\)-fields \(K\) and \(L\) such that \(K\) is \(\ast\)-saturated and \(L\) is bounded, with no restriction on their characteristics;
    \item\label{it:companion-group-condition} \(G\) is locally free, or \(G\) is locally finite and \(\mathsf B(G)\) holds.
  \end{enumerate}
\end{theorem}

\begin{proof}
  (i)\(\Rightarrow\)(ii): Let \(K\) be a \(\ast\)-saturated model of \(G\TCF_\chi\). Then \(K\) is e.c.~as a \(G\)-field.

  (ii)\(\Rightarrow\)(iii): An e.c.~\(G\)-field is p.e.c., and a \(\ast\)-saturated e.c.~\(G\)-field is bounded by \cref{cor:star-ec-boundedness}.

  (iii)\(\Rightarrow\)(iv): Take \(K=L\) to be the field in (iii).

  (iv)\(\Rightarrow\)(v): Applying \cref{thm:local-dichotomy} to \(K\), we see that \(G\) is locally free or locally finite.
  Applying \cref{prop:bounded-pec-frattini-bound} to \(L\), we obtain \(\mathsf B(G)\).

  (v)\(\Rightarrow\)(i): Apply \cref{thm:locally-free-companion} in the locally free case and \cref{thm:local-galois-companion} in the locally finite case.
\end{proof}

\begin{remark}\label{rem:star-bounded-pec-not-ec}
  By the equivalence of (ii) and (iii), a \(\ast\)-saturated e.c.~\(G\)-field of characteristic \(\chi\) exists if and only if a \(\ast\)-saturated bounded p.e.c.~\(G\)-field of characteristic \(\chi\) exists.
  A \(\ast\)-saturated bounded p.e.c.~\(G\)-field need not be e.c.
  For instance, let \(G=\{1\}\).
  Take a \(\ast\)-saturated pseudofinite field \(K\).
  Since \(K\) is PAC and bounded \cite{Ax1968}, it is a bounded p.e.c.~\(G\)-field.
  But \(K\) is not algebraically closed, hence not e.c.
\end{remark}

\Needspace{8\baselineskip}
\begin{corollary}\label{cor:unrestricted-companion}
  Let \(G\) be a group.
  The following are equivalent:
  \begin{enumerate}
    \item \(G\TCF\) exists;
    \item \(G\TCF_\chi\) exists for every \(\chi\) which is zero or a prime;
    \item \(G\TCF_\chi\) exists for some \(\chi\) which is zero or a prime.
  \end{enumerate}
  When \(G\TCF\) exists, the models of \(G\TCF_\chi\) are precisely the models of \(G\TCF\) of characteristic \(\chi\).
\end{corollary}

\begin{proof}
  The implication (i)\(\Rightarrow\)(ii) and the last assertion are \cref{lem:companion-characteristic}, and (ii)\(\Rightarrow\)(iii) is clear.
  If (iii) holds, then \(G\) satisfies condition~\ref{it:companion-group-condition} of \cref{thm:model-companion-classification}, and \(G\TCF\) exists by \cref{thm:locally-free-companion,thm:local-galois-companion}.
\end{proof}

\section{Consequences and examples}\label{sec:consequences-examples}

\subsection{Elementarity of the p.e.c.~class}\label{subsec:pec-elementarity}

\begin{theorem}\label{thm:pec-elementarity}
  Let \(G\) be a group.
  With or without a prescribed characteristic, the class of p.e.c.~\(G\)-fields is elementary if and only if \(G\) is locally finite.
\end{theorem}

\begin{proof}
  The locally finite case follows from \cref{prop:locally-finite-pec}.
  Fix a characteristic \(\chi\), and suppose that the p.e.c.~\(G\)-fields of characteristic \(\chi\) form an elementary class, while \(G\) is not locally finite.
  Give the prime field \(k_\chi\) the trivial \(G\)-action.
  By \cref{prop:regular-pec-extension}, there is a regular \(G\)-field extension \(K/k_\chi\) with \(K\) p.e.c.
  By \cref{fact:regular-restriction}, restriction gives
  \[
    \Gal(K)\longtwoheadrightarrow\Gal(k_\chi)\ne 1,
  \]
  since neither \(\QQ\) nor a finite field is separably closed.
  Thus \(K\) is not separably closed.

  Take a \(\ast\)-saturated elementary extension \(K\preceq_G K_1\).
  By the assumed elementarity of the class, \(K_1\) is p.e.c.
  As \(G\) is not locally finite, \cref{thm:star-pec-classification} implies that \(G\) is locally free and nontrivial.
  Thus \(G\) contains an element of infinite order, so \(K_1\) is separably closed by \cref{thm:separable-closure}.
  By elementarity \(K\) is separably closed as well, a contradiction.
  Finally, if the class of all p.e.c.~\(G\)-fields is elementary, then the subclass in each fixed characteristic is elementary, so \(G\) is locally finite.
\end{proof}

\Needspace{11\baselineskip}
\subsection{Finitely generated, locally nilpotent and abelian groups}\label{subsec:locally-nilpotent}

\begin{corollary}[Finitely generated groups]
  \label{cor:finitely-generated-classification}
  Let \(G\) be finitely generated and let \(\chi\) be zero or a prime.
  The following are equivalent:
  \begin{enumerate}
    \item \(G\TCF_\chi\) exists;
    \item there is a \(\ast\)-saturated e.c.~\(G\)-field of characteristic \(\chi\);
    \item there is a \(\ast\)-saturated p.e.c.~\(G\)-field of characteristic \(\chi\);
    \item \(G\) is finite or free.
  \end{enumerate}
  If \(G\) is also abelian, conditions (i)--(iv) hold if and only if \(G\) is finite or infinite cyclic.
\end{corollary}

\begin{proof}
  By the Nielsen--Schreier theorem \cite[Chapter~I]{LyndonSchupp1977}, every subgroup of a free group is free.
  Since \(G\) is finitely generated, it is locally free if and only if it is free, and locally finite if and only if it is finite.
  Finite groups satisfy \(\mathsf B(G)\) by \cref{fact:finite-frattini-ranks}.
  Now apply \cref{thm:star-pec-classification,thm:model-companion-classification}.
\end{proof}

For a finite group \(H\), let \(m(H)\) be the minimal number of generators of \(H\); thus \(m(1)=0\).

\Needspace{5\baselineskip}
\begin{fact}\label{fact:finite-p-rank-formula}
  Let \(p\) be a prime and let \(H\) be a finite \(p\)-group.
  Then
  \begin{equation}\label{eq:finite-p-rank-formula}
    r_p(H)=1+|H|\bigl(m(H)-1\bigr),\quad
    r_q(H)=0\quad(q\ne p).
  \end{equation}
  In particular, \(r_p(H)=1\) if \(H\) is nontrivial and cyclic, and \(r_p(H)\geq|H|+1\) if \(H\) is not cyclic.
\end{fact}

\begin{proof}
  By the Sylow image theorem and the Frattini property, \(\widetilde H\) is a pro-\(p\) group.
  Since \(\widetilde H\) is projective, it is free pro-\(p\) \cite[Proposition~22.7.6]{FriedJarden2008}.
  The rank of \(\widetilde H\) is \(m(H)\) because \(\pi_H\) is a Frattini cover.
  Since \(\mathcal K_H\) is an open subgroup of \(\widetilde H\) of index \(|H|\), \(\mathcal K_H\) is free pro-\(p\) of rank \(1+|H|(m(H)-1)\) \cite[Proposition~17.6.2]{FriedJarden2008}, and \eqref{eq:finite-p-rank-formula} follows.
\end{proof}

\begin{fact}\label{fact:nilpotent-frattini-ranks}
  Let \(H\) be a finite nilpotent group with Sylow \(p\)-subgroup \(H_p\).
  Then \(r_p(H)=r_p(H_p)\).
\end{fact}

\begin{proof}
  Let \(S\) be a Sylow pro-\(p\) subgroup of \(\widetilde H\).
  Since \(H_p\trianglelefteq H\) and \(\pi_H(S)=H_p\), the Frattini argument gives
  \[
    \widetilde H=\pi_H^{-1}(H_p)N_{\widetilde H}(S).
  \]
  Put \(N=N_{\widetilde H}(S)\).
  Applying \(\pi_H\) to the preceding equality gives \(H=H_p\pi_H(N)=\pi_H(N)\), since \(S\leq N\) and \(\pi_H(S)=H_p\).
  As \(N\) is closed, the Frattini property of \(\pi_H\) gives \(N=\widetilde H\).
  Thus every Sylow subgroup of \(\widetilde H\) is normal, and \(\widetilde H=S\times S'\), where \(S'\) is the product of the Sylow subgroups for the primes other than \(p\).

  If a closed subgroup \(T\leq S\) maps onto \(H_p\), then \(T\times S'\) maps onto \(H\).
  By the Frattini property, \(T\times S'=\widetilde H\), so \(T=S\).
  Hence \(\pi_H|_S\colon S\to H_p\) is a Frattini cover.
  As a retract of \(\widetilde H\), \(S\) is projective, so the Frattini cover \(\pi_H|_S\colon S\to H_p\) is universal.
  Thus \(\mathcal K_H\cong\mathcal K_{H_p}\times(\mathcal K_H\cap S')\).
  Every finite continuous quotient of \(\mathcal K_H\cap S'\) has order prime to \(p\).
  Thus every continuous character \(\mathcal K_H\to\FF_p\) vanishes on \(\mathcal K_H\cap S'\), and \(r_p(H)=r_p(H_p)\).
\end{proof}

\Needspace{12\baselineskip}
\begin{corollary}[Torsion locally nilpotent groups]
  \label{cor:torsion-locally-nilpotent}
  Let \(G\) be a torsion locally nilpotent group and let \(\chi\) be zero or a prime.
  For each prime \(p\), let \(G_p\) be the set of elements of \(G\) of \(p\)-power order.
  The following are equivalent:
  \begin{enumerate}
    \item \(\mathsf B(G)\) holds;
    \item every \(G_p\) is finite or isomorphic to \(C_{p^\infty}\);
    \item \(G\TCF_\chi\) exists.
  \end{enumerate}
  If \(\mathsf B(G)\) holds,
  \begin{equation}\label{eq:primary-rank-values}
    r_p(G)=
    \begin{cases}
      1+|G_p|\bigl(m(G_p)-1\bigr), & |G_p|<\aleph_0,        \\
      1,                           & G_p\cong C_{p^\infty}.
    \end{cases}
  \end{equation}
\end{corollary}

\begin{proof}
  By \cite[Theorem~5.2.18, p.~137]{Robinson1996}, every finitely generated subgroup of \(G\) has a central series with cyclic factors of prime or infinite order, all of which must have prime order since \(G\) is torsion.
  Thus \(G\) is locally finite.
  Any two elements of \(G_p\) lie in the unique Sylow \(p\)-subgroup of the finite nilpotent group they generate, so \(G_p\) is a subgroup.
  By \cref{fact:nilpotent-frattini-ranks}, \(r_p(G)\) is the supremum of \(r_p(P)\) over the finite subgroups \(P\leq G_p\).
  With \cref{fact:finite-frattini-ranks}~\ref{it:frattini-rank-monotonicity} and \cref{fact:finite-p-rank-formula}, this gives \eqref{eq:primary-rank-values} and (ii)\(\Rightarrow\)(i).

  Conversely, suppose that \(r_p(G)<\aleph_0\) and \(G_p\) is infinite.
  By \cref{fact:finite-p-rank-formula}, every noncyclic finite subgroup of \(G_p\) has order less than \(r_p(G)\).
  Each finite subgroup of \(G_p\) lies in a finite subgroup of order greater than \(r_p(G)\) and is therefore cyclic.
  Any two finite subgroups of \(G_p\) lie in a common finite cyclic \(p\)-group and hence are comparable by inclusion.
  Since \(G_p\) is infinite, the orders of its finite subgroups are unbounded.
  Hence \(G_p\) has a unique subgroup \(P_n\) of order \(p^n\) for each \(n\geq1\).
  The cyclic groups \(P_n\) form an ascending chain with union \(G_p\), so \(G_p\cong C_{p^\infty}\).

  Finally, (i)\(\Leftrightarrow\)(iii) by \cref{thm:model-companion-classification}, as a torsion locally free group is trivial.
\end{proof}

Beyarslan and Kowalski suggested extending their classification for torsion abelian groups to locally finite nilpotent groups \cite[Section~4.3]{BeyarslanKowalski2024}.
\Cref{cor:torsion-locally-nilpotent} applies to all torsion locally nilpotent groups, even when the nilpotency classes of their finite subgroups are unbounded.

\Needspace{8\baselineskip}
\begin{corollary}[Abelian groups]\label{cor:abelian-classification}
  Let \(G\) be an abelian group and let \(\chi\) be zero or a prime.
  \begin{enumerate}
    \item There is a \(\ast\)-saturated p.e.c.~\(G\)-field of characteristic \(\chi\) if and only if \(G\) is torsion or embeds in \((\QQ,+)\).
    \item\label{it:abelian-companion} \(G\TCF_\chi\) exists if and only if \(G\) embeds in \((\QQ,+)\), or \(G\) is torsion and every \(G_p\) is finite or isomorphic to \(C_{p^\infty}\).
  \end{enumerate}
\end{corollary}

\begin{proof}
  An abelian group is locally finite if and only if it is torsion.
  An abelian group \(G\) is locally free if and only if \(G\) is torsion-free and locally cyclic.
  If \(G\) is nontrivial, torsion-free and locally cyclic, fix \(0\ne a\in G\).
  For each \(x\in G\), cyclicity of \(\langle a,x\rangle\) gives \(nx=ma\) for some \(m,n\in\ZZ\) with \(n>0\).
  Since \(a\) has infinite order, \(m/n\) is unique.
  The map \(x\mapsto m/n\) into \((\QQ,+)\) is additive by clearing denominators and injective by torsion-freeness.
  Conversely, every finitely generated subgroup of \((\QQ,+)\) is cyclic, as one sees by clearing denominators.
  Now apply \cref{thm:star-pec-classification,thm:model-companion-classification,cor:torsion-locally-nilpotent}.
\end{proof}

For \(G\leq(\QQ,+)\), the existence of \(G\TCF\) also follows by adapting Medvedev's proof for \(\QQ\) \cite[Theorem~1 and Proposition~2.4]{Medvedev2015}.
The trivial case reduces to \(\mathrm{ACF}\).
Otherwise write \(G\) as an increasing union of cyclic subgroups \(G_i\) with positive generators \(g_i\) (\(i<\omega\)).
Since \(G_i\leq G_{i+1}\), we have \(g_i=m_i g_{i+1}\) for some positive integer \(m_i\). Hence
\[
  \sigma_{g_i}=(\sigma_{g_{i+1}})^{m_i}.
\]
Since taking positive powers preserves \(\mathrm{ACFA}\) \cite[p.~3013, Corollaries~(1)]{ChatzidakisHrushovski1999}, the \(G_i\)-reduct of every model of \(G_{i+1}\TCF\) is a model of \(G_i\TCF\).
Thus the theories \(G_i\TCF\) form an increasing sequence whose union is \(G\TCF\) by \cite[Proposition~2.20]{BeyarslanKowalski2023}.

\subsection{Answers to questions from earlier work}\label{subsec:answers}

\paragraph{The field case of the general existence question.}
Hoffmann asked when the theory of \(G\)-actions on models of a theory \(T\) has a model companion \cite[Question~2.9, repeated as Question~5.1]{Hoffmann2019}.
For fields, \cref{thm:model-companion-classification,cor:unrestricted-companion} answer this question with or without a prescribed characteristic.

\paragraph{Finitely generated groups.}
For infinite finitely generated \(G\), \(G\TCF\) exists if and only if \(G\) is free (\cref{cor:finitely-generated-classification,cor:unrestricted-companion}).
This answers \cite[Question~4.6]{BeyarslanKowalski2024} and extends the results for virtually free and nilpotent groups \cite[Corollaries~3.8 and~4.3]{BeyarslanKowalski2024}.

\paragraph{Subgroups.}
If \(G\TCF\) exists, then so does \(H\TCF\) for every \(H\leq G\), and the same holds with the characteristic fixed.
Indeed, local freeness and local finiteness pass to subgroups, and \(r_p(H)\leq r_p(G)\), so this follows from \cref{thm:model-companion-classification,cor:unrestricted-companion}.
This answers \cite[Question~4.8]{BeyarslanKowalski2024}.

\paragraph{Elementarity of the p.e.c.~class.}
Beyarslan and Kowalski asked whether the class of p.e.c.~\(G\)-fields is elementary for finitely generated virtually free \(G\) \cite[Question~4.10]{BeyarslanKowalski2024}.
For finitely generated virtually free \(G\), \cref{thm:pec-elementarity} shows that the class of p.e.c.~\(G\)-fields is elementary if and only if \(G\) is finite.
In particular, the p.e.c.~\(\ZZ\)-fields do not form an elementary class in any characteristic, whereas the e.c.~\(\ZZ\)-fields are axiomatized by \(\ZZ\TF\) together with the axioms of \(\mathrm{ACFA}\) for \(\sigma_1\).
In characteristic zero, Beyarslan and Kowalski proved that the class of p.e.c.~\(\ZZ\)-fields is not closed under ultrapowers \cite[Theorem~8.10]{BeyarslanKowalski2026Melnikov}.

\paragraph{Groups without \texorpdfstring{\(\ZZ^2\)}{Z2}.}
Hoffmann and Kowalski asked whether \(G\TCF\) exists if and only if \(G\) has no subgroup isomorphic to \(\ZZ^2\) \cite[Question~5.4(2)]{HoffmannKowalski2018}.
The forward implication \cite[Corollary~7.4]{YanagawaBS2026} also follows from \cref{thm:model-companion-classification,cor:unrestricted-companion}, since neither locally free nor locally finite groups contain \(\ZZ^2\).
The converse fails for \(C_p\times\ZZ\), which contains no copy of \(\ZZ^2\) but is neither finite nor free (\cref{cor:finitely-generated-classification,cor:unrestricted-companion}).

\paragraph{Abelian groups and forbidden subgroups.}
For abelian \(G\), \cite[Question~4.11]{BeyarslanKowalski2024} asks whether \(G\TCF\) exists if and only if \(G\) has no subgroup isomorphic to one of
\begin{equation}\label{eq:abelian-forbidden-list}
  \ZZ^2,\quad C_p\times\ZZ,\quad
  \bigoplus_{n<\omega}C_p,\quad C_p\times C_{p^\infty}
  \quad(p\text{ prime}).
\end{equation}
By \cref{cor:abelian-classification,cor:unrestricted-companion}, the answer is positive.
Indeed, the groups in \cref{cor:abelian-classification}~\ref{it:abelian-companion} have no subgroup isomorphic to any group in \eqref{eq:abelian-forbidden-list}.
Conversely, suppose that \(G\) contains no subgroup isomorphic to any group in \eqref{eq:abelian-forbidden-list}.
If \(G\) contained an element \(z\) of finite order \(d>1\) and an element \(y\) of infinite order, we could choose a prime \(p\mid d\) and put \(x=(d/p)z\).
Then \(x\) would have order \(p\), and since \(G\) is abelian,
\[
  \langle x,y\rangle=\langle x\rangle\oplus\langle y\rangle\cong C_p\times\ZZ,
\]
a contradiction.
Thus \(G\) is torsion or torsion-free.
If \(G\) is torsion-free, the absence of a subgroup isomorphic to \(\ZZ^2\) implies that \(G\) is locally cyclic and hence embeds in \((\QQ,+)\).
If \(G\) is torsion, then for each prime \(p\), \(G_p\) contains neither \(\bigoplus_{n<\omega}C_p\) nor \(C_p\times C_{p^\infty}\).
Thus \(G_p\) is finite or isomorphic to \(C_{p^\infty}\) \cite[Remark~1.2(1)]{BeyarslanKowalski2023}.

\Needspace{9\baselineskip}
\subsection{A nonabelian locally finite example}\label{subsec:noncommutative-example}
The existence of \(G\TCF\) does not imply a bound on \(r_p(G)\) independent of \(p\).

\begin{example}[Finite ranks without a bound across primes]
  \label{ex:primewise-unbounded-ranks}
  Let \(H_p=\mathrm{UT}_3(\FF_p)\) be the group of upper unitriangular \(3\times3\) matrices over \(\FF_p\), and let \(G=\bigoplus_pH_p\) be the restricted direct product.
  Then \(G\) is an infinite nonabelian locally finite group of nilpotency class two, and
  \begin{equation}\label{eq:unitriangular-ranks}
    r_p(G)=p^3+1\quad(p\text{ prime}).
  \end{equation}
  Hence \(G\TCF_\chi\) exists for every \(\chi\), and every model \(K\) of \(G\TCF_\chi\) satisfies \(\Gal(K)\cong\prod_p\widehat F_{p^3+1}(p)\).
\end{example}

\begin{proof}
  Each \(H_p\) has order \(p^3\) and nilpotency class two.
  The matrices \(1+e_{12}\) and \(1+e_{23}\) generate \(H_p\), where \(e_{ij}\) are the matrix units, so \(m(H_p)=2\).
  Every finite subset of \(G\) lies in a finite product of the \(H_p\).
  Thus \(G\) is infinite, locally finite and nilpotent of class two, with \(G_p=H_p\) for each \(p\).
  By \cref{cor:torsion-locally-nilpotent} and \eqref{eq:primary-rank-values}, \(G\TCF_\chi\) exists for every \(\chi\) and \(r_p(G)=1+p^3(2-1)=p^3+1\).
  The description of \(\Gal(K)\) follows from \cref{cor:local-galois-boundedness}.
\end{proof}

\section*{Use of generative AI}
The author established the results of this paper with the help of ChatGPT (GPT-5.6 and GPT-6.x).

ChatGPT helped the author extend the classification to arbitrary groups.
In the proof of the dichotomy (\cref{thm:intro-star-pec}), ChatGPT was particularly helpful in establishing separable closedness in the nontrivial torsion-free case (\cref{sec:separable-closedness}) and in proving the flatness of the augmentation ideal over \(\QQ[G]\) in \cref{prop:rational-flatness}.

In preparing the manuscript, the author used ChatGPT primarily to refine the proofs, locate and verify references, translate the manuscript into English, and revise the~English~text.

\Needspace{8\baselineskip}
\begingroup\small
\bibliographystyle{plain}
\bibliography{references}

\begin{thebibliography}{10}

\bibitem{Ax1968}
James Ax.
\newblock The elementary theory of finite fields.
\newblock {\em Ann. of Math. (2)}, 88(2):239--271, 1968.

\bibitem{BeyarslanKowalski2019}
{\"O}zlem Beyarslan and Piotr Kowalski.
\newblock Model theory of fields with virtually free group actions.
\newblock {\em Proc. Lond. Math. Soc. (3)}, 118(2):221--256, 2019.

\bibitem{BeyarslanKowalski2023}
{\"O}zlem Beyarslan and Piotr Kowalski.
\newblock Model theory of {Galois} actions of torsion abelian groups.
\newblock {\em Journal of the Institute of Mathematics of Jussieu},
  22(6):2943--2985, 2023.

\bibitem{BeyarslanKowalski2024}
\"{O}zlem Beyarslan and Piotr Kowalski.
\newblock {G}alois actions of finitely generated groups rarely have model
  companions.
\newblock {\em Bull. Lond. Math. Soc.}, 56(2):847--859, 2024.
\newblock \url{https://doi.org/10.1112/blms.12969}.

\bibitem{BeyarslanKowalski2026Melnikov}
{\"O}zlem Beyarslan and Piotr Kowalski.
\newblock Melnikov residuals and stationary amalgamation in {PAC} fields, 2026.
\newblock Preprint, \url{https://arxiv.org/abs/2611.21508}.

\bibitem{Brown1982}
Kenneth~S. Brown.
\newblock {\em Cohomology of Groups}, volume~87 of {\em Graduate Texts in
  Mathematics}.
\newblock Springer, New York, 1982.

\bibitem{ChatzidakisHrushovski1999}
Zo{\'e} Chatzidakis and Ehud Hrushovski.
\newblock Model theory of difference fields.
\newblock {\em Transactions of the American Mathematical Society},
  351(8):2997--3071, 1999.

\bibitem{Dunwoody1979}
M.~J. Dunwoody.
\newblock Accessibility and groups of cohomological dimension one.
\newblock {\em Proc. Lond. Math. Soc. (3)}, 38(2):193--215, 1979.

\bibitem{Eisenbud1995}
David Eisenbud.
\newblock {\em Commutative Algebra with a View Toward Algebraic Geometry},
  volume 150 of {\em Graduate Texts in Mathematics}.
\newblock Springer-Verlag, New York, 1995.

\bibitem{EklofSabbagh1971}
Paul Eklof and Gabriel Sabbagh.
\newblock Model-completions and modules.
\newblock {\em Annals of Mathematical Logic}, 2(3):251--295, 1971.

\bibitem{FriedJarden2008}
Michael~D. Fried and Moshe Jarden.
\newblock {\em Field Arithmetic}, volume~11 of {\em Ergebnisse der Mathematik
  und ihrer Grenzgebiete, 3. Folge}.
\newblock Springer, Berlin, third edition, 2008.

\bibitem{Hodges1993}
Wilfrid Hodges.
\newblock {\em Model Theory}, volume~42 of {\em Encyclopedia of Mathematics and
  its Applications}.
\newblock Cambridge University Press, 1993.

\bibitem{Hoffmann2019}
Daniel~Max Hoffmann.
\newblock Model theoretic dynamics in {Galois} fashion.
\newblock {\em Ann. Pure Appl. Logic}, 170(7):755--804, 2019.

\bibitem{HoffmannKowalski2018}
Daniel~Max Hoffmann and Piotr Kowalski.
\newblock Existentially closed fields with finite group actions.
\newblock {\em Journal of Mathematical Logic}, 18(1):1850003, 2018.

\bibitem{JaikinZapirain2021}
Andrei Jaikin-Zapirain.
\newblock The universality of {Hughes}-free division rings.
\newblock {\em Selecta Math. (N.S.)}, 27, 2021.
\newblock Paper No.~74, 33 pp.

\bibitem{Jondrup1970}
S.~J{\o}ndrup.
\newblock On finitely generated flat modules {II}.
\newblock {\em Math. Scand.}, 27:105--112, 1970.

\bibitem{Kikyo2004}
Hirotaka Kikyo.
\newblock On generic predicates and automorphisms.
\newblock {\em RIMS K{\^o}ky{\^u}roku}, 1390:1--8, 2004.
\newblock
  \url{https://www.kurims.kyoto-u.ac.jp/~kyodo/kokyuroku/contents/pdf/1390-1.pdf}.

\bibitem{Lam1999}
T.~Y. Lam.
\newblock {\em Lectures on Modules and Rings}, volume 189 of {\em Graduate
  Texts in Mathematics}.
\newblock Springer-Verlag, New York, 1999.

\bibitem{LyndonSchupp1977}
Roger~C. Lyndon and Paul~E. Schupp.
\newblock {\em Combinatorial Group Theory}, volume~89 of {\em Ergebnisse der
  Mathematik und ihrer Grenzgebiete}.
\newblock Springer-Verlag, Berlin and New York, 1977.

\bibitem{Macintyre1997}
Angus Macintyre.
\newblock Generic automorphisms of fields.
\newblock {\em Annals of Pure and Applied Logic}, 88(2--3):165--180, 1997.

\bibitem{Medvedev2015}
Alice Medvedev.
\newblock {\(\mathbb{Q}\mathrm{ACFA}\)}.
\newblock \url{https://arxiv.org/abs/1508.06007}, 2015.

\bibitem{Peng2026}
Xuyang Peng.
\newblock Model companions of fields with finitely generated group actions.
\newblock Hexagon preprint
  \href{https://hexagonmath.org/2612.02870v1}{hexagon:2612.02870v1}, 2026.

\bibitem{Prest2008}
Mike Prest.
\newblock Pure-injective modules.
\newblock {MIMS EPrint} 2008.83, Manchester Institute for Mathematical
  Sciences, 2008.
\newblock \url{https://eprints.maths.manchester.ac.uk/1148/1/pimod.pdf}.

\bibitem{Robinson1996}
Derek J.~S. Robinson.
\newblock {\em A Course in the Theory of Groups}, volume~80 of {\em Graduate
  Texts in Mathematics}.
\newblock Springer, New York, second edition, 1996.

\bibitem{Simmons1972}
Harold Simmons.
\newblock Existentially closed structures.
\newblock {\em The Journal of Symbolic Logic}, 37(2):293--310, 1972.

\bibitem{Sjogren2005}
Nils Sj{\"o}gren.
\newblock The model theory of fields with a group action.
\newblock Research Reports in Mathematics~7, Department of Mathematics,
  Stockholm University, 2005.

\bibitem{YanagawaBS2026}
Makoto Yanagawa.
\newblock {Baumslag--Solitar} subgroups obstruct model companions for fields
  with group actions.
\newblock \url{https://arxiv.org/abs/2609.01996}, 2026.

\end{thebibliography}
\endgroup
\end{document}